\documentclass[english,svgnames,table]{article}
\usepackage{preamble}
\usepackage[normalem]{ulem}

\title{Chromatic Galois Theory}

\begin{document}
\begin{titlepage}
    \maketitle
    \thispagestyle{empty}
    \begin{abstract}
        We study $\pi$-finite Galois extensions in higher semiadditive categories of height $\chrHeight$.
        Under orientability assumptions, we show that faithful extensions with $n$-truncated Galois groups are classified by a Galois pro-anima, and prove a higher Kummer theorem describing abelian extensions in terms of the Picard spectrum.

        We show that the higher Galois anima of the $\Kn$-local sphere remains the classifying pro-anima $\B\extMorStb$ of the extended Morava stabilizer group.
        In $\Pr$, we compute the Galois animae of several rational categories, obtaining $\B^2\ZZ/2$ for both $\Vect_{\CC}$ and $\D(\CC)\cn$, and $\B^2\Zhat$ for $\D(\CC)$.

        \begin{figure}[h]
            \centering
            \includegraphics[width=0.8\linewidth]{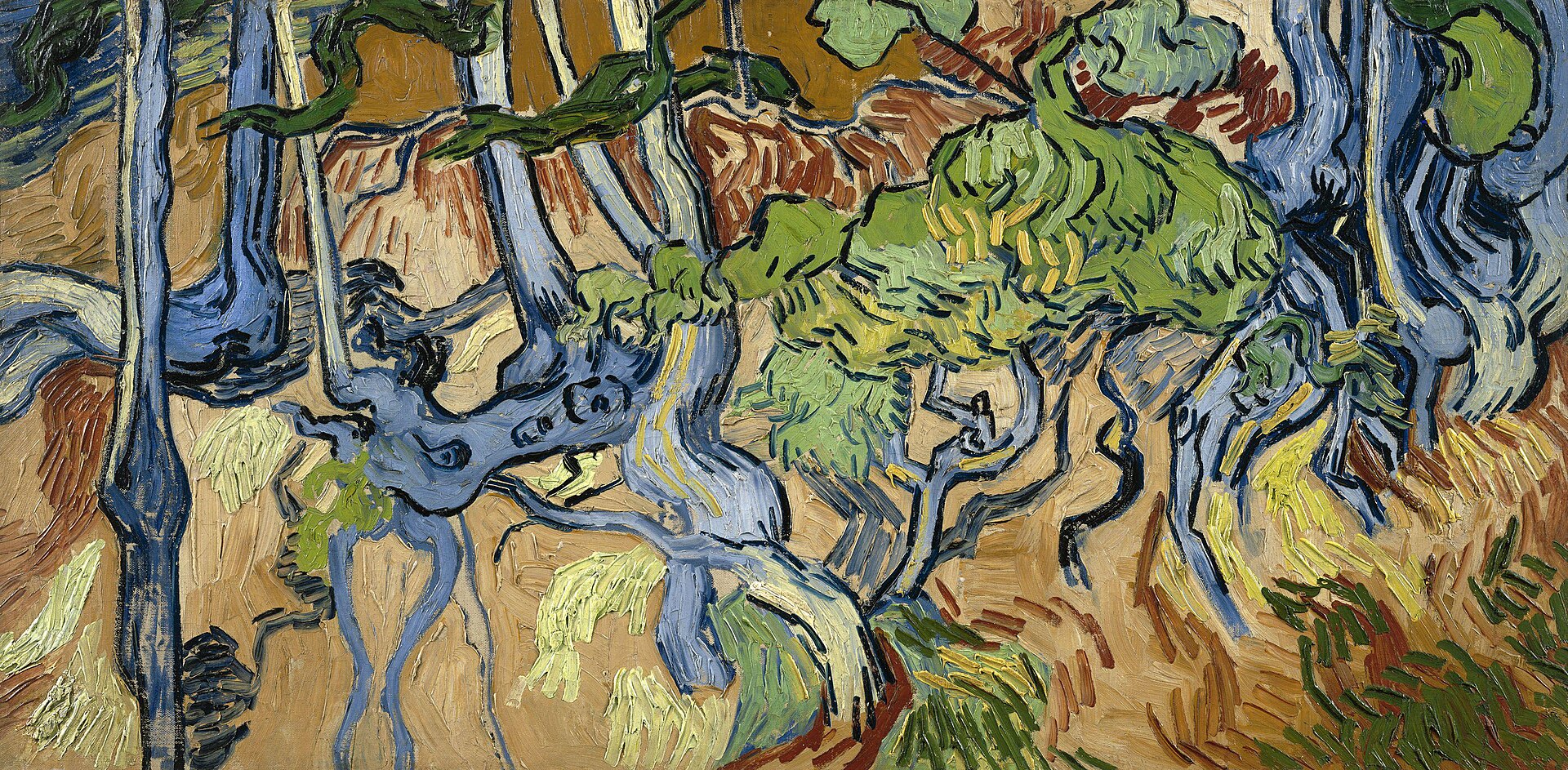}
            \caption*{Vincent van Gogh, \textit{Tree Roots}, 1890}
        \end{figure}
        
    \end{abstract}    
\end{titlepage}

\tableofcontents
\newpage

% ==============================================================================
% ==============================================================================  
\section{Introduction}
\label{sec:intro}
% ==============================================================================
% ==============================================================================  

In his work on commutative ring spectra, Rognes extended the Galois theory of commutative rings~\cite{Auslander-Goldman-1960-Brauer,Chase-Harrison-Rosenberg-1965-Galois} to commutative algebras in a general symmetric monoidal category\footnote{Throughout this article, we will say `category' for `$(\infty,1)$-category'.} $\cC$, allowing for $\cC$-dualizable Galois groups~\cite[\S3.4]{Rognes-2008-Galois}.
More generally, Barthel, Carmeli, Schlank and Yanovski introduced the notion of an $A$-Galois extension for an arbitrary anima $A$, recovering Galois extensions with group $G$ when $A = \BG$~\cite[Definition~2.25]{BCSY-Fourier} (see~\cref{def:galois}).
In this generality, dualizability of the Galois group is replaced by dualizability of the path animae of~$A$.

When $\cC$ is semiadditive, meaning that limits and colimits along finite sets agree, this condition holds for finite (classical) groupoids, whose path animae are finite sets.
A standard homotopical generalization of both finite sets and finite groupoids is the notion of a $\pi$-finite anima, i.e.\ a truncated anima with finitely many connected components and finite homotopy groups.
The corresponding generalization of semiadditivity is $\infty$-semiadditivity, where limits and colimits agree along all such animae.
In this case, the dualizability condition holds for $\pi$-finite animae~\cite[Proposition~3.3.7]{CSY-teleambi}.

For example, if $K$ is a field of characteristic $0$, the rational categories $\D(K)$, $\D(K)\cn$ and $\Vect_K = \D(K)\heart$ are $\infty$-semiadditive.
More remarkably, so are the chromatic categories $\SpKn$ and $\SpTn$ of $\Kn$- and $\Tn$-local spectra~(\cite[Theorem~5.2.1]{Hopkins-Lurie-2013-ambi},~\cite[Theorem~5.3.1]{CSY-teleambi},~\cite[Theorem~6.7]{Ben-Moshe-2025-ambi}).
Categorification gives further examples.
For any $\cC \in \CAlg(\Pr)$, the category $\ModC = \Mod_{\cC}(\Pr)$ of presentable $\cC$-linear categories is $\infty$-semiadditive~(\cite[Example~4.3.11]{Hopkins-Lurie-2013-ambi},~\cite[Corollary~5.3]{BCSY-Fourier},~\cite[Proposition~2.26]{Ben-Moshe-2026-categorical-ambidexterity}).

We assume throughout that all Galois extensions are faithful.
Galois extensions parametrized over finite groupoids have been studied extensively in stable homotopy theory, where they are classified by Mathew's weak Galois groupoid~\cite{Mathew-2016-Galois}. 
In recent years, interest has grown in higher $\pi$-finite Galois extensions, also in non-stable categories~\cite{Johson-Freyd-2017-sVect,BCSY-Fourier,Keidar-Ragimov-2025-twisted,Ramzi-2025-K1-local-Azumaya}.
A well-known example is that the symmetric monoidal category $\sVect_K$ of super vector spaces is a $\B^2\ZZ/2$-Galois extension of $\Vect_K$ in $\Pr$.

In this paper, we develop the theory of $\pi$-finite Galois extensions in higher semiadditive categories under virtual orientability assumptions in the sense of~\cite{BCSY-Fourier}. We recall the definition for the convenience of the reader in~\cref{subsec:orientability}.
Informally, an $\infty$-semiadditive category $\cC$ is virtually $(\Fp,\chrHeight)$-orientable if, after a faithful extension, it admits an $\chrHeight$-shifted Fourier transform for finite $\Fp$-vector spaces.
We work at all primes simultaneously, allowing the height $\chrHeight$ to vary with the prime $p$~\cite{CSY-ambiheight}. Thus, for a height function $\vecn = (\chrHeight_p)_p$, we say that $\cC$ is virtually $\vecn$-orientable if it is virtually $(\Fp,\chrHeight_p)$-orientable at every prime $p$.

The rational categories above are virtually $0$-orientable, while the chromatic categories $\SpKn$ and $\SpTn$ are virtually $\chrHeight\delta_p$-orientable, where $\chrHeight\delta_p$ takes the value $\chrHeight$ at $p$ and $0$ elsewhere~\cite[Corollary 7.4 and Proposition 7.27]{BCSY-Fourier}.

Our first main result classifies Galois extensions in terms of a Galois pro-anima. While the dualizability condition holds for every $\pi$-finite anima $A$, virtual $\vecn$-orientability implies that all $A$-Galois extensions are trivial for $A$ sufficiently connected.
More precisely, if $A$ is connected and $\pi_k(A, a)$ is prime to $p$ for every $p$, $a \in A$ and $1 \le k \le \chrHeight_p{+}1$, then $\cC^A \simeq \cC$~(\cref{rmrk:triviality}). 
We therefore restrict attention to $\pi$-finite animae $A$ whose homotopy groups above degree $\chrHeight_p{+}1$ have order prime to $p$ for every prime $p$. We call these animae $(\vecn{+}1)$-finite.
Applying~\cite[Theorem~4.1]{Keidar-2026-coGalois} to virtually $\vecn$-orientable categories, we obtain the following classification.

\begin{alphThm}[Galois prorepresentability,~\cref{thm:Galois-anima-semiadditive}]
\label{alphthm:Galois-anima}
    Let $\cC$ be virtually $\vecn$-orientable.
    There exists a pro-$(\vecn{+}1)$-finite anima $\Pi\cC = \pimax\cC$, called the \emph{Galois anima} of $\cC$, such that for every $(\vecn{+}1)$-finite anima $A$ there is a natural isomorphism
    \begin{equation*}
        \Gal_A(\cC) \;\simeq\; \Map_{\ProAn}(\Pi\cC,A),
    \end{equation*}
    where $\Gal_A(\cC)$ is the anima of $A$-Galois extensions of $\ounit_{\cC}$ in $\cC$.
\end{alphThm}

When $\cC$ is stable, the $1$-truncation of $\Pi\cC$ is Mathew's weak Galois groupoid.
For a field $K$ of characteristic $0$ with absolute Galois group $\G_K$, we have
\begin{equation*}
    \Pi\D(K) \;\simeq\; \Pi\D(K)\cn \;\simeq\; \Pi\Vect_K \;\simeq\; \B\G_K.
\end{equation*}

\begin{remark}
\label{rmrk:cohomology-and-galois}
    The classification of Galois extensions concerns maps out of $\Pi \cC$ and hence involves its cohomology. In particular, even when $\Pi \cC \simeq \BG$ is $1$-truncated, the higher continuous cohomology of $G$ gives rise to higher Galois extensions.
    More precisely, if $\chrHeight_p \ge 1$, for a finite abelian $p$-group $M$,~\cref{alphthm:Galois-anima} gives for $2 \le i \le \chrHeight_p{+}1$
    \begin{equation*}
        \pi_0 \Gal_{\B^i M}(\cC) \;\simeq\; \pi_0 \Map_{\ProAn}(\BG, \B^i M) \;\simeq\; \H^i_{\cts}(G; M).
    \end{equation*}
\end{remark}

The classification in~\cref{alphthm:Galois-anima} also applies to pro-Galois extensions~(\cref{cor:pro-Galois-anima}).
For a pro-$(\vecn{+}1)$-finite anima $A = \qlimi A_i$, continuous maps $\Pi\cC \to A$ classify $A$-pro-Galois extensions of $\ounit_{\cC}$, i.e.\ compatible systems of $A_i$-Galois extensions.
We define the \emph{Galois closure} $\ounit_{\cC}\sep$ of $\ounit_{\cC}$ to be the pro-Galois extension classified by the identity map of $\Pi\cC$.

% ==============================================================================
\subsection{Main results}
\label{subsec:intro-main-results}
% ==============================================================================

    % -----------------------------------------------------------------------------
    \subsubsection*{$\Kn$-local Galois theory}
    % -----------------------------------------------------------------------------

    % The height filtration on the moduli stack of formal groups gives rise to the chromatic filtration on the category $\plocSp$ of $p$-local spectra.
    % Its monochromatic layers are the categories $\SpKn$.
    Fix a formal group $\Gamma$ of height $\chrHeight > 0$ over $\Fpbar$, and let $\Kn$ and $\En = \En(\Fpbar)$ be the associated Morava $K$-theory and Lubin--Tate ring spectrum, respectively.

    Works of Devinatz--Hopkins, Rognes, Baker--Richter and Mathew~\cite{Devinatz-Hopkins-2004-Morava-stabilizer,Rognes-2008-Galois,Baker-Richter-2008-Galois-En,Mathew-2016-Galois} identify $\En$ as the $1$-finite Galois closure of the $\Kn$-local sphere $\SSKn$, with Galois pro-group the extended Morava stabilizer group $\extMorStb = \Aut(\Fpbar,\Gamma)$.
    That is, $\tau_{\le 1}\Pi\SpKn \simeq \B\extMorStb$.
    We show that $\En$ remains the Galois closure of $\SSKn$, even when higher Galois extensions are considered.
    \begin{alphThm}[\cref{thm:Galois-anima-SpKn}]
    \label{alphthm:En-Galois-closed}
        The Galois anima of $\SpKn$ is the classifying pro-anima of the extended Morava stabilizer group, and $\En$ is the Galois closure of the $\Kn$-local sphere.
        \begin{equation*}
            \Pi\SpKn \;\simeq\; \B\extMorStb, \qquad \SSKn\sep \;\simeq\; \En.
        \end{equation*}
    \end{alphThm}

    In particular, the $\Kn$-local sphere admits nontrivial higher Galois extensions coming from the nontrivial continuous cohomology groups of $\extMorStb$, as in~\cref{rmrk:cohomology-and-galois}.

    % -----------------------------------------------------------------------------
    \subsubsection*{Categorification}
    % -----------------------------------------------------------------------------

    For a presentably symmetric monoidal $2$-category $\cD$, denote by $\Omega \cD \coloneq \End_{\cD}(\ounit_{\cD})$ the symmetric monoidal $1$-category of endomorphisms of its unit. 
    For $\cC \in \CAlg(\Pr)$, we say that $\cD$ is a categorification of $\cC$ if it is equipped with an isomorphism $\Omega \cD \simeq \cC$. Every $\cC$ admits a universal categorification given by $\ModC$, and the functor $\cC \mapsto \ModC$ is a fully faithful left adjoint to $\Omega$.

    If $\cD$ is a categorification of a virtually $\vecn$-orientable $\cC$, then $\cD$ is virtually $(\vecn{+}1)$-orientable~(\cref{prop:VO-and-categorification,lem:2PrVOn=>PrVOn+1}).
    Thus, the Galois anima of $\cD$ admits one additional layer.

    \begin{proposition}[\cref{prop:galois-anima-of-categorification,rmrk:explicit-iso-of-categorification}]
    \label{prop:intro-galois-closure-of-categorification}
        Let $\cC$ be virtually $\vecn$-orientable and $\cD$ a categorification of $\cC$. Then
        \begin{equation*}
            \tau_{\le \vecn{+}1} \Pi \cD \;\simeq\; \Pi \cC.
        \end{equation*}
        % For $\cD = \ModC$ and $A$ an $(\vecn{+}1)$-finite anima, the isomorphism $\Gal_A(\cC) \simeq \Gal_A(\ModC)$ is given by $R \mapsto \Mod_R(\cC)$.
    \end{proposition}
    Here $\tau_{\le \vecn{+}1}$ is the prime-dependent truncation of pro-$\pi$-finite animae, defined as the left adjoint to the inclusion of pro-$(\vecn{+}1)$-finite animae into pro-$\pi$-finite animae.

    For $K$ separably closed of characteristic $0$, the Galois animae of $\Vect_K$, $\D(K)\cn$ and $\D(K)$ are contractible.
    Hence the Galois animae of their categorifications are concentrated in degree $2$.
    We compute these Galois animae and the corresponding Galois closures.

    \begin{alphThm}[\cref{thm:Galois-closure-Vect,thm:Galois-closure-Mod_K}]
    \label{alphthm:Galois-closure-of-categorifications}
        Let $K$ be a separably closed field of characteristic $0$.
        \newlength{\closurecol}
        \settowidth{\closurecol}{$\pim[2] \ModC[\D(K)\cn] \simeq \B^2 \ZZ/2$,\qquad}
        \begin{enumerate}[label = (\alph*)]
            \item \label{item:intro-Vect}
            \makebox[\closurecol][l]{$\Pi \ModC[\Vect_K] \simeq \B^2\ZZ/2$,}$\Vect_K\sep \simeq \sVect_K$.
            \item \label{item:intro-connective}
            \makebox[\closurecol][l]{$\Pi \ModC[\D(K)\cn] \simeq \B^2 \ZZ/2$,}$(\D(K)\cn)\sep \simeq \s\D(K)\cn$.
            \item \label{item:intro-stable}
            \makebox[\closurecol][l]{$\Pi \ModC[\D(K)] \simeq \B^2 \Zhat$,}$\D(K)\sep \simeq \D(K)[\sqrt[\infty]{\Sigma^2 K}]$.
        \end{enumerate}
    \end{alphThm}

    Here $\s\D(K)\cn$ is the category of super objects in $\D(K)\cn$, and $\D(K)[\sqrt[\infty]{\Sigma^2 K}]$ is obtained by adjoining all roots of the double suspension of $K$.
    We describe both explicitly in~\cref{exm:super-objects,exm:roots} below using Kummer theory.

    \begin{remark}
        Building on Deligne's theorem on super fiber functors~\cite{Deligne-2002-tensor-categories}, Johnson-Freyd identifies $\sVect_{\CC}$ as the algebraic closure of $\Vect_{\RR}$ in his theory of categorified fields, and establishes Galois descent in that framework~\cite[Theorems~2.7 and~2.11]{Johson-Freyd-2017-sVect}.
        \cref{alphthm:Galois-closure-of-categorifications}\labelcref{item:intro-Vect} establishes the corresponding Galois-closure statement with our definitions, which are a priori different.
        Galois descent holds for all $\pi$-finite Galois extensions in our setting~\cite[Theorem~3.20]{Keidar-2026-coGalois}.
    \end{remark}

    % -----------------------------------------------------------------------------
    \subsubsection*{Categorified chromatic categories}
    % ----------------------------------------------------------------------------
    The rational computations show that categorification need not preserve Galois-closedness.
    This raises the same question for the Lubin--Tate algebra $\En$, which is Galois-closed in $\SpKn$.

    Write $\ModEn = \Mod_{\En}(\SpKn)$ for the category of $\Kn$-local $\En$-modules.
    Barthel, Carmeli, Schlank and Yanovski conjectured that $\ModC[\ModEn]$ is $(\SS_{(p)}, \chrHeight{+}1)$-orientable at the prime $p$, and proved the height zero case~\cite[Conjecture~7.10 and Proposition~7.11]{BCSY-Fourier}.
    We propose the following Galois-theoretic strengthening.
    \begin{conjecture}
        $\ModEn$ is Galois-closed in $\ModC[\ModEn]$. That is, $\Pi \ModC[\ModEn] \simeq \pt$.
    \end{conjecture}
    In this setting, Galois-closedness implies $(\SS_{(p)},\chrHeight{+}1)$-orientability~(\cref{prop:connectedness=>orientability}).
    Thus, this conjecture implies the orientability conjecture of Barthel--Carmeli--Schlank--Yanovski.

    We prove the corresponding statement at height $0$, where $\Enull = \Qbar[u^{\pm 1}]$, $|u| = -2$, and we work rationally.
    Write $\ModEnull$ for its category of modules.

    \begin{theorem}[\cref{thm:ModE0-is-Galois-closed}]
    \label{thm:intro-ModE0-is-Galois-closed}
        $\ModEnull$ is Galois-closed in $\tModEnull$. That is, $\Pi \tModEnull \simeq \pt$.
    \end{theorem}

% ==============================================================================
\subsection{Kummer theory}
\label{subsec:intro-kummer}
% ==============================================================================

    The Postnikov tower of $\Pi\cC$ separates the classical $1$-truncated Galois theory from the higher stages, whose homotopy groups are abelian.
    Thus, once the $1$-truncated theory is understood, the higher Galois theory is \quotes{solvable}, built from abelian Galois extensions.
    Our main tool for studying abelian Galois extensions is a higher analogue of Kummer theory, which classifies these extensions in terms of invertible objects of $\cC$.

    Classically, Kummer theory gives a simple classification of abelian extensions of a field $K$ in the presence of primitive roots of unity.
    The higher analogues of primitive roots of unity are \emph{orientations}~(\cite[Definition~4.1]{BCSY-Fourier},~\cref{subsec:orientability}).
    To define them, we use a shifted version of Pontryagin duality, allowing the shift to vary with the prime.

    For a height function $\vecn$, we write
    \begin{equation*}
        \Sigma^{\vecn} I_{\QQ/\ZZ} \coloneq \bigoplus_p \Sigma^{\chrHeight_p} I_{\QQ_p/\ZZ_p}, \qquad
        \In[\vecn] \coloneq \tau_{\ge 0}\Sigma^{\vecn} I_{\QQ/\ZZ}.
    \end{equation*}
    The height-$\vecn$ Pontryagin dual of a connective spectrum $M$ is $\ndual[\vecn]{M} \coloneq \hom_{\cnSp}(M,\In[\vecn])$.
    We say that $M$ is $\vecn$-finite if its underlying anima is.
    Pontryagin duality defines a contravariant involution on $\vecn$-finite connective spectra, recovering ordinary Pontryagin duality of finite abelian groups for $\vecn = 0$.

    Let $\cC$ be $\infty$-semiadditive and $R$ a connective $\vecn$-finite commutative ring spectrum. A map of connective spectra $\omega \colon \ndual[\vecn]{R} \to \ounit_{\cC}\units$ induces a corresponding \emph{Fourier transform} for every $\vecn$-finite connective $R$-module $M$~\cite[Proposition~3.10]{BCSY-Fourier}
    \begin{equation*}
        \cF_{\omega} \colon \ounit_{\cC}[M] \;\too\; \ounit_{\cC}^{\ndual[\vecn]{M}} \qin \CAlg(\cC).
    \end{equation*}
    We say that $\omega$ is an $(R,\vecn)$-orientation if the Fourier transform is an isomorphism for every such $M$.
    For example, a $(\ZZ/m,0)$-orientation of $\Vect_K$ amounts to a choice of a primitive $m$-th root of unity in $K$.
    Our standing assumption of virtual $\vecn$-orientability means that $\cC$ is $(\Fp,\chrHeight_p)$-orientable up to a faithful extension.

    \begin{alphThm}[Kummer theory,~\cref{thm:kummer}]
    \label{alphthm:Kummer-theory}
        Let $R$ be a connective $\vecn$-finite commutative ring spectrum, and let $\cC$ be a presentably symmetric monoidal $\infty$-semiadditive category equipped with an $(R,\vecn)$-orientation.
        For every connective $\vecn$-finite $R$-module $M$, the Thom construction (i.e.\ colimit) induces a natural isomorphism
        \begin{equation*}
            \Th \colon \Map_{\cnSp}(M,\cC\units) \;\isotoo\; \Gal_{\B\ndual[\vecn]{M}}(\cC),
        \end{equation*}
        where $\cC\units$ denotes the Picard spectrum of $\cC$.
    \end{alphThm}

    Johnson-Freyd and Reutter have independently announced a higher Kummer theorem in a different setting, together with analogues of some of the consequences we derive below. We compare their results with ours in~\cref{subsec:intro-JF-R}.

    To prove~\cref{alphthm:Kummer-theory}, we use that the $(R,\vecn)$-orientation of $\cC$ induces an $(R,\vecn{+}1)$-orientation of $\ModC$~\cite[Corollary~5.16]{BCSY-Fourier}.
    For a connective $\vecn$-finite $R$-module $M$, we have $\ndual[\vecn{+}1]{M} \simeq \Sigma \ndual[\vecn]{M}$.
    Then, using the adjunction $\cC[-] \dashv (-)\units$, the Fourier transform of $\ModC$, and the corepresentability of Galois extensions~\cite[Theorem~2.37]{Keidar-2026-coGalois}, we get an isomorphism
    \begin{equation*}
        \Map_{\cnSp}(M, \cC\units) \;\simeq\; \MapCo(\cC[M], \cC) \;\xisogets{\cF}\; \MapCo(\cC^{\B\ndual[\vecn]{M}}, \cC) \;\simeq\; \Gal_{\B\ndual[\vecn]{M}}(\cC).
    \end{equation*}
    Tracing these isomorphisms identifies the underlying algebra of the extension corresponding to a map $M \to \cC\units$ with its Thom construction.

    \begin{example}[\cref{cor:super-is-Galois}]
    \label{exm:super-objects}
        Let $K$ be a field of characteristic $0$.
        The primitive root of unity $-1 \in K$ gives $\Vect_K$ a $(\ZZ/2,0)$-orientation, and hence $\ModC[\Vect_K]$ a $(\ZZ/2,1)$-orientation.
        Applying Kummer theory to the map 
        \begin{equation*}
            \ZZ/2 \;\xtoo{\Sq^2}\; \Sigma^2\ZZ/2 \;\xtoo{-1}\; \ModC[\Vect_K]\units
        \end{equation*}
        exhibits $\sVect_K$ as a $\B^2\ZZ/2$-Galois extension of $\Vect_K$.
        More generally, the analogous map gives the category $\s\cC$ of super objects for any $K$-linear $\cC$.
    \end{example}

    \begin{example}[\cref{cor:roots-of-double-suspension-galois}]
    \label{exm:roots}
        Let $K$ be a field of characteristic $0$ with a primitive $m$-th root of unity, giving $\ModC[\D(K)]$ a $(\ZZ/m, 1)$-orientation.
        The invertible object $\Sigma^2 K \in \D(K)\units$ is strict, that is, it extends to a map of connective spectra $\ZZ \to \D(K)\units$.
        Applying Kummer theory to the composite 
        \begin{equation*}
            \ZZ/m \;\xtoo{\beta}\; \Sigma\ZZ \;\too\; \ModC[\D(K)]\units,
        \end{equation*}
        where $\beta$ is the Bockstein map, gives a $\B^2\ZZ/m$-Galois extension $\D(K)[\sqrt[m]{\Sigma^2 K}]$ of $\D(K)$, obtained by adjoining an $m$-th root of $\Sigma^2 K$.
        If $K$ contains all roots of unity, these assemble into a $\B^2\Zhat$-pro-Galois extension $\D(K)[\sqrt[\infty]{\Sigma^2 K}]$.
    \end{example}

    % -----------------------------------------------------------------------------
    \subsubsection*{Galois-closedness}
    % -----------------------------------------------------------------------------

    Let $\cC$ be virtually $\vecn$-orientable.
    We say that $\ounit_{\cC}$ is Galois-closed in $\cC$ if $\Pi\cC$ is contractible.
    Assume that $\Pi\cC$ is $1$-connected, that is, all $1$-finite Galois extensions of $\ounit_{\cC}$ are trivial.
    Since simply connected $(\vecn{+}1)$-finite animae are built from the animae $\B^{\chrHeight_p{+}1}\Cp$ by finite limits and extensions, $\ounit_{\cC}$ is Galois-closed as soon as there are no nontrivial $\B^{\chrHeight_p{+}1}\Cp$-Galois extensions of $\ounit_{\cC}$, for every prime $p$.
    Using Kummer theory, we deduce:

    \begin{theorem}[\cref{cor:1-connected-and-mup}]
    \label{thm:intro-Galois-closed-via-Cp}
        Let $\cC$ be virtually $\vecn$-orientable, and assume that $\Pi\cC$ is $1$-connected. Then $\ounit_{\cC}$ is Galois-closed in $\cC$ if and only if
        \begin{equation*}
            \Map_{\cnSp}(\Cp, \cC\units) \;\simeq\; \B^{\chrHeight_p{+}1}\Cp \qquad \text{for every prime $p$}.
        \end{equation*}
    \end{theorem}

    More generally, under the simply-connectedness assumption, the Picard spectrum controls all Galois extensions in $\cC$. Maps from connective $\pi$-finite spectra to it depend only on its $\pi$-torsion.
    We let $\Sp\pitor \subseteq \cnSp$ be the full subcategory of connective spectra generated under colimits by $\pi$-finite spectra~\cite[Definition~6.52]{BCSY-Fourier}. The inclusion admits a right adjoint $(-)\pitor \colon \cnSp \to \Sp\pitor$ and we denote 
    \begin{equation*}
        \mu_{\SS}(\cC) \;\coloneq\; (\cC\units)\pitor, \qquad \mu_{\SS}(\ounit_{\cC}) \;\coloneq\; (\ounit_{\cC}\units)\pitor \;\simeq\; \Omega \mu_{\SS}(\cC).
    \end{equation*}

    We obtain the following strong relation between Galois-closedness and the Brown--Comenetz dual:
    \begin{proposition}[\cref{prop:Galois-closure-iff-In}]
    \label{prop:intro-Galois-and-In}
        Let $\cC$ be virtually $\vecn$-orientable, and assume that $\Pi\cC$ is $1$-connected. Then
        \begin{enumerate}[label=(\arabic*)]
            \item\label{item:intro-In=>closed} If $\mu_{\SS}(\cC) \simeq \In[\vecn{+}1]$, then $\ounit_{\cC}$ is Galois-closed in $\cC$.
            \item\label{item:intro-closed=>In} If $\ounit_{\cC}$ is Galois-closed in $\cC$, then $\mu_{\SS}(\ounit_{\cC}) \simeq \In[\vecn]$.
        \end{enumerate}
    \end{proposition}
    The first is a direct consequence of~\cref{thm:intro-Galois-closed-via-Cp}, and the second is a higher analogue of the fact that if a field is Galois-closed then it contains all roots of unity.

    \begin{remark}[Stefanich rings]
    \label{rmrk:intro-Stefanich}
        A Stefanich ring~\cite{Scholze-2026-Gestalten} is a sequence $\cR = (\cR_0,\cR_1,\dots)$ of presentably symmetric monoidal $k$-categories $\cR_k$ with identifications $\Omega\cR_{k{+}1} \simeq \cR_k$.
        If $\cR_1$ is virtually $\vecn$-orientable, the Galois animae of the $\cR_k$ assemble into a pro-$\pi$-finite anima $\Pi_{<\infty}\cR$ and their $\pi$-torsion units into a spectrum $\mu_{\SS}(\cR)$.
        If $\Pi\cR_1$ is also $1$-connected, the preceding proposition takes the simpler form~(\cref{sec:rational-gestalten})
        \begin{equation*}
            \Pi_{< \infty} \cR \simeq \pt \;\iff\; \mu_{\SS}(\cR) \simeq \Sigma^{\vecn} I_{\QQ/\ZZ}.
        \end{equation*}
    \end{remark}

    \begin{remark}[Universal targets]
        Freed and Hopkins proposed $\Sigma^n I_{\CC\units}$ as a universal target for invertible $n$-dimensional extended topological field theories~\cite[\S5.3]{Freed-Hopkins-2021-reflection}.
        Hopkins further suggested that its connective cover should be the Picard spectrum of a universal target for $n$-dimensional field theories (see~\cite[(0.11)]{Freed-Scheimbauer-Teleman-2026-TFTs}).
        By~\cref{prop:intro-Galois-and-In}, if $\cC$ is virtually $(n{-}1)$-orientable and Galois-closed in $\ModC$, then
        \begin{equation*}
            \mu_{\SS}(\cC) \;\simeq\; \In \;\simeq\; (\tau_{\ge 0}\Sigma^n I_{\CC\units})\pitor.
        \end{equation*}
        This gives some evidence for considering Galois-closed categories as presentable universal targets. For example, when $n = 1$, both $\sVect_{\CC}$ and $\s\D(\CC)\cn$ satisfy this condition~(\cref{alphthm:Galois-closure-of-categorifications}).
        The search for universal targets for semisimple topological field theories is a central motivation for Johnson-Freyd and Reutter's work on higher Galois theory in the non-presentable setting (see~\cref{subsec:intro-JF-R}).
    \end{remark}

    % -----------------------------------------------------------------------------
    \subsubsection*{The cyclotomic local system}
    % -----------------------------------------------------------------------------

    Let $K$ be a field of characteristic $0$.
    The roots of unity $\mu_{\infty}(K\sep) \simeq \QQ/\ZZ$ admit an action by the absolute Galois group $\G_K$ with fixed points the roots of unity in $K$.
    More generally, for $\cC$ virtually $\vecn$-orientable, $\mu_{\SS}(\ounit_{\cC}\sep)$ is naturally a $\Pi\cC$-local system, which we call the \emph{cyclotomic local system of $\cC$}, with fibers isomorphic to $\In[\vecn]$ and global sections $\mu_{\SS}(\ounit_{\cC})$.
    When $\Pi\cC$ is a pro-anima, one has to consider continuous analogues of fibers and global sections. We refer to~\cref{subsec:cyclotomic-map} for details.

    In particular, the cyclotomic local system $\mu_{\SS}(\cC\sep)$ of $\ModC$ has fibers $\In[\vecn{+}1]$ and global sections $\mu_{\SS}(\cC)$.
    Evaluating at a point $a \in \lim\Pi\ModC$ gives the \emph{cyclotomic homomorphism}
    \begin{equation*}
        \varphi_{\cC,a} \colon \mu_{\SS}(\cC) \;\too\; \In[\vecn{+}1].
    \end{equation*}
    When the height is constant and $\Pi\cC$ is concentrated in its top degree, for example when $\cC$ is itself a categorification of a category with Galois-closed unit, the cyclotomic homomorphism determines the remaining layer.

    \begin{theorem}[\cref{thm:fiber-of-cyclotomic-homomorphism,cor:Galois-closure-as-Thom}]
    \label{thm:intro-fiber-of-cyclotomic-homomorphism}
        Let $\chrHeight \geq 1$ and let $\cC$ be virtually $\chrHeight$-orientable with $\Pi\cC \simeq \B^{\chrHeight{+}1}\pi$ for a profinite abelian group $\pi$.
        Then the Pontryagin dual $\widehat{\pi}$ is the fiber of $\varphi_{\cC,a}$ in connective spectra.
        Under Kummer theory, the fiber inclusion gives the Galois closure
        \begin{equation*}
            \ounit_{\cC}\sep \;\simeq\; \Th(\widehat{\pi} \too \mu_{\SS}(\cC)).
        \end{equation*}
    \end{theorem}

% ==============================================================================
\subsection{Ideas of the proofs}
\label{subsec:intro-proof-ideas}
% ==============================================================================

    % -----------------------------------------------------------------------------
    \subsubsection*{$\Kn$-local Galois theory}
    % -----------------------------------------------------------------------------

    We start by showing that $\En$ is Galois-closed in $\SpKn$~(\cref{thm:En-is-Galois-closed}, cf.~\cite[Theorem~7.8]{BCSY-Fourier}). Indeed, by~\cref{thm:intro-Galois-closed-via-Cp} it is enough to show that $\Map_{\cnSp}(\Cp, \ModEn\units) \simeq \B^{\chrHeight{+}1}\Cp$, which is~\cite[Proposition~8.14]{Burklund-Schlank-Yuan-2022-Nullstellensatz}.
    This does not imply~\cref{alphthm:En-Galois-closed} since this is a claim about $\En$ as a commutative algebra in $\SpKn$, while the pro-Galois extension $\SSKn \to \En$ considers $\En$ as an ind-algebra in $\SpKn$.

    To relate the two claims, we use the hyperdescent of $\En$ in $\SpKn$, in the categorical form established by Mor~\cite[Theorems~3.1 and~3.3]{Mor-2023-Picard}. It provides a hypersheaf of categories $\ModcEn$ on the pro\'etale site of $\extMorStb$ with special fiber $\ModEn$ and global sections $\SpKn$.

    For an $(\chrHeight\delta_p{+}1)$-finite anima $A$, corepresentability~\cite[Theorem~2.37]{Keidar-2026-coGalois} makes $\Gal_A(\ModcEn)$ a hypersheaf of animae with global sections $\Gal_A(\SpKn)$, and it suffices to identify it with the constant sheaf with value $A$, whose global sections are $\Map_{\ProAn}(\B\extMorStb, A)$.
    Since every object of the site is covered by a free one $\extMorStb \times T$, with $T$ a profinite set~\cite[Lemma~2.10]{Mor-2023-Picard}, and $\ModcEn$ takes the value $\Shv(T;\ModEn)$ on it~\cite[Proof of Proposition~3.9, steps~(1)--(2)]{Mor-2023-Picard}, this amounts to showing that
    \begin{equation*}
        \Map_{\ProAn}(T,A) \;\too\; \Gal_A(\Shv(T;\ModEn))
    \end{equation*}
    is an isomorphism.
    We prove this by induction on the Postnikov tower of $A$~(\cref{prop:Galois-En-over-profinite-sets}).
    For $1$-finite $A$, the universal property of the Lubin--Tate functor~\cite[Theorem~2.38]{Burklund-Schlank-Yuan-2022-Nullstellensatz} reduces the claim to classical Galois theory over the algebraically closed field $\Fpbar$.
    For the higher stages, Kummer theory reduces it to a computation of the Picard spectrum of $\Shv(T;\ModEn)$, which we carry out using a resolution by spectra with countable homotopy groups.
    \medskip
    Closely related to $\SpKn$ is the category $\SpTn$ of $\Tn$-local spectra.
    Here $\Tn = F[\vn^{-1}]$ is the telescope of a $v_n$-self-map of a finite spectrum $F$ of type $n$.
    Like $\SpKn$, the category $\SpTn$ is $\infty$-semiadditive and virtually $\chrHeight\delta_p$-orientable.
    Announced work of Burklund, Clausen and Levy shows that $\SpTn$ has the same $1$-truncated Galois theory as $\SpKn$, with $1$-finite Galois closure again $\En$.
    The algebra $\En$ is also Galois-closed in $\SpTn$, since its module category agrees with that in $\SpKn$.
    However, for $\chrHeight \ge 2$, hyperdescent along $\SSTn \to \En$ fails, as follows from the disproof of the telescope conjecture~\cite{Burklund-Hahn-Levy-Schlank-2023-Telescope}, so the argument above does not determine $\Pi\SpTn$.

    \begin{question}
        Is $\Pi \SpTn \simeq \B\extMorStb$?
    \end{question}

    % -----------------------------------------------------------------------------
    \subsubsection*{Categorified rational categories}
    % -----------------------------------------------------------------------------

    Let $K$ be a separably closed field of characteristic $0$ and let $\cC$ be one of $\Vect_K$, $\D(K)\cn$ or $\D(K)$.
    Writing $\Pi\ModC \simeq \B^2\pi$, we have by~\cref{thm:intro-fiber-of-cyclotomic-homomorphism}
    \begin{equation*}
        \widehat{\pi} \;\simeq\; \fib\big(\mu_{\SS}(\ModC) \too \In[2]\big).
    \end{equation*}
    In all three cases $\pi_0\ModC\units = 0$ by~\cite[Theorem~1.0.1, Corollary~1.0.6 and Theorem~1.0.7]{Stefanich-2023-fully-dualizable}.

    For $\cC = \Vect_K$ or $\D(K)\cn$, there are no nontrivial invertible objects in $\cC$.
    Hence $\ModC\units \simeq \Sigma^2 K\units$, and taking $\pi$-torsion gives $\mu_{\SS}(\ModC) \simeq \Sigma^2\QQ/\ZZ$.
    The cyclotomic homomorphism is the $2$-connective cover map of $\In[2]$, with fiber $\ZZ/2$ in connective spectra.
    The fiber inclusion is the map defining super objects in~\cref{exm:super-objects}, so $\cC\sep \simeq \s\cC$.

    For $\cC = \D(K)$, the suspension of $K$ generates $\pi_0\cC\units \simeq \ZZ$.
    Thus $\tau_{\le 1}\ModC\units \simeq \Sigma\ZZ$, whose $\pi$-torsion is $\QQ/\ZZ$.
    The cyclotomic homomorphism is still an isomorphism on $2$-connective covers, so its fiber fits into an exact sequence
    \begin{equation*}
        0 \;\too\; \ZZ/2 \;\too\; \widehat{\pi} \;\too\; \QQ/\ZZ \;\too\; 0.
    \end{equation*}
    If this sequence split, there would be four $\B^2\ZZ/2$-Galois extensions of $\D(K)$ up to isomorphism.
    Kummer theory gives only two, the trivial extension and $\s\D(K) \simeq \D(K)[\sqrt{\Sigma^2 K}]$.
    Hence $\widehat{\pi} \simeq \QQ/\ZZ$ and the fiber inclusion is the map of~\cref{exm:roots}, proving~\cref{alphthm:Galois-closure-of-categorifications}.

% ==============================================================================
\subsection{Relation to other works}
\label{subsec:intro-JF-R}
% ==============================================================================

    The comparison with the work of Johnson-Freyd and Reutter is most direct in the setting of Stefanich rings~(\cref{rmrk:intro-Stefanich}).
    These may be viewed as presentable coconnective categorical spectra.
    Johnson-Freyd and Reutter work with Cauchy-complete additive coconnective categorical spectra over $\QQ$, corresponding to the case $\vecn = 0$.
    In this setting they have announced a higher Kummer theorem and the characterization of Galois-closedness in~\cref{rmrk:intro-Stefanich}.
    The inductive construction of the Galois closure using~\cref{thm:intro-fiber-of-cyclotomic-homomorphism} is the same in both settings.

    An advantage of working with small categories is that one can carry the computations considerably further. For example, computing $\Pi_{<\infty} \Vect_{\CC}$ by our methods requires a classification of invertible $\CC$-linear $n$-presentable categories for arbitrary $n$, which seems out of reach at present.
    In the Cauchy-complete setting, Johnson-Freyd and Reutter have announced, using ideas from surgery theory, a description of the higher homotopy groups of the fiber of the cyclotomic character in terms of $\L$-theory of $\pi$-finite spectra.

    While both give $\B^2\ZZ/2$ as the $2$-truncation of the Galois animae of $\Vect_{\CC}$, we do not know how to compare the two Galois animae in general.

% ==============================================================================
\subsection{Organization}
% ==============================================================================
    In~\cref{sec:virutal-orientability}, we recall Galois extensions, affineness, higher semiadditivity and virtual orientability, and introduce multi-finite animae, allowing the truncation bound to vary with the prime.
    In~\cref{sec:semiadditive-Galois}, we construct the Galois anima, study its behavior under categorification and along Galois extensions, and develop higher Kummer theory, proving~\cref{alphthm:Galois-anima,alphthm:Kummer-theory}.
    In~\cref{sec:connectedness-and-Galois-closure}, we study Galois-closedness, relate it to $\pi$-torsion units and the Brown--Comenetz dual, and construct the cyclotomic local system.
    In~\cref{sec:rational-gestalten}, we extend these results to Stefanich rings.
    In~\cref{sec:chromatic}, we prove~\cref{alphthm:En-Galois-closed}.
    Finally, in~\cref{sec:Galois-rational}, we compute the Galois closures of rational categories, proving~\cref{alphthm:Galois-closure-of-categorifications}, and show that $\ModEnull$ is Galois-closed.

% ==============================================================================
\subsection{Conventions}
% ==============================================================================
    We use the following terminology and notation:
    \begin{itemize}
        \item We fix a regular uncountable cardinal $\kappa$ and choose $\Pr = \PrL_{\kappa}$. We write $\FunL$ for the internal functor category in $\Pr$. Equivalently these are colimit preserving functors that preserve $\kappa$-compact objects.
        \item For $\cC \in \CAlg(\Pr)$ we denote its module category by $\ModC = \Mod_{\cC}(\Pr)$.
        \item For a closed monoidal category $\cC$ we denote the internal hom by $\hom_{\cC}$. 
        \item $\Cat$ denotes the category of small categories.
        \item $\An$ is the category of animae (or spaces, homotopy types, groupoids).
        \item We identify the category of connective spectra $\cnSp$ with the category of grouplike commutative monoids in $\An$. In particular, for a connective spectrum $X$ we denote by $X$ also its underlying anima and trust the reader to distinguish by context.
        \item We denote the internal hom in spectra by $\hom_{\Sp}(X,Y)$, and the internal hom in connective spectra by $\hom(X,Y) = \tau_{\ge 0}\hom_{\Sp}(X,Y)$. For spectra $X,Y$, we write $[X,Y] = \pi_0\hom_{\Sp}(X,Y)$.
        \item We denote by $\Omega \colon \cnSp \to \cnSp$ the loops functor of connective spectra. We distinguish it from $\Sigma^{-1} \colon \Sp \to \Sp$.
        \item For a ring spectrum $R \in \Alg(\Sp)$ we denote its category of left modules by $\D(R) = \LMod_R(\Sp)$. We write $\hom_R(X,Y)$ for the connective $R$-linear mapping spectrum and $\hom_{\D(R)}(X,Y)$ for the full mapping spectrum.  
        \item All Galois extensions are assumed to be faithful.      
    \end{itemize}

% ==============================================================================
\subsection{Acknowledgments}
% ==============================================================================
    I am deeply grateful to Tomer Schlank for many inspiring conversations, which shaped several of the central ideas of this paper.
    I am indebted to Shaul Ragimov for many conversations, for his help with much of the mathematics, and for answering phone calls about silly math questions.
    I thank Shay Ben-Moshe, Bastiaan Cnossen, Sil Linskens, Niko Naumann, Leor Neuhauser, Maxime Ramzi and Lior Yanovski for helpful discussions, and the \emph{What the Helles} group for their help with~\cref{subsec:stable-rational}.
    I thank Shay Ben-Moshe and Lior Yanovski for helpful comments on previous versions.

    This work was partially supported by the CRC 1785 Generalised Motivic Methods in Geometry (Universit\"at Regensburg, funded by the DFG).

    % -----------------------------------------------------------------------------
    \subsubsection*{AI disclosure.}  
    % -----------------------------------------------------------------------------

    Most of the mathematics in this paper was developed without the use of AI. I later benefited from discussions with AI models, in particular in~\cref{sec:chromatic}. \cref{lem:countable-tower-over-profinite-sets} and its proof are originally due to an AI model. 
    All the mathematics was written by me. AI was used to improve grammar and prose, and to proofread the paper, in which it identified some minor errors.

% ==============================================================================
% ==============================================================================
\section{Virtual orientability}
\label{sec:virutal-orientability}
% ==============================================================================
% ==============================================================================

This section collects the preliminaries for the construction of Galois animae and higher Kummer theory~(\cref{alphthm:Galois-anima,alphthm:Kummer-theory}).
The construction of Galois animae requires dualizability and affineness hypotheses, supplied by higher semiadditivity and virtual orientability, respectively.
For higher Kummer theory, orientability replaces the classical assumption of admitting roots of unity.

We begin in~\cref{subsec:galois-and-affineness} with the definitions of Galois extensions and affineness, together with the general classification theorems.
We then introduce multi-finite animae and their truncations in~\cref{subsec:multi-finite}, allowing the truncation bound to vary with the prime.
Finally, in~\cref{subsec:orientability}, we recall higher semiadditivity, orientability, and cyclotomic extensions.

% ==============================================================================
\subsection{Galois theory and affineness}
\label{subsec:galois-and-affineness}
% ==============================================================================
    We recall the basic definitions of Galois theory and the classification results of~\cite{Keidar-2026-coGalois}.
    These classification theorems are the main input for the theory developed in the following sections.

    Let $\cC \in \CAlg(\Pr)$, $A \in \An$ and $R \in \CAlg(\cC)^A$. Denote by $A \colon A \to \pt$, $\Delta \colon A \to A \times A$ the terminal and diagonal maps.
    Denote by $\boxtimes$ the isomorphism $\cC^A \otimes_{\cC} \cC^A \isoto \cC^{A \times A}$.
    \begin{definition}[{\cite[Definition~2.25]{BCSY-Fourier}}]
    \label{def:galois}
        We say that $R$ is an $A$-Galois extension (of $\ounit_{\cC}$) in $\cC$ if
        \begin{enumerate}[label=(G\arabic*)]
            \item\label{cond:Galois-1} The mate $\ounit_{\cC} \to A_*R$ of the unit $A^* \ounit_{\cC} \to R$ is an isomorphism.
            \item\label{cond:Galois-2} The mate $R \boxtimes R \to \Delta_* R$ of the multiplication $\Delta^*(R \boxtimes R) = R \otimes R \to R$ is an isomorphism.
            \item\label{cond:faithful} $R$ is \emph{faithful}: the functor $R \otimes - \colon \cC \to \cC^A$ is conservative.
        \end{enumerate}
    \end{definition}

    \begin{warn}
        Throughout this paper, Galois extensions are assumed to be faithful (condition~\labelcref{cond:faithful}). In the usual terminology, faithfulness is an additional condition.
    \end{warn}

    For a group $G$, the case $A = \BG$ recovers Rognes' definition of faithful Galois extensions with group $G$~\cite[Definitions~4.1.3,~4.3.1]{Rognes-2008-Galois}.

    \begin{definition}
        Let $\cC \in \CAlg(\Pr)$ and $A \in \An$. We denote by $\Gal_A(\cC) \subseteq \CAlg(\cC)^{A,\simeq}$ the anima of $A$-Galois extensions in $\cC$.
    \end{definition}

    Fix a base category $\basecat \in \CAlg(\Pr)$. The main theorem of~\cite{Keidar-2026-coGalois} shows that, under dualizability assumptions, the functor $\Gal_A$ is corepresentable in $\basecat$-algebras.

    \begin{definition}
        Let $A$ be an anima.
        \begin{enumerate}
            \item $A$ is said to be $\basecat$-dualizable if the constant colimit $\ounit_{\basecat}[A]$ is dualizable in $\basecat$.
            \item $A$ is said to be \COB-dualizable if the path anima $\Path_{ab} A$ is $\basecat$-dualizable for all $a,b \in A$.
        \end{enumerate}
    \end{definition}

    \begin{example}
        For $A = \BG$, $A$ is \COB-dualizable precisely when $G$ is $\basecat$-dualizable.
    \end{example}

    % \begin{definition}
    \begin{definition}[{\cite[\S3.1]{Keidar-2026-coGalois}}]
        Let $A$ be \COB-dualizable. The trivial $A$-Galois extension at $a \in A$ in $\basecat$ is the local system $\triv_{A,a} \in \Gal_A(\basecat)$ defined by
        \begin{equation*}
            (\triv_{A,a})_b \;=\; \ounit_{\basecat}^{\Path_{ab} A} \;\simeq\; \begin{cases}
                \ounit_{\basecat}^{\Omega_a A}, & a \sim b \\
                0, & a \not\sim b.
            \end{cases}
        \end{equation*}
    \end{definition}

    \begin{definition}
        Let $A$ be \COB-dualizable. The trivial Galois extensions assemble to an $A$-local system of $A$-Galois extensions $\triv \colon A \to \Gal_A(\basecat)$, sending $a \in A$ to $\triv_{A,a}$.
        This in turn is an $A$-Galois extension in $\basecat^A$ denoted $\triv_A \simeq \Delta_* A^* \ounit_{\basecat}$.
    \end{definition}

    \begin{theorem}[{\cite[Theorem~2.37]{Keidar-2026-coGalois}}]
    \label{thm:corepresentability}
        Let $\cC \in \CAlgB$ and let $A$ be a \COB-dualizable anima. There is an isomorphism of animae, natural in $\cC$ and $A$
        \begin{equation*}
            \begin{split}
                \MapBo(\basecat^A, \cC) & \;\isotoo\; \Gal_A(\cC) \\
                F & \;\longmapsto\; F^A(\triv_A),
            \end{split}
        \end{equation*}
        where $F^A \colon \basecat^{A \times A} \to \cC^A$ applies $F$ pointwise.
    \end{theorem}

    Under additional \emph{affineness} assumptions, corepresentability allows us to classify Galois extensions by a pro-anima.
    
    Let $\cC \in \CAlg(\Pr)$ and $f \colon A \to B$ be a map of animae. The lax symmetric monoidal functor $f_* \colon \cC^A \to \cC^B$ sends algebras to algebras and modules to modules. Since $\cC^A \simeq \Mod_{A^* \ounit_{\cC}}(\cC^A)$, this functor factors through
    \begin{equation*}
        f_{\scriptscriptstyle\bigstar} \colon \cC^A \;\too\; \Mod_{f_* A^* \ounit_{\cC}} (\cC^B).
    \end{equation*}

    \begin{definition}
    \label{def:affineness}
        We say that $f \colon A \to B$ is $\cC$-affine if $f_{\scriptscriptstyle\bigstar}$ is an isomorphism.
    \end{definition}

    In particular, an anima $A$ is said to be $\cC$-affine if the terminal map $A \to \pt$ is.

    Fix now a small full subcategory $\cT \subseteq \An$ which is closed under finite limits and consists of truncated animae that are \COB-dualizable and $\ModB$-affine.

    \begin{theorem}[{\cite[Theorem~4.1]{Keidar-2026-coGalois}}]
    \label{thm:prorepresentability}
        Let $\cC \in \CAlgB$. There exists a pro-anima $\Pi_{\cT} \cC \in \Pro(\cT)$ prorepresenting Galois extensions:
        \begin{equation*}
            \Gal_A(\cC) \;\simeq\; \Map_{\ProAn}(\Pi_{\cT} \cC, A)
        \end{equation*}
        naturally in $A \in \cT$.
    \end{theorem}

    % -----------------------------------------------------------------------------
    \subsubsection*{Pro-Galois extensions}
    % -----------------------------------------------------------------------------

    Both classification theorems extend to pro-Galois extensions. To formulate corepresentability for these extensions, we first extend local systems to pro-animae.

    \begin{definition}
    \label{def:continuous-objects}
        Let $\cC \in \CAlg(\Pr)$. The functor of continuous local systems
        \begin{equation*}
            \cC^{(-)}_{\cts} \colon (\ProAn)\op \;\too\; \CAlgC
        \end{equation*}
        is the filtered-colimit-preserving functor extending $\cC^{(-)} \colon \An\op \to \CAlgC$.
        For $A = \qlimi A_i$, we have
        \begin{equation*}
            \cC^A_{\cts} \;\simeq\; \colim_i \cC^{A_i},
        \end{equation*}
        where the colimit is taken in $\CAlgC$.
    \end{definition}

    As a category, $\cC^A_{\cts} \simeq \lim_i \cC^{A_i}$, with transition functors $(p_{ij})_*$ for $p_{ij} \colon A_i \to A_j$.
    Thus a continuous local system is a system $(X_i \in \cC^{A_i})$ with compatible isomorphisms $(p_{ij})_* X_i \simeq X_j$.

    \begin{definition}
    \label{def:pro-Galois-extensions}
        Let $\cC \in \CAlgB$ and $A = \qlimi A_i \in \Pro(\cT)$. An \emph{$A$-pro-Galois extension} is a compatible system of $A_i$-Galois extensions $R_i$, with isomorphisms $(p_{ij})_* R_i \simeq R_j$ for every transition map $p_{ij} \colon A_i \to A_j$.
        We denote their anima by
        \begin{equation*}
            \ProGal_A(\cC) \;\coloneq\; \lim_i \Gal_{A_i}(\cC).
        \end{equation*}
    \end{definition}

    \begin{corollary}[{\cite[Proposition~4.22]{Keidar-2026-coGalois}}]
    \label{cor:prorepresentability-pro-objects}
        For $\cC \in \CAlgB$ and $A \in \Pro(\cT)$, there are natural isomorphisms
        \begin{equation*}
            \ProGal_A(\cC) \;\simeq\; \MapBo(\basecat^A_{\cts}, \cC) \;\simeq\; \Map_{\ProAn}(\Pi_{\cT} \cC, A).
        \end{equation*}
    \end{corollary}
    \begin{proof}
        All three functors preserve cofiltered limits in $A$ and agree on $\cT$ by~\cref{thm:corepresentability,thm:prorepresentability}.
    \end{proof}

    \begin{corollary}[{\cite[Corollary~4.23]{Keidar-2026-coGalois}}]
    \label{prop:pim-right-adjoint}
        The functor $\Pi_{\cT} \colon \CAlgB \to \Pro(\cT)\op$ is right adjoint to $\basecat^{(-)}_{\cts} \colon \Pro(\cT)\op \to \CAlgB$.
    \end{corollary}

    \begin{definition}
    \label{def:locsys}
        Let $\LocSys(\cC)$ be the category of pairs $(A,X)$ with $A \in \An$ and $X \in \cC^A$. A morphism $(f,\phi) \colon (A,X) \to (B,Y)$ consists of a map $f \colon B \to A$ and a map $\phi \colon f^*X \to Y$.
        An \emph{ind-local system} is an object of $\Ind\LocSys(\cC)$.
    \end{definition}

    For a continuous local system $X=(X_i) \in \cC^A_{\cts}$, the counit maps
    \begin{equation*}
        p_{ij}^*X_j \;\simeq\; p_{ij}^*(p_{ij})_*X_i \;\too\; X_i
    \end{equation*}
    define a filtered diagram of pairs $(A_i,X_i)$. Its formal colimit $\qcolimi(A_i,X_i)$ is the associated ind-local system~\cite[Remark~4.25]{Keidar-2026-coGalois}.
    In particular, a pro-Galois extension is naturally an ind-local system of commutative algebras.

% ==============================================================================
\subsection{Multi-finite animae}
\label{subsec:multi-finite}
% ==============================================================================

    Semiadditive height can vary with the prime~\cite{CSY-ambiheight}. 
    We therefore consider $\pi$-finite animae with a separate truncation bound at each prime.
    One can instead work prime by prime, but for non-simply connected animae this loses the interaction between the different primes.
    We introduce notation for treating all primes simultaneously.
    
    \begin{definition}
        Let $\PP$ denote the set of prime numbers. A connectivity function is a map
        \begin{equation*}
            \begin{split}
                \vecm \colon \PP & \;\too\; \ZZ_{\ge -2} \cup \{\infty\} \\
                p & \;\mapsto\; \sadeg_p.
            \end{split}
        \end{equation*}
        When it lands in $\ZZ_{\ge 0} \cup \{\infty\}$, we also call it a height function.
    \end{definition}

    \begin{definition}
        Let $\vecm$ be a connectivity function. A $\pi$-finite anima $A$ is called $\vecm$-finite if for every prime $p$:
        \begin{itemize}
            \item If $\sadeg_p = -2$ then $A$ is $-2$-truncated, i.e.\ contractible.
            \item If $\sadeg_p = -1$ then $A$ is $-1$-truncated, i.e.\ either contractible or empty.
            \item For any $a \in A$ and $k > \max\{\sadeg_p,0\}$, the homotopy group $\pi_k(A, a)$ is prime to $p$.
        \end{itemize}
        We denote the full subcategory spanned by the $\vecm$-finite animae by $\Anpi[\vecm] \subseteq \An$.
    \end{definition}

    \begin{example}
        If $\sadeg_p = \sadeg$ is constant for all $p$, then $\vecm$-finite animae are $\sadeg$-finite animae, i.e.\ $\sadeg$-truncated $\pi$-finite animae.
    \end{example}

    We accordingly adopt the following notation.
    \begin{notation}
        For $\sadeg \in \ZZ_{\ge -2} \cup \{\infty\}$, we also write $\sadeg$ for the constant connectivity function with value $\sadeg$.
    \end{notation}

    \begin{example}
    \label{exm:m-finite-at-a-single-prime}
        Fix a subset $P \subseteq \PP$ and let $\sadeg \in \ZZ_{\ge -2} \cup \{\infty\}$. 
        Let $\sadeg \delta_P$ be the function
        \begin{equation*}
            (\sadeg \delta_P)_{\ell} \;=\; \begin{cases}
                \sadeg, & \ell \in P, \\
                0, & \ell \notin P.
            \end{cases}
        \end{equation*}
        For $P = \{p\}$ we write $\delta_p = \delta_{\{p\}}$.
        Then $\sadeg \delta_p$-finite animae are $\sadeg$-finite $p$-animae, as used in~\cite[Section~3.1]{CSY-ambiheight}. If $\sadeg = \infty$, then $\sadeg \delta_p$-finite animae are $\pi$-finite $p$-animae.
    \end{example}

    \begin{notation}
        Let $\vecm, \vec{k}$ be two connectivity functions. We write $\vecm \le \vec{k}$ to mean $\sadeg_p \le k_p$ for all primes $p$.
    \end{notation}

    \begin{definition}
    \label{def:pro-truncation}
        The inclusion $\Anpi[\vecm] \into \Anpi$ preserves finite limits~(\cref{cor:m-finite-closed-under-limits}). Hence $\Pro\Anpi[\vecm] \into \Pro\Anpi$ admits a left adjoint, which we call the $\vecm$-truncation and denote by
        \begin{equation*}
            \tau_{\le \vecm} \colon \Pro\Anpi \;\too\; \Pro\Anpi[\vecm].
        \end{equation*}
    \end{definition}

    \begin{example}
        Assume $\sadeg_p = \sadeg$ is constant. Then $\tau_{\le \vecm} = \tau_{\le \sadeg}$ is the usual truncation functor.
    \end{example}

    Although the $\vecm$-truncation functor is defined only on the level of pro-$\pi$-finite animae, it sends \emph{nilpotent} $\pi$-finite animae to $\pi$-finite animae.
    We prove this using the nullification functors of Bousfield and Dror Farjoun~\cite{Bousfield-1997-homotopical-localizations,Dror-Farjoun-1996-cellular}.
    \begin{definition}
        Let $W \in \An$. We say that $A \in \An$ is $W$-local if the natural map
        \begin{equation*}
            A \;\too\; \Map(W, A)
        \end{equation*}
        is an isomorphism. 
        The full subcategory of $W$-local animae is reflective. We denote the left adjoint to its inclusion by $\L_W$ and call it the $W$-nullification, or $W$-localization, functor.
    \end{definition}

    \begin{example}
        For $n \ge -2$, an anima $A$ is $S^{n{+}1}$-local if and only if it is $n$-truncated. The localization functor $\L_{S^{n{+}1}}$ agrees with the $n$-truncation functor $\tau_{\le n}$.
    \end{example}

    % This definition can be extended to pro-animae:
    % \begin{definition}
    %     Let $B$ be a pro-anima and $W \in \An_{/B}$. We say that $A \in \An_{/B}$ is $W$-local if the natural map of animae over $\lim B$ is an isomorphism
    %     \begin{equation*}
    %         \lim A \;\too\; \Map_B(W, A). 
    %     \end{equation*}
    % \end{definition}

    \begin{lemma}
    \label{lem:prime-to-p-iff-BZ/p-null}
        Let $A$ be a $\pi$-finite anima. Then $A$ is $\B\ZZ/p$-local if and only if the homotopy groups of $A$ at each connected component are prime to $p$.
    \end{lemma}
    \begin{proof}
        Recall that by definition, $A$ is $\B\ZZ/p$-local if and only if the map
        \begin{equation*}
            A \;\too\; \Map(\B\ZZ/p, A)
        \end{equation*}
        is an isomorphism of animae, or equivalently, for any $a \in A$, $\Map_*(\B\ZZ/p, A)$ is contractible.
        Assume first $A = \B^k G$ is concentrated in a single degree $k$. If $k = 0$, then $A$ is discrete and both conditions hold. If $k = 1$ then
        \begin{equation*}
            \Map_*(\B\ZZ/p, \BG) \;\simeq\; \Map_{\Grp}(\ZZ/p, G)
        \end{equation*}
        which is contractible if and only if $G$ is $p$-torsion free by Cauchy's theorem.
        If $k > 1$, then $G$ is abelian and
        \begin{equation*}
            \pi_i \Map_*(\B\ZZ/p, \B^k G) \;\simeq\; \redH^{k-i}(\ZZ/p; G)
        \end{equation*}
        which is zero at all $i$ if and only if $G$ is $p$-torsion free.

        Now let $A$ be a $\pi$-finite anima prime to $p$. We prove by induction on the truncatedness $k$ of $A$ that $A$ is $\B\ZZ/p$-local. If $k = 0$ then $A$ is a finite set and the claim follows. Assume $A$ is $k$-truncated, and let $a \in A$. Consider the fiber sequence
        \begin{equation*}
            \B^k \pi_k(A,a) \;\too\; A \;\too\; \tau_{\le k{-}1} A.
        \end{equation*}
        Then $\tau_{\le k{-}1} A$ is $\B\ZZ/p$-local by induction, and as $\pi_k(A,a)$ is prime to $p$, $\B^k \pi_k(A,a)$ is $\B\ZZ/p$-local. Therefore $A$ is $\B\ZZ/p$-local.
    
        On the other hand, let $A$ be a $\pi$-finite anima which is not prime to $p$. Choose $a \in A$ such that some $\pi_k(A,a)$ is not prime to $p$, and let $k > 0$ be the largest such degree. Let $\tau_{>k,a} A = \{a\} \times_{\tau_{\le k}A} A$ be the $k$-connected cover of $A$ at $a$. Consider the fiber sequence
        \begin{equation*}
            \Map_*(\B\ZZ/p, \tau_{>k,a} A) \;\too\; \Map_*(\B\ZZ/p, A) \;\too\; \Map_*(\B\ZZ/p, \tau_{\le k} A).
        \end{equation*}
        By the previous part, $\tau_{>k,a} A$ is $\B\ZZ/p$-local. Thus the second map induces isomorphisms on positive homotopy groups.

        If $k=1$, let $P \subseteq \pi_1(A,a)$ be a $p$-Sylow subgroup. Since $\pi_j(A,a)$ is prime to $p$ for $j>1$, the Sylow theorem for $\infty$-groups~\cite[Theorem~1.2]{Prasma-Schlank-2017-Sylow}, applied to the component of $a$, gives a pointed map $\B P \to A$ inducing this inclusion on fundamental groups. As $P$ is nontrivial, Cauchy's theorem gives a subgroup $\ZZ/p \subseteq P$. The composite
        \begin{equation*}
            \B\ZZ/p \;\too\; \B P \;\too\; A
        \end{equation*}
        is nontrivial on $\pi_1$, so $\Map_*(\B\ZZ/p,A)$ is not contractible.
    
        Assume therefore that $k>1$. To show that $\pi_{k{-}1}\Map_*(\B\ZZ/p,A)$ is nonzero, we may replace $A$ by $\tau_{\le k}A$. Consider the fiber sequence
        \begin{equation*}
            \Map_*(\B\ZZ/p, \B^k \pi_k(A,a)) \;\too\; \Map_*(\B\ZZ/p, A) \;\too\; \Map_*(\B\ZZ/p, \tau_{\le k{-}1} A).
        \end{equation*}
        Since $\Map_*(\B\ZZ/p, \tau_{\le k{-}1}A)$ is $(k{-}1)$-truncated, its $k$-th homotopy group vanishes. The long exact sequence of homotopy groups therefore gives an injective map
        \begin{equation*}
            \H^1(\ZZ/p; \pi_k(A,a)) \;=\; \pi_{k{-}1} \Map_*(\B\ZZ/p, \B^k \pi_k(A,a)) \;\intoo\; \pi_{k{-}1} \Map_*(\B\ZZ/p, A).
        \end{equation*}
        As $\pi_k(A,a)$ is not prime to $p$, $\H^1(\ZZ/p; \pi_k(A,a)) \neq 0$, showing that $A$ is not $\B\ZZ/p$-local.
    \end{proof}

    \begin{definition}
        For a connectivity function $\vecm$, define
        \begin{equation*}
            W_{\vecm} \;\coloneq\; \begin{cases}
                \bigvee_p \Sigma^{\sadeg_p} \B\ZZ/p, & \vecm \;\ge\; 0, \\
                S^0, & \text{$\vecm \not\ge 0$ and $\vecm \;\ge\; -1$}, \\
                \emptyset, & \vecm \;\not\ge\; -1,
            \end{cases}
        \end{equation*}
        where $\Sigma^{\sadeg_p} \B\ZZ/p \coloneq \pt$ when $\sadeg_p = \infty$.
    \end{definition}

    \begin{lemma}
        Let $\vecm$ be a connectivity function.
        A $\pi$-finite anima $A$ is $\vecm$-finite if and only if it is $W_{\vecm}$-local.
    \end{lemma}
    \begin{proof}
        First, if any $\sadeg_p = -2$, then $W_{\vecm} = \emptyset$. In this case, the only $\emptyset$-null anima is $\pt$ as needed.
        Otherwise, if any $\sadeg_p = -1$, then $W_{\vecm} = S^0$ and the only $S^0$-null animae are $\emptyset, \pt$ as needed. 
        Assume therefore $\sadeg_p \ge 0$ for all $p$.

        Let $A$ be a $\pi$-finite anima. As both conditions can be checked on each connected component separately, it is enough to assume that $A$ is connected.
        Choosing a basepoint $a \in A$, we must show that $\Map_*(W_{\vecm}, A)$ is contractible if and only if $A$ is $\vecm$-finite. Now,
        \begin{equation*}
            \Map_*(W_{\vecm}, A) \;\simeq\; \bigsqcap_{p} \Map_*(\Sigma^{\sadeg_p} \B\ZZ/p, A) \;\simeq\; \bigsqcap_{p\,:\,\sadeg_p<\infty}\Map_*(\B\ZZ/p, \Omega^{\sadeg_p}A),
        \end{equation*}
        and the result follows from~\cref{lem:prime-to-p-iff-BZ/p-null}.
    \end{proof}

    \begin{corollary}
    \label{cor:m-finite-closed-under-limits}
        The subcategory $\Anpi[\vecm] \subseteq \Anpi$ is closed under finite limits.
    \end{corollary}
    \begin{proof}
        Both $\pi$-finite animae and $W_{\vecm}$-local animae are closed under finite limits.
    \end{proof}

    \begin{proposition}
        Let $\vecm$ be a connectivity function and $A$ a nilpotent $\pi$-finite anima (e.g.\ simply connected).
        Then $\L_{W_{\vecm}} A$ is $\pi$-finite and $\tau_{\le \vecm}A \simeq \L_{W_{\vecm}}A$.
    \end{proposition}
    \begin{proof}        
        The cases $\vecm \not\ge 0$ follow directly from the definitions, so assume that $\vecm \ge 0$.
        Since $W_{\vecm}$ is connected, its nullification preserves connected components, so we may assume that $A$ is connected.
        By~\cite[Proposition~8.5 and Theorem~8.8]{Bousfield-1997-homotopical-localizations}, the $W_{\vecm}$-nullification of $A$ agrees with its nullification at the Moore spaces associated with the reduced homology of $W_{\vecm}$.

        For each $p$ with $\sadeg_p<\infty$, the $p$-primary part of this homology first occurs in degree $\sadeg_p{+}1$.
        By~\cite[Theorem~7.5]{Bousfield-1997-homotopical-localizations}, the nullification removes the $p$-primary part of $\pi_k(A,a)$ precisely when $k>\sadeg_p$, leaving the remaining primary parts unchanged.
        Thus $\L_{W_{\vecm}}A$ is $\pi$-finite and $\vecm$-finite.
        Every $\vecm$-finite anima $X$ is $W_{\vecm}$-local by the preceding lemma, and hence
        \begin{equation*}
            \Map(\L_{W_{\vecm}}A,X) \;\simeq\; \Map(A,X).
        \end{equation*}
        Thus $\L_{W_{\vecm}}A$ satisfies the universal property of $\tau_{\le \vecm}A$.
    \end{proof}

    \begin{example}
    \label{exm:trunaction-of-simply-connected-anima}
        Let $\vecm \ge 0$ be a connectivity function and $A$ a simply connected $\pi$-finite anima. Then $A \simeq \bigsqcap_p A_{(p)}$ and
        \begin{equation*}
            \tau_{\le \vecm} A \;\simeq\; \bigsqcap_p \tau_{\le \sadeg_p} A_{(p)} \qin \Anpi[\vecm].
        \end{equation*}
    \end{example}

\subsection{Orientability and cyclotomic extensions}
\label{subsec:orientability}
% ==============================================================================
    We recall definitions and results of Hopkins--Lurie and Carmeli--Schlank--Yanovski, mostly following the work of Barthel--Carmeli--Schlank--Yanovski on the chromatic Fourier transform.

    Let $\cC \in \CAlg(\Pr)$ and $A$ be an anima. The dualizing object of $A$ is defined as the local system
    \begin{equation*}
        \DD_A \;\coloneq\; (\pr_1)_* (\Delta)_! A^* \ounit_{\cC} \;\in\; \cC^A.
    \end{equation*}
    The norm map is a natural transformation relating the colimit functor, twisted by the dualizing object, to the limit functor along $A$
    \begin{equation*}
        \Nm_A \colon A_!( - \otimes \DD_A) \;\Too\; A_* \qin \Fun(\cC^A, \cC).
    \end{equation*}
    We refer the reader to~\cite[Proposition~3.7]{Cnossen-2023-twisted-ambi} for a modern discussion of dualizing objects and the universal property of the norm maps. 
    See also~\cite{Klein-2001-dualizing-object, Bauer-2004-pcompact, May-Sigurdsson-2006-parametrized, Rognes-2008-Galois, Hopkins-Lurie-2013-ambi, Costenoble-Waner-2016-equivariant, Nikolaus-Scholze-2018-TC, Balmer-DellAmbrogio-2020-Mackey,Quigley-Shah-2025-parametrized-Tate}.
    
    \begin{definition}
        We say that $A$ is \emph{twisted $\cC$-ambidextrous} if the norm is a natural isomorphism.
        If $A$ is truncated, we say it is \emph{$\cC$-ambidextrous} if $A$ and all its iterated path animae are twisted $\cC$-ambidextrous. In this case, $\DD_A \simeq A^*\ounit_{\cC}$ (\cite[Proposition~3.16(3)]{Cnossen-2023-twisted-ambi}).
    \end{definition}

    \begin{definition}[{\cite[Definition~4.4.2]{Hopkins-Lurie-2013-ambi}}]
        Let $\vecm$ be a connectivity function. We say that a category $\cC$ is $\vecm$-semiadditive if every $\vecm$-finite anima is $\cC$-ambidextrous, and $\infty$-semiadditive if every $\pi$-finite anima is $\cC$-ambidextrous.
    \end{definition}

    Our main examples of higher semiadditive categories come from chromatic homotopy theory and categorification.
    \begin{theorem}[{\cite[Theorem~A, Corollary 3.3.2]{CSY-teleambi},~\cite[Theorem~5.2.1]{Hopkins-Lurie-2013-ambi}}]
        Let $R \in \Alg(\SpTn)$. Then $\LMod_R(\SpTn)$ is $\infty$-semiadditive.
    \end{theorem}

    \begin{example}[{\cite[Example~4.3.11]{Hopkins-Lurie-2013-ambi},~\cite[Corollary~5.3]{BCSY-Fourier},~\cite[Proposition~2.26]{Ben-Moshe-2026-categorical-ambidexterity}}]
    \label{exm:ModC-is-infty-semiadditive}
        Let $\cC \in \CAlg(\Pr)$. Then $\ModC = \Mod_{\cC}(\Pr)$ is $\infty$-semiadditive.
    \end{example}

    \begin{notation}
        Let $\vecm \colon \PP \to \ZZ_{\ge -2}\cup\{\infty\}$ be a connectivity function and let $k \ge 0$. We define the connectivity function $\vecm+k$ by
        \begin{equation*}
            (\vecm + k)_p \;\coloneq\; \sadeg_p+k.
        \end{equation*}
    \end{notation}
    
    \begin{proposition}[{\cite[Proposition~3.3.7]{CSY-teleambi}}]
    \label{prop:dualizability-of-m-finite}
        Let $\vecm \ge 0$ and $\cC \in \CAlg(\Pr)$ be $\vecm$-semiadditive. Then all $\vecm$-finite animae are $\cC$-dualizable. In particular, the path anima $P_{ab} A$ is $\cC$-dualizable for $(\vecm{+}1)$-finite anima $A$ and $a,b\in A$.
    \end{proposition}

    Thus, for $\vecm \ge 0$, the corepresentability theorem~\cref{thm:corepresentability} applies to all $(\vecm{+}1)$-finite animae in a $\vecm$-semiadditive category.

    \begin{remark}
    \label{rmrk:triviality}
        Semiadditive height, introduced in~\cite{CSY-ambiheight}, is defined separately at each prime.
        Suppose that $\cC$ is $\vecm$-semiadditive and has height $\chrHeight_p \le \sadeg_p$ at $p$, and write $\vecn \coloneq (\chrHeight_p)_p$.
        If a connected $\pi$-finite anima $A$ satisfies that $\pi_k(A,a)$ is prime to $p$ for every prime $p$ and $0 < k \le \chrHeight_p{+}1$, then $\cC^A \simeq \cC$~\cite[Propositions~3.2.2 and~3.2.3(3)]{CSY-ambiheight}.
        Indeed, $A$ is simply connected and splits as a product of its $p$-localizations, each of which is $(\chrHeight_p{+}1)$-connected. 
        This motivates restricting attention to $(\vecn{+}1)$-finite Galois extensions.
    \end{remark}

    In~\cite{BCSY-Fourier}, the notion of virtual $(\Fp, \chrHeight_p)$-orientability was introduced.
    This condition implies that $\cC$ has height $\chrHeight_p$ at the prime $p$ and supplies the affineness conditions used below.

    We recall the more general notion of (virtual) $R$-orientability for connective commutative ring spectra $R$~\cite[\S4]{BCSY-Fourier}.
    An orientation provides the roots of unity needed to define a Fourier transform. At height $\chrHeight$ and prime $p$, the group $\mu_{p^{\infty}}$ is replaced by the following connective spectrum.
    \begin{definition}
        Let $p$ be a prime and $\chrHeight \ge 0$. Let $\Inprime \coloneq \tau_{\ge 0} \Sigma^{\chrHeight} I_{\QQ_p/\ZZ_p}$ be the connective cover of the shifted $p$-typical Brown--Comenetz dual of the sphere.
    \end{definition}

    Mapping into $\Inprime$ gives a $p$-typical height-$\chrHeight$ version of Pontryagin duality.
    \begin{definition}
        Let $M \in \cnSp_{(p)}$ and $\chrHeight \ge 0$. Define the $p$-typical height $\chrHeight$ Pontryagin dual of $M$ as
        \begin{equation*}
            \ndual[\chrHeight;p]{M} \;\coloneq\; \hom(M, \Inprime).
        \end{equation*}
    \end{definition}

    We extend the preceding definitions to a height function $\vecn \colon \PP \to \ZZ_{\ge 0}$.
    \begin{definition}
        Define $\In[\vecn] \coloneq \bigoplus_p \Inprime[\chrHeight_p]$.
    \end{definition}
    
    \begin{definition}
        Let $M \in \cnSp$. Define the height $\vecn$ Pontryagin dual of $M$ by
        \begin{equation*}
            \ndual[\vecn]{M} \;\coloneq\; \bigoplus_p \ndual[\chrHeight_p; p]{M_{(p)}}.
        \end{equation*}
    \end{definition}

    \begin{definition}
        We say that a connective spectrum $X \in \cnSp$ is $\vecn$-truncated if $X_{(p)}$ is $\chrHeight_p$-truncated for all primes $p$.
    \end{definition}

    \begin{remark}
        Let $R \in \CAlg(\cnSp)$ be a connective ring spectrum. 
        Let $\D(R)\pifin[{[0,\vecn]}]$ be the category of $\vecn$-truncated, $\pi$-finite connective $R$-modules. 
        Then the Pontryagin dual defines an anti-involution~\cite[Remarks~3.4 and~3.5]{BCSY-Fourier}
        \begin{equation*}
            \ndual[\vecn]{(-)} \colon \D(R)\pifin[{[0,\vecn]}] \;\isotoo\; (\D(R)\pifin[{[0,\vecn]}])\op.
        \end{equation*}
        For $M$ in this subcategory, we have
        \begin{equation*}
            \ndual[\vecn]{M} \;\simeq\; \hom(M, \In[\vecn]) \;\simeq\; \hom_R(M, \ndual[\vecn]{R}).
        \end{equation*}
    \end{remark}

    \begin{definition}
        Let $\vec{R} \in \bigsqcap_p \CAlg(\cnSp_{(p)})$. Define
        \begin{equation*}
            \D(\vec R)\pifin[{[0,\vecn]}] \;\coloneq\; \D(\,\bigsqcap_p R_p\,)\pifin[\ {[0,\vecn]}].
        \end{equation*}
        Its objects are sequences $\big(M_p \in \D(R_p)\pifin[{[0,\chrHeight_p]}]\big)_p$ such that $M_p = 0$ for all but finitely many values of $p$.
    \end{definition}

    \begin{definition}
        Let $\vec{R} \in \bigsqcap_p \CAlg(\cnSp_{(p)})$. Define
        \begin{equation*}
            \ndual[\vecn]{\vec R} \;\coloneq\; \bigoplus_p \ndual[\chrHeight_p; p]{R_p}.
        \end{equation*}
    \end{definition}

    \begin{definition}
        Let $\cC \in \CAlg(\Pr)$ and $\vec R \in \bigsqcap_p\CAlg(\cnSp_{(p)})$. 
        A $(\vec R,\vecn)$-pre-orientation of $\cC$ is a map of connective spectra
        \begin{equation*}
            \omega \colon \ndual[\vecn]{\vec R} \;\too\; \ounit_{\cC}\units.
        \end{equation*}
        Equivalently, it is a choice of a $p$-local $(R_p, \chrHeight_p)$-pre-orientation
        \begin{equation*}
            \omega_p \colon \ndual[\chrHeight_p; p]{R_p} \;\too\; \ounit_{\cC}\units
        \end{equation*}
        for all $p$.
    \end{definition}

    \begin{notation}
        We write $i_p \colon \CAlg(\cnSp_{(p)}) \to \bigsqcap_q \CAlg(\cnSp_{(q)})$ for the natural functor sending $R$ to $i_p R$ with
        \begin{equation*}
            (i_p R)_q \;=\; \begin{cases}
                R, & q = p \\
                0, & q \neq p.
            \end{cases}
        \end{equation*}
        For $R \in \CAlg(\cnSp)$ we abuse notation and denote by $R$ the object $\bigsqcap_p i_p R_{(p)} \in \bigsqcap_p \CAlg(\cnSp_{(p)})$ given by $(R_{(p)})_p$. This restricts to a fully faithful embedding from $\pi$-finite commutative algebras whose essential image consists of sequences $(R_p)_p$ where each $R_p$ is $p$-local and $\pi$-finite and $R_p = 0$ for all but finitely many values of $p$.
    \end{notation}

    \begin{remark}
        Although $R$ need not be isomorphic to $\bigsqcap_p R_{(p)}$, it is still true that $\D(R)\pifin[{[0,\vecn]}] \simeq \D(\,\bigsqcap_p R_{(p)}\,) \pifin[\ {[0,\vecn]}]$, so the notation $\D(R)\pifin[{[0,\vecn]}]$ is well-defined. 
        Similarly, both definitions of $\ndual[\vecn]{R}$ agree.
    \end{remark}

    \begin{theorem}[{\cite[Proposition~3.10]{BCSY-Fourier}}]
        Any pre-orientation $\omega \colon \ndual[\vecn]{\vec R} \to \ounit_{\cC}\units$ defines a natural transformation
        \begin{equation*}
            \cF_{\omega} \colon \ounit_{\cC}[-] \;\Too\; \ounit_{\cC}^{\ndual[\vecn]{(-)}} \qin \Fun(\D(\vec R)\pifin[{[0,\vecn]}], \CAlg(\cC))
        \end{equation*}
        which is called the corresponding \emph{Fourier transform}.
    \end{theorem}
    
    \begin{definition}
    \label{def:orientation}
        An $(\vec R,\vecn)$-pre-orientation $\omega \colon \ndual[\vecn]{\vec R} \to \ounit_{\cC}\units$ is called an orientation if its corresponding Fourier transform is a natural isomorphism. 
        We say that $\cC$ is $(\vec R,\vecn)$-orientable if there exists an $(\vec R,\vecn)$-orientation of $\cC$. When $\cC$ is equipped with a choice of an orientation we call it $(\vec R,\vecn)$-oriented.
    \end{definition}

    \begin{remark}
        An $(\vec R, \vecn)$-pre-orientation is analogous to admitting roots of unity of the form $\ndual[\vecn]{\vec R}$. An orientation is analogous to these roots of unity being primitive.
    \end{remark}

    \begin{proposition}[{\cite[Proposition~4.18]{BCSY-Fourier}}]
    \label{prop:universal-oriented-algebra}
        Let $\cC \in \CAlg(\Pr)$ be $\vecn$-semiadditive and $\vec R \in \bigsqcap_p \CAlg(\cnSp_{(p)})$. 
        There exists an algebra $\ounit_{\cC}[\omega_{\vec R}^{(\vecn)}] \in \CAlg(\cC)$ whose module category $\Mod_{\ounit_{\cC}[\omega_{\vec R}^{(\vecn)}]}(\cC)$ carries a universal $(\vec R,\vecn)$-orientation. It is called the $(\vec R,\vecn)$-cyclotomic extension of $\ounit_{\cC}$.
    \end{proposition}

    More concretely, the algebra $\ounit_{\cC}[\omega_{\vec R}^{(\vecn)}]$ represents the anima of orientations. For any $\cD \in \CAlgC$,
    \begin{equation*}
        \Map_{\CAlg(\cC)}(\ounit_{\cC}[\omega_{\vec R}^{(\vecn)}], \ounit_{\cD}) \;\simeq\; \mrm{Or}_{(\vec R,\vecn)}(\cD) \;\coloneq\; \{\omega \colon \ndual[\vecn]{\vec R} \to \ounit_{\cD}\units \text{ an orientation}\}.
    \end{equation*}

    \begin{proof}
        The cited proposition proves the claim when $\vec R$ is supported at a single prime $p$. In particular, the algebra $\ounit_{\cC}[\omega_{i_p R_p}^{(\vecn)}]$ exists.
        We define the $(\vec R, \vecn)$-cyclotomic extension as the coproduct of these algebras in $\CAlg(\cC)$
        \begin{equation*}
            \ounit_{\cC}[\omega_{\vec R}^{(\vecn)}] \;=\; \bigotimes_p \ounit_{\cC}[\omega_{i_p R_p}^{(\vecn)}] \;\coloneq\; \colim_{T \subseteq \PP \text{ finite}} \bigotimes_{p \in T} \ounit_{\cC}[\omega_{i_p R_p}^{(\vecn)}].
        \end{equation*}
        A pre-orientation is an orientation if and only if each of its primewise components is an orientation. Therefore $\ounit_{\cC}[\omega_{\vec R}^{(\vecn)}]$ represents orientations.
    \end{proof}

    % -----------------------------------------------------------------------------
    \subsubsection*{Virtual orientable categories}
    % -----------------------------------------------------------------------------

    \begin{definition}[{\cite[Definition~4.23 and Proposition~4.24]{BCSY-Fourier}}]
        Let $\cC \in \CAlg(\Pr)$ be $\vecn$-semiadditive and $R \in \CAlg(\cnSp_{(p)})$. 
        We say that $\cC$ is virtually $(R, \chrHeight_p)$-orientable at the prime $p$ if $\ounit_{\cC}[\omega_{i_p R}^{(\vecn)}]$ is faithful. 
        
        For $\vec R \in \bigsqcap_p \CAlg(\cnSp_{(p)})$, we say that $\cC$ is virtually $(\vec R,\vecn)$-orientable if it is virtually $(R_p,\chrHeight_p)$-orientable at $p$ for every prime $p$.
    \end{definition}

    \begin{definition}
        We say that $\cC \in \CAlg(\Pr)$ is virtually $\vecn$-orientable if it is $(\vecn{+}1)$-semiadditive and virtually $((\Fp)_p, \vecn)$-orientable. Equivalently, it is virtually $(\Fp, \chrHeight_p)$-orientable at $p$ for every prime $p$.
        We denote the category of presentably symmetric monoidal and virtually $\vecn$-orientable categories by $\PrVOn$.
    \end{definition}

    \begin{notation}
        Let $\vec R \in \bigsqcap_p \CAlg(\plocSp)$. Define its spectrum of units by $\vec R\units \coloneq \bigsqcap_p R_p\units \qin \cnSp$.
    \end{notation}

    The anima of orientations carries a natural $\vec R\units$-action, induced from the action of the underlying monoid of $\bigsqcap_p R_p$ on pre-orientations. This in turn induces an $\vec R\units$-action on $\ounit_{\cC}[\omega_{\vec R}^{(\vecn)}]$.

    \begin{proposition}[{\cite[Proposition~4.22]{BCSY-Fourier}}]
    \label{prop:orientation-ring-is-Galois}
        Let $\cC$ be virtually $\vecn$-orientable and let $R \in \CAlg(\Sp\pifin[{[0,\vecn]}])$ be a $[0,\vecn]$-finite ring. Assume that for every $p$, either $R_{(p)} = 0$ or $\pi_0 R_{(p)}$ is local with residue field $\Fp$. 
        Then $\ounit_{\cC}[\omega_R^{(\vecn)}]$ is a $\B R\units$-Galois extension.
    \end{proposition}
    \begin{proof}
        Applying~\cite[Proposition~6.4]{BCSY-Fourier} to the nonzero local factors $R_{(p)}$, we see that $\cC$ is virtually $(R_{(p)},\chrHeight_p)$-orientable at $p$. Hence, by~\cite[Proposition~4.22]{BCSY-Fourier}, $\ounit_{\cC}[\omega_{i_p R_{(p)}}^{(\vecn)}]$ is $\B R_{(p)}\units$-Galois. 
        Since only finitely many factors are nontrivial, the algebra
        \begin{equation*}
            \ounit_{\cC}[\omega_R^{(\vecn)}] \;\simeq\; \bigotimes_p \ounit_{\cC}[\omega_{i_p R_{(p)}}^{(\vecn)}]
        \end{equation*}
        is a $\bigsqcap_p \B R_{(p)}\units \simeq \B R\units$-Galois extension (e.g.\ by~\cite[Example~2.38]{Keidar-2026-coGalois}).
    \end{proof}

    Truncated spherical cyclotomic extensions are pro-Galois. To state the result with a separate truncation bound at each prime, we use the following abuse of notation.
    \begin{notation}
        Let $\vecm \colon \PP \to \ZZ_{\ge 0}$ be a non-negative connectivity function. Define
        \begin{equation*}
            \tau_{\le \vecm} \SS \;\coloneq\; (\tau_{\le \sadeg_p} \SS_{(p)})_p \qin \bigsqcap_p \CAlg(\cnSp_{(p)}).
        \end{equation*} 
    \end{notation}

    \begin{proposition}[{\cite[Theorem~6.24]{BCSY-Fourier}}]
    \label{prop:orientation-ring-of-the-sphere}      
        Let $\cC \in \PrVOn$ and $0 \le \vecm \le \vecn$. The algebra $\ounit_{\cC}[\omega_{\tau_{\le \vecm}\SS}^{(\vecn)}]$ is naturally a pro-Galois extension with Galois pro-anima $\bigsqcap_p \B\tau_{\le \sadeg_p}\SS_p\units$.
    \end{proposition}
    \begin{proof}
        For every prime $p$, the cited theorem gives $\ounit_{\cC}[\omega_{i_p \tau_{\le \sadeg_p}\SS_{(p)}}^{(\vecn)}]$ the structure of a $\B\tau_{\le \sadeg_p}\SS_p\units$-pro-Galois extension. By the representing property, the cyclotomic extension $\ounit_{\cC}[\omega_{\tau_{\le \vecm}\SS}^{(\vecn)}]$ can be written as the coproduct of algebras
        \begin{equation*}
            \ounit_{\cC}[\omega_{\tau_{\le \vecm}\SS}^{(\vecn)}] \;\simeq\; \bigotimes_p \ounit_{\cC}[\omega_{i_p \tau_{\le \sadeg_p}\SS_{(p)}}^{(\vecn)}] \;=\; \colim_{T \subseteq \PP \text{ finite}} \bigotimes_{p \in T}\ounit_{\cC}[\omega_{i_p \tau_{\le \sadeg_p}\SS_{(p)}}^{(\vecn)}].
        \end{equation*}
        For $T \subseteq \PP$ finite, the algebra $\bigotimes_{p \in T}\ounit_{\cC}[\omega_{i_p \tau_{\le \sadeg_p}\SS_{(p)}}^{(\vecn)}]$ is pro-Galois with corresponding pro-anima $\bigsqcap_{p \in T} \B\tau_{\le \sadeg_p}\SS_p\units$.
        Taking the filtered colimit over finite $T$ gives a pro-Galois extension whose Galois pro-anima is the cofiltered limit of these finite products, namely $\bigsqcap_p \B\tau_{\le \sadeg_p}\SS_p\units$.
    \end{proof}

    The Galois description of cyclotomic extensions implies that virtual orientability is preserved by colimit-preserving symmetric monoidal functors.
    \begin{proposition}
    \label{prop:virtual-orientation-and-modules}
        Let $\cC \in \PrVOn$ and $\cD \in \CAlgC$. Then $\cD \in \PrVOn$.
    \end{proposition}
    \begin{proof}
        By~\cite[Example~7.35]{Cnossen-Lenz-Linskens-2024-semiadditivity}, following~\cite[Corollary~5.21]{Harpaz-2020-ambidexterity}, $(\vecn{+}1)$-semiadditivity is classified by a \emph{mode} (see~\cite[\S5]{CSY-ambiheight}). That is, being $(\vecn{+}1)$-semiadditive is the property of being a module over the idempotent algebra $\CMon_{\vecn{+}1} \coloneq \Fun\pifin[(\vecn{+}1)](\Span(\Anpi[(\vecn{+}1)]), \An)$ in $\Pr$. The functors in this formula preserve $(\vecn{+}1)$-finite limits.
        Since $\cD$ is a $\cC$-module, and $\cC$ is a $\CMon_{\vecn{+}1}$-module, $\cD$ is $(\vecn{+}1)$-semiadditive.
        
        As $\cC$ is virtually $\vecn$-orientable, by~\cref{prop:orientation-ring-is-Galois}, $\ounit_{\cC}[\omega_{i_p \Fp}^{(\vecn)}] = \ounit_{\cC}[\omega_p^{(\chrHeight_p)}]$ is $\B\Fp\units$-Galois. By~\cite[Proposition~3.1]{Keidar-2026-coGalois}, so is its image under the symmetric monoidal unit functor
        \begin{equation*}
            \ounit_{\cD}[-] \colon \cC \;\too\; \cD,
        \end{equation*}
        which sends $\ounit_{\cC}[\omega_p^{(\chrHeight_p)}]$ to $\ounit_{\cD}[\omega_p^{(\chrHeight_p)}]$. In particular, it is faithful, so $\cD$ is virtually $\vecn$-orientable.
    \end{proof}

% ==============================================================================
% ==============================================================================
\section{Galois animae and Kummer theory}
\label{sec:semiadditive-Galois}
% ==============================================================================
% ==============================================================================
This section is devoted to the proofs of~\cref{alphthm:Galois-anima,alphthm:Kummer-theory}.

In~\cref{subsec:semiadditive-galois-anima}, we construct the semiadditive Galois anima and study its behavior under categorification.
In~\cref{subsec:fiber-sequence}, we identify the Galois anima of a Galois extension with the fiber of its character. Finally, in~\cref{subsec:kummer}, we develop higher Kummer theory.

% ==============================================================================
\subsection{The semiadditive Galois anima}
\label{subsec:semiadditive-galois-anima}
% ==============================================================================
    To apply~\cref{thm:prorepresentability}, we relate virtual orientability to affineness~(\cref{def:affineness}), following the $p$-typical results of~\cite[\S4.3]{BCSY-Fourier}.

    \begin{theorem}[{\cite[Theorem~6.2 and Proposition~2.18]{BCSY-Fourier}}]
    \label{thm:affine-in-VO}
        Let $\cC \in \PrVOn$ and let $A$ be an $\vecn$-finite anima such that $\pi_1(A,a)$ is solvable for all $a \in A$. Then $A$ is $\cC$-affine.
    \end{theorem}
    \begin{proof}
        By~\cite[Proposition~2.18(4)]{BCSY-Fourier} we may assume that $A$ is connected. 
        Its Postnikov tower reduces the claim, using~\cite[Proposition~2.18(3)]{BCSY-Fourier}, to the affineness of $\B G$ for a finite solvable group $G$ and of $\B^k M$ for finite abelian groups $M$.
        Composition series for $G$ and $M$ reduce further to $\B^k\Cp$ for $0 \le k \le \chrHeight_p$.
        These animae are $\cC$-affine by~\cite[Theorem~6.2]{BCSY-Fourier}.
    \end{proof}

    \begin{theorem}
    \label{cor:Mod-affine-in-VO}
        Let $\cC \in \PrVOn$. Then any $(\vecn{+}1)$-finite anima is $\ModC$-affine.
    \end{theorem}
    \begin{proof}   
        Let $A$ be an $(\vecn{+}1)$-finite anima. 
        By~\cite[Proposition~3.14]{Keidar-2026-coGalois}, it is enough to show that the path anima $\Path_{ab}A$ is $\cC$-affine for all $a,b \in A$. 
        The path anima is either empty, in which case it is $\cC$-affine, or of the form $\Omega_a A$.
        The loop anima $\Omega_a A$ is $\vecn$-finite and $\pi_1(\Omega_a A) = \pi_2(A)$ is abelian, so it is $\cC$-affine by~\cref{thm:affine-in-VO}.
    \end{proof}

    We conclude:
    \begin{theorem}[Galois prorepresentability]
    \label{thm:Galois-anima-semiadditive}
        Let $\cC \in \PrVOn$ and $\vecm \le \vecn{+}1$. Then there exists a pro-$\vecm$-finite anima $\pim \cC$ representing $\vecm$-finite Galois extensions:
        \begin{equation*}
            \Gal_A(\cC) \;\simeq\; \Map_{\ProAn}(\pim \cC, A) \qquad \forall A \in \Anpi[\vecm].
        \end{equation*}
    \end{theorem}
    \begin{proof}
        Let $\cT \coloneq \Anpi[\vecm] \subseteq \An$. 
        Then it is a small category.
        It is closed under finite limits by~\cref{cor:m-finite-closed-under-limits}. 
        By~\cref{prop:dualizability-of-m-finite} all animae in $\cT$ are \CO-dualizable, and by~\cref{cor:Mod-affine-in-VO} all animae in $\cT$ are $\ModC$-affine.
        Therefore, by~\cref{thm:prorepresentability}, there exists $\pim \cC \coloneq \pi_{\cT} \cC \in \Pro(\cT)$ representing $\vecm$-finite Galois extensions.
    \end{proof}

    \begin{corollary}[{\cref{cor:prorepresentability-pro-objects}}]
    \label{cor:pro-Galois-anima}
        Let $\cC \in \PrVOn$, $\vecm \le \vecn{+}1$ and $A \in \Pro\Anpi[\vecm]$. There exists a natural isomorphism
        \begin{equation*}
            \ProGal_A(\cC) \;\simeq\; \Map_{\ProAn}(\pim \cC, A).
        \end{equation*}
    \end{corollary}

    \begin{corollary}[{\cite[Lemma~4.8]{Keidar-2026-coGalois}}]
    \label{lem:truncation-of-Galois-anima}
        Let $\cC \in \PrVOn$ and $\vecm \le \vec{k} \le \vecn{+}1$. Then 
        \begin{equation*}
            \tau_{\le \vecm} \pim[\vec{k}] \cC \;\simeq\; \pim \cC.
        \end{equation*}
    \end{corollary}
    \begin{proof}
        This follows by their universal properties.
    \end{proof}

    % -----------------------------------------------------------------------------
    \subsubsection*{Categorification}
    % -----------------------------------------------------------------------------

    We next compare Galois animae under categorification.
    Recall that in our notation $\Pr = \PrL_{\kappa}$ for some regular uncountable cardinal $\kappa$. A result of Campion~\cite{Campion-2022-presentable} and Aoki~\cite[Proposition~2.3]{Aoki-2025-higher-presentable} allows us to view $\Pr$ itself as an object in $\CAlg(\Pr)$ (see also~\cite[Theorem~2.9]{Scholze-2026-Gestalten}).
    Then, following~\cite{stefanich-2020-presentable,Aoki-2025-higher-presentable}, we define 
    \begin{equation*}
        2\Pr \;\coloneqq \; \ModC[\Pr] \;=\; \Mod_{\Pr}(\Pr).
    \end{equation*}
    There is an adjunction 
    \begin{equation*}
        \ModC[(-)] \colon \CAlg(\Pr) \;\longadj\; \CAlg(2\Pr) \;\cocolon\; \Omega
    \end{equation*}
    where $\Omega \cD = \End(\ounit_{\cD})$ is the category of endomorphisms of the unit.
    
    \begin{definition}
        Let $\vecn \ge 0$. Define 
        \begin{equation*}
            2\PrVOn \;\coloneq\; \{\cD \in \CAlg(2\Pr) \mid \Omega \cD \in \PrVOn\}.
        \end{equation*}
    \end{definition}

    \begin{example}
        If $\cC \in \PrVOn$, then $\Omega\ModC \simeq \cC$ and $\ModC \in 2\PrVOn$.
    \end{example}

    Virtual orientability redshifts under categorification.

    \begin{proposition}
    \label{prop:VO-and-categorification}
        Let $\cC \in \PrVOn$. Then $\ModC \in \PrVO{\vecn{+}1}$.
    \end{proposition}
    \begin{proof}
        First, $\ModC$ is $\infty$-semiadditive (\cref{exm:ModC-is-infty-semiadditive}) and, in particular, $(\vecn{+}2)$-semiadditive.
        As $\cC$ is virtually orientable, by~\cref{prop:orientation-ring-is-Galois}, $\ounit_{\cC}[\omega_{i_p \Fp}^{(\vecn)}] = \ounit_{\cC}[\omega_p^{(\chrHeight_p)}]$ is $\B\Fp\units$-Galois.
        By~\cite[Theorem~3.20]{Keidar-2026-coGalois}, and since $\Omega \B\Fp\units \simeq \Fp\units$ is $\cC$-affine, $\Mod_{\ounit_{\cC}[\omega_p^{(\chrHeight_p)}]}(\cC)$ is a Galois extension in $\ModC$ and in particular faithful.
        Moreover,~\cite[Corollary~5.19]{BCSY-Fourier} gives
        \begin{equation*}
            \cC[\omega_p^{(\chrHeight_p{+}1)}] \;\simeq\; \Mod_{\ounit_{\cC}[\omega_p^{(\chrHeight_p)}]}(\cC)
        \end{equation*}
        so $\ModC$ is virtually $(\Fp, (\chrHeight_p{+}1))$-orientable at $p$ for all $p$.
    \end{proof}

    \begin{corollary}
    \label{lem:2PrVOn=>PrVOn+1}
        If $\cD \in 2\PrVOn$ then $\cD$ is virtually $(\vecn{+}1)$-orientable.
    \end{corollary}
    \begin{proof}
        The counit of the adjunction $\ModC[(-)] \dashv \Omega$ gives a map
        \begin{equation*}
            u \colon \ModC[\Omega \cD] \;\too\; \cD \qin \CAlg(\Pr).
        \end{equation*}
        Therefore, by~\cref{prop:VO-and-categorification,prop:virtual-orientation-and-modules}, $\cD \in \PrVOn[\vecn{+}1]$.
    \end{proof}

    \begin{proposition}[{\cite[Proposition~4.15]{Keidar-2026-coGalois}}]
    \label{prop:galois-anima-of-categorification}
        Let $\cD \in 2\PrVOn$ and $\vecm \le \vecn{+}1$. Then
        \begin{equation*}
            \pim \cD \;\simeq\; \pim \Omega \cD.
        \end{equation*}
    \end{proposition}
    \begin{proof}
        Let $A$ be an $\vecm$-finite anima. By~\cref{cor:Mod-affine-in-VO}, applied to $\Omega\cD$, the anima $A$ is $\ModC[\Omega\cD]$-affine. Therefore, using corepresentability~(\cref{thm:corepresentability}), affineness and the adjunction $\ModC[(-)]\dashv\Omega$,
        \begin{equation*}
            \begin{split}
                \Map(\pim \cD,A) 
                & \;\simeq\; \Gal_A(\cD) 
                \;\simeq\; \MapCo[\Pr_{\Omega\cD}]((\ModC[\Omega\cD])^A,\cD)
                \;\simeq\; \MapCo[\Pr_{\Omega\cD}](\ModC[(\Omega\cD)^A],\cD) \\
                & \;\simeq\; \MapCo[\Omega\cD]((\Omega\cD)^A,\Omega\cD) 
                \;\simeq\; \Gal_A(\Omega\cD) 
                \;\simeq\; \Map(\pim \Omega\cD,A).
            \end{split}
        \end{equation*}
    \end{proof}        

    Thus $\cD$ admits a pro-$(\vecn{+}2)$-finite Galois anima whose $(\vecn{+}1)$-truncation is $\pim[\vecn{+}1](\Omega\cD)$.

    \begin{remark}
    \label{rmrk:explicit-iso-of-categorification}
        In the notation of the previous proposition, let $u \colon \ModC[\Omega \cD] \to \cD$ be the natural symmetric monoidal map.
        By~\cite[Proposition~4.15]{Keidar-2026-coGalois}, for any $\vecm$-finite $A$, the isomorphism 
        \begin{equation*}
            \Gal_A(\Omega \cD) \;\simeq\; \Gal_A(\cD)
        \end{equation*}
        sends $R \in \Gal_A(\Omega \cD)$ to $u(\Mod_R(\Omega \cD)) \in \Gal_A(\cD)$.
    \end{remark}

% ==============================================================================
\subsection{Galois animae of Galois extensions}
\label{subsec:fiber-sequence}
% ==============================================================================
    Let $\cC \in \PrVOn$, $\vecm \le \vecn{+}1$, $A \in \Anpi[\vecm]$ and $R \in \Gal_A(\cC)$.
    The Galois animae $\pim(R_a; \cC) = \pim(\Mod_{R_a}(\cC))$ for $a \in A$ assemble into an $A$-local system of pro-$\vecm$-finite animae.
    The character $\chi_R \colon \pim(\cC) \to A$ has fiber $\pim(R_a; \cC)$ at $a$, and the colimit of this local system is the Galois anima of $\cC$.
    
    When $\cC$ is clear from context we use the following abuse of notation:
    \begin{notation}
        Let $R \in \CAlg(\cC)$ and $\vecm \le \vecn{+}1$. We denote
        \begin{equation*}
            \pim(R) \;\coloneq\; \pim(R; \cC) \;=\; \pim(\Mod_R(\cC)).
        \end{equation*}
        Thus, in particular, $\pim(\ounit_{\cC}) = \pim(\cC)$.
    \end{notation}
    
    \begin{remark}
        The above notation is a priori ambiguous. The expression $\pim(\cC)$ can mean $\pim(\ounit_{\cC};\cC)$, obtained by regarding $\cC$ as the ambient category, or $\pim(\cC;\Pr)$, obtained by regarding $\cC$ as an algebra in $\Pr$. The latter agrees with $\pim(\ModC)$, and~\cref{prop:galois-anima-of-categorification} identifies these two interpretations.
    \end{remark}

    \begin{theorem}
    \label{thm:fiber-sequence-of-galois-animae}
        Let $\cC \in \PrVOn$, $\vecm \le \vecn{+}1$ and $A \in \Anpi[\vecm]$. Let $R \in \Gal_A(\cC)$ be an $A$-Galois extension, and let $\chi_R \colon \pim(\cC) \to A$ be the corresponding map. Then, for any point $a \in A$, there is a fiber sequence of pro-animae
        \begin{equation*}
            \begin{tikzcd}
                {\pim(R_a)} & {\{a\}} \\
                {\pim(\ounit_{\cC})} & A
                \arrow[from=1-1, to=1-2]
                \arrow[from=1-1, to=2-1]
                \arrow["\lrcorner"{anchor=center, pos=0.125}, draw=none, from=1-1, to=2-2]
                \arrow[from=1-2, to=2-2]
                \arrow["{\chi_R}", from=2-1, to=2-2]
            \end{tikzcd}
        \end{equation*}
        where the left vertical map is induced by the symmetric monoidal functor $R_a \otimes - \colon \cC \to \Mod_{R_a}(\cC)$.
    \end{theorem}

    \begin{example}
        Let $K$ be a field of characteristic $0$ and let $\cC \in \PrVOn[0]$ be one of $\D(K), \D(K)\cn, \Vect_K = \D(K)\heart$.
        If $K \subseteq E \subseteq K\sep$ is a finite Galois extension of fields with Galois group $G = \Aut_K(E)$, then classical Galois theory gives $G = \G_K / \G_E$. Thus, there is an exact sequence of profinite groups
        \begin{equation*}
            1 \;\too\; \G_E \;\too\; \G_K \;\too\; G \;\too\; 1
        \end{equation*}
        which recovers the fiber sequence of the theorem upon passing to classifying animae
        \begin{equation*}
            \pim[1](E) \;\too\; \pim[1](K) \;\too\; \B G.
        \end{equation*}

        We also allow split Galois extensions such as $K^G$. In this case, the map $\pim[1](\cC) \to \B G$ is trivial and its fiber is $G \times \pim[1](K)$. This agrees with $\pim[1](K^G) = \pim[1](\cC^G)$, as $\pim[1]$ sends limits to colimits~(\cref{prop:pim-right-adjoint}).
    \end{example}

    \begin{proof}[Proof of~\cref{thm:fiber-sequence-of-galois-animae}]
        Consider the $A$-local system $\pim(R) \in \Pro(\Anpi[\vecm])^A$ defined as
        \begin{equation*}
            \pim(R) \colon A \;\simeq\; A\op \;\xtoo{\Mod_R(\cC)}\; \CAlgC\op \;\xtoo{\pim}\; \Pro(\Anpi[\vecm]).
        \end{equation*}
        By~\cref{prop:pim-right-adjoint}, the functor
        \begin{equation*}
            \pim \colon \CAlgC \;\too\; \Pro(\Anpi[\vecm])\op
        \end{equation*}
        is a right adjoint. By Galois descent~\cite[Theorem~3.20]{Keidar-2026-coGalois},
        \begin{equation*}
            \cC \;\isotoo\; A_* \Mod_R(\cC) \qin \CAlgC,
        \end{equation*}
        and therefore
        \begin{equation*}
            A_! \pim(R) \;\isotoo\; \pim(\ounit_{\cC}) \qin \Pro(\Anpi[\vecm]).
        \end{equation*}
        The inclusion $\Pro(\Anpi[\vecm]) \into \Pro(\Anpi)$ preserves colimits indexed by $\vecm$-finite animae, and therefore this isomorphism also holds in $\Pro(\Anpi)$. The $\pi$-finite colimits in $\Pro(\Anpi)$ are universal, giving a relative unstraightening~\cite[Theorem~E.6.0.7]{Lurie-SAG}. Therefore, the fiber of the natural map $A_! \pim(R) \to A$ at $a\in A$ is $\pim(R)_a \simeq \pim(R_a)$.

        It remains to verify that the map $\pim(\ounit_{\cC}) \isogets A_! \pim(R) \to A$ agrees with $\chi_R$. This is equivalent to the claim that the composition
        \begin{equation*}
            \pim(R_a) \;\too\; \pim(\cC) \;\too\; A
        \end{equation*}
        is the constant map choosing $a \in A$, naturally in $a$. This composition classifies the $A$-Galois extension $R_a \otimes R$ in $\Mod_{R_a}(\cC)$. Pulling the second Galois condition~\labelcref{cond:Galois-2} back along $(a,\id_A)$ identifies it with the trivial $A$-Galois extension at $a$.
    \end{proof}

    An $A$-pro-Galois extension is an ind-local system of commutative algebras~(\cref{subsec:galois-and-affineness}). To extend~\cref{thm:fiber-sequence-of-galois-animae} to these extensions, we define its ind-fibers and their continuous Galois animae.
    
    \begin{definition}
        Let $\ProAn_*$ be the category of pairs $(A,a)$ where $A$ is a pro-anima and $a \in \lim A$. Equivalently, 
        \begin{equation*}
            \ProAn_* \;\simeq\; \Pro(\An_*).
        \end{equation*}
    \end{definition}

    \begin{definition}
    \label{def:ind-fiber}
        Let $\cD \in \CAlg(\Pr)$ and $(A,a) = \qlimi (A_i,a_i) \in \ProAn_*$. For a compatible local system $X=(X_i) \in \cD_{\cts}^A \simeq \colim_i \cD^{A_i}$, define its ind-fiber at $a$ by
        \begin{equation*}
            X_a \;\coloneq\; \qcolimi (a_i)^*X_i \qin \Ind\cD.
        \end{equation*}
        
        For a transition map $p_{ij} \colon A_i \to A_j$, the map in this filtered system is
        \begin{equation*}
            (a_j)^*X_j \;\simeq\; (a_j)^*(p_{ij})_*X_i \;\too\; (a_i)^*X_i,
        \end{equation*}
        obtained by restricting the counit $p_{ij}^*(p_{ij})_*X_i \to X_i$ to $a_i$. 
    \end{definition}

    \begin{remark}
        Similarly to~\cite[Remark~4.25]{Keidar-2026-coGalois}, one can define $\LocSys_*(\cD)$ and $\LocSys_{\cts,*}(\cD)$ as the cocartesian Grothendieck constructions of $\cD^{(-)} \colon \An_*\op \to \Pr$ and $\cD_{\cts}^{(-)} \colon (\ProAn_*)\op \to \Pr$, respectively. Then there is a natural functor
        \begin{equation*}
            \LocSys_{\cts,*}(\cD) \;\too\; \Ind \LocSys_*(\cD)
        \end{equation*}
        sending $\qlimi (A_i, a_i)$ and a compatible system of local systems $(X_i \in \cD^{A_i})$ to $\qcolimi ((A_i,a_i), X_i)$.

        Composing with the ind-extension of the fiber functor $\LocSys_*(\cD) \to \cD$, we recover the ind-fiber functor
        \begin{equation*}
            \LocSys_{\cts,*}(\cD) \;\too\; \Ind\LocSys_*(\cD) \;\too\; \Ind\cD.
        \end{equation*}
    \end{remark}

    We therefore extend the Galois anima formally to ind-algebras.

    \begin{definition}
        Let $\cC \in \PrVOn$ and $\vecm \le \vecn{+}1$. Define the continuous Galois anima functor
        \begin{equation*}
            \pimcts \colon \Ind\CAlgC \;\too\; (\Pro\Anpi[\vecm])\op
        \end{equation*}
        as the unique filtered-colimit-preserving functor extending $\pim \colon \CAlgC \to (\Pro\Anpi[\vecm])\op$. Thus, for an ind-system $\cD = \qcolimi \cD_i$,
        \begin{equation*}
            \pimcts(\cD) \;=\; \lim_i \pim(\cD_i).
        \end{equation*}
        Similarly, for $R = \qcolimi R_i \in \Ind\CAlg(\cC)$, define $\Mod_R(\cC) \coloneq \qcolimi \Mod_{R_i}(\cC) \in \Ind\CAlgC$ and
        \begin{equation*}
            \pimcts(R;\cC) \;\coloneq\; \pimcts(\Mod_R(\cC)).
        \end{equation*}
    \end{definition}

    \begin{corollary}
    \label{cor:fiber-sequence-pro-galois}
        Let $\cC \in \PrVOn$, $\vecm \le \vecn{+}1$ and $A \in \Pro\Anpi[\vecm]$. Let $R \in \ProGal_A(\cC)$ be an $A$-pro-Galois extension, and let $\chi_R \colon \pim(\cC) \to A$ be the corresponding map. Then, for any point $a \in \lim A$, there is a fiber sequence of pro-animae
        \begin{equation*}
            \begin{tikzcd}
                {\pimcts(R_a)} & {\{a\}} \\
                {\pim(\ounit_{\cC})} & A
                \arrow[from=1-1, to=1-2]
                \arrow[from=1-1, to=2-1]
                \arrow["\lrcorner"{anchor=center, pos=0.125}, draw=none, from=1-1, to=2-2]
                \arrow[from=1-2, to=2-2]
                \arrow["{\chi_R}", from=2-1, to=2-2]
            \end{tikzcd}
        \end{equation*}
    \end{corollary}
    \begin{proof}
        Write $(A,a) = \qlimi (A_i,a_i)$ and $R$ as the corresponding filtered system $(R_i)$.
        Let $\chi_{R_i} \colon \pim \cC \to A_i$ be the character of $R_i$, so that $\chi_R=\lim_i\chi_{R_i}$. By~\cref{thm:fiber-sequence-of-galois-animae}, $\pim((R_i)_{a_i})$ is the fiber of $\chi_{R_i}$ over $a_i$. The result follows by taking limits, since fibers commute with limits.
    \end{proof}

% ==============================================================================
\subsection{Kummer theory}
\label{subsec:kummer}
% ==============================================================================               
    For a field $K$ with a primitive $m$-th root of unity, classical Kummer theory gives a simple classification of abelian Galois extensions of $K$ with exponent dividing $m$.
    Carmeli, Schlank and Yanovski extended this to commutative algebras in additive categories in~\cite[Theorem~3.18]{CSY-cyclotomic}. 
    Together with Barthel, they established higher Kummer theory in the affine case~\cite[Proposition~4.32]{BCSY-Fourier}, using the units $\ounit_{\cC}\units$ rather than the Picard spectrum.
    A version allowing non-discrete groups concentrated in a single degree was proved $\Tn$-locally by Ramzi in~\cite[Proposition~2.24]{Ramzi-2025-K1-local-Azumaya}.
    In this subsection, we prove higher Kummer theory for orientable categories without affineness assumptions, allowing Galois groups with homotopy in several degrees.

    For the rest of this subsection, let $\cC \in \CAlg(\Pr)$ be $(\vecn{+}1)$-semiadditive, and let $\vec R = (R_p)_p$ be a sequence of $\chrHeight_p$-truncated $p$-local connective ring spectra. Assume $\cC$ is $(\vec R,\vecn)$-oriented. Then by~\cite[Corollary~5.16]{BCSY-Fourier}, applied at each prime, $\ModC$ is $(\vec R, \vecn{+}1)$-oriented.

    The Fourier transform in $\ModC$, together with Galois corepresentability, gives the Kummer classification, identifying abelian Galois extensions with maps to the Picard spectrum.
    We describe this correspondence explicitly as the Thom construction applied to the input map twisted by the inverse of the character map.
    
    Let $M\in\D(\vec{R})\pifin[{[0,\vecn{+}1]}]$. Using $M \simeq \bigoplus_p M_{(p)}$ and $\ndual[\vecn{+}1]{M} \simeq \bigoplus_p \ndual[\chrHeight_p{+}1; p]{M_{(p)}}$, consider the pairing induced by the $(\vec R, \vecn{+}1)$-orientation
    \begin{equation*}
        \ndual[\vecn{+}1]{M} \otimes M \;\too\; \bigoplus_p \hom_{R_p}(M_{(p)}, \ndual[\chrHeight_p{+}1; p]{R_p}) \otimes M_{(p)} \;\xtoo{\ev}\; \bigoplus_p \ndual[\chrHeight_p{+}1;p]{R_p} \;=\; \ndual[\vecn{+}1]{\vec R} \;\too\; \cC\units.
    \end{equation*}

    Denote by $A$ the underlying anima of $\ndual[\vecn{+}1]{M}$.
    Restricting the pairing along the counit $\SS[A] \to \ndual[\vecn{+}1]{M}$ and taking its mate gives the character map of connective spectra
    \begin{equation*}
        \chi \colon M \;\too\; \hom(\SS[A], \cC\units) \;\simeq\; (\cC^A)\units.
    \end{equation*}
    Thus, $\chi(m)$ is an invertible $A$-local system in $\cC$, naturally and symmetrically monoidally in $m\in M$. We define a twist functor by this character.
    
    \begin{definition}
    \label{def:Kummer-twist}
        Define the twist functor
        \begin{equation*}
            T \colon \Map_{\cnSp}(M,\cC\units) \;\too\; \Map_{\cnSp}(M,(\cC^A)\units)
        \end{equation*}
        by $T \phi \coloneq A^*\phi\otimes\chi^{-1}$, where the tensor product is pointwise.
    \end{definition}

    Given $\phi \colon M \to \cC\units$, we can take the Thom construction, i.e.\ the colimit, of $T\phi \colon M \to (\cC^A)\units$. As the Thom construction is symmetric monoidal, the resulting object is naturally a commutative algebra in $\cC^A$:
    \begin{equation*}
        \Th(T \phi) \;=\; \colim_{m\in M} \big(A^*\phi(m)\otimes\chi(m)^{-1}\big) \qin\CAlg(\cC^A).
    \end{equation*}
    
    \begin{theorem}
    \label{thm:kummer}
        Let $\cC \in \CAlg(\Pr)$ be $(\vecn{+}1)$-semiadditive and $(\vec R,\vecn)$-oriented, where each $R_p$ is an $\chrHeight_p$-truncated $p$-local connective ring spectrum.
        For every $M\in\D(\vec{R})\pifin[{[0,\vecn{+}1]}]$, the twist $T$ followed by the Thom construction gives an isomorphism
        \begin{equation*}
            \Th \circ T \colon \Map_{\cnSp}(M,\cC\units) \;\isotoo\; \Gal_{\ndual[\vecn{+}1]{M}}(\cC).
        \end{equation*}
    \end{theorem}
    \begin{proof}
        Write again $A$ for the underlying anima of $\ndual[\vecn{+}1]{M}$.
        Let $\cF\colon\cC[M]\isoto\cC^A$ be the Fourier transform associated with the $(\vec R,\vecn{+}1)$-orientation of $\ModC$. 
        The group-algebra adjunction and the Fourier transform give
        \begin{equation*}
            \Map_{\cnSp}(M, \cC\units) \;\simeq\; \MapCo(\cC[M], \cC) \;\xisoto{-\circ\cF^{-1}}\; \MapCo(\cC^A,\cC).
        \end{equation*}
        By~\cref{prop:dualizability-of-m-finite} and corepresentability of Galois extensions~\cref{thm:corepresentability}, we get
        \begin{equation*}
            \MapCo(\cC^A,\cC) \;\simeq\; \Gal_A(\cC), \qquad F \;\longmapsto\; F^A(\Delta_* A^* \ounit_{\cC}).
        \end{equation*}

        It remains to identify this isomorphism $\Map_{\cnSp}(M,\cC\units) \to \Gal_A(\cC)$ with $\Th\circ T$.
        Let $\phi \in \Map_{\cnSp}(M, \cC\units)$ and write also $\phi \colon \cC[M] \to \cC$ for its colimit-preserving extension.
        Its image in $\Gal_A(\cC)$ is
        \begin{equation*}
            (\phi\circ\cF^{-1})^A(\triv_A) 
            \;\simeq\; (\phi\circ\cF^{-1})^A(\Delta_* A^* \ounit_{\cC}) 
            \;\simeq\; \phi^A\big((\cF^{-1})^A \Delta_* A^* \ounit_{\cC} \big).
        \end{equation*}

        By~\cite[Remark~3.12]{BCSY-Fourier}, $\cF \colon \cC[M] \to \cC^A$ is the colimit-preserving extension of $\chi \colon M \to \cC^A$. 
        By~\cite[Proposition~5.10]{BCSY-Fourier}, we identify
        \begin{equation*}
            \cC[M]^A \;\simeq\; (\cC^A)[M] \;\simeq\; \Fun(M,\cC^A),
        \end{equation*}
        equipped with the Day convolution symmetric monoidal structure.
        
        Extending scalars from $\cC$ to $\cC^A$, the functor $\cF^A$ is the $\cC^A$-linear colimit-preserving extension of $\pr_1^*\chi \colon M \to (\cC\units)^{A \times A}$. 
        Thus $\Delta^*\cF^A$ is the $\cC^A$-linear colimit-preserving extension of $\Delta^*\pr_1^*\chi\simeq\chi$, and therefore
        \begin{equation*}
            \Delta^*\cF^A \;\simeq\; M_!(- \otimes \chi) \qin \Fun^{\otimes}((\cC^A)[M], \cC^A).
        \end{equation*}
        Here $M_! \colon \cC^A[M] \to \cC^A$ is the colimit functor, and the tensor product is pointwise.
        
        Since $\chi$ takes values in invertible objects, the right adjoint of this functor sends $Y \in \cC^A$ to $M^*Y \otimes \chi^{-1}$. On the other hand, the right adjoint of $\Delta^* \cF^A$ is $(\cF^{-1})^A \Delta_*$.
        We therefore get an isomorphism of lax symmetric monoidal functors
        \begin{equation*}
            (\cF^{-1})^A \Delta_* \;\simeq\; M^*(-) \otimes \chi^{-1} \qin \Fun^{\olax}(\cC^A, (\cC^A)[M]).
        \end{equation*}
        Evaluating at $A^*\ounit_{\cC}$ gives
        \begin{equation*}
            (\cF^{-1})^A\Delta_*A^*\ounit_{\cC} \;\simeq\; \chi^{-1} \qin \CAlg(\cC[M]^A).
        \end{equation*}

        Finally, $\phi^A \colon \cC^A[M] \to \cC^A$ is the colimit-preserving extension of $A^*\phi \colon M \to \cC^A$, so the image of $\phi$ under the isomorphism is
        \begin{equation*}
            \phi^A(\chi^{-1}) \;\simeq\; \colim_{m\in M}\big(\chi(m)^{-1}\otimes A^*\phi(m)\big) \;=\; \Th(T\phi).
        \end{equation*}
    \end{proof}

    \begin{remark}
    \label{rmrk:Kummer-underlying-Thom}
        At $0\in A$, the character $\chi_0$ is the constant character with value $\ounit_{\cC}$. Consequently,
        \begin{equation*}
            0^*\Th(T \phi) \;\simeq\; \colim_{m\in M}\phi(m) \;=\; \Th(\phi) \qin\CAlg(\cC).
        \end{equation*}
        When $A = \BG$ is connected (equivalently, $M$ is $\vecn$-truncated), $\Th(T\phi)$ is the ordinary Thom algebra $\Th(\phi)$ equipped with the $G$-action supplied by the twist.
        In this case we also write $\Th(\phi)$ for this Galois extension.
        A special case of this identification of the underlying algebra was proved in~\cite[Lemma~5.1.2]{Keidar-Ragimov-2025-twisted}.
    \end{remark}

    As a special case, when $\vec R = i_p \ZZ_p$ and $M\in\Ab_{(p)}^{\mrm{fin}}$ is a finite $p$-torsion abelian group, we obtain
    \begin{equation*}
        \Th \colon \Map_{\cnSp}(M,\cC\units) \;\isotoo\; \Gal_{\B^{\chrHeight_p{+}1}\widehat M}(\cC),
    \end{equation*}
    where $\widehat M$ is the Pontryagin dual group of $M$, and we use the notation of~\cref{rmrk:Kummer-underlying-Thom}.

    \begin{example}
        Let $K$ be a field of characteristic $0$. A primitive $m$-th root of unity in $K$ is equivalent to a $(\ZZ/m,0)$-orientation of $\Vect_K$. Given such a root, Kummer theory gives
        \begin{equation*}
            \Gal_{\B\ZZ/m}(\Vect_K) \;\simeq\; \Map_{\cnSp}(\ZZ/m, \Vect_K\units) \;\simeq\; \Map_{\cnSp}(\ZZ/m, \Sigma K\units).
        \end{equation*}
        Taking $\pi_0$, we see that the isomorphism classes of $\B\ZZ/m$-Galois extensions of $K$ are in bijection with $[\ZZ/m, \Sigma K\units] \cong \Ext(\ZZ/m, K\units) \cong K\units / (K\units)^m$, recovering classical Kummer theory.
        The class of $a \in K\units$ corresponds to the Thom algebra $K[x]/(x^m-a)$.
    \end{example}

    % -----------------------------------------------------------------------------
    \subsubsection*{Pro-Galois extensions}
    \label{subsecsec:cts-kummer}
    % -----------------------------------------------------------------------------

    Pontryagin duality defines an isomorphism
    \begin{equation*}
        \ndual[\vecn{+}1]{(-)} \colon \D(\vec{R})\pifin[{[0,\vecn{+}1]}] \;\isotoo\; (\D(\vec{R})\pifin[{[0,\vecn{+}1]}])\op.
    \end{equation*}
    Extending it to a filtered-colimit-preserving functor, we get
    \begin{equation*}
        \ndual[\vecn{+}1]{(-)} \colon \Ind \D(\vec{R})\pifin[{[0,\vecn{+}1]}] \;\isotoo\; (\Pro \D(\vec{R})\pifin[{[0,\vecn{+}1]}])\op.
    \end{equation*}
    The Pontryagin dual of an ind-module $M = \qcolimi M_i$ is $\ndual[\vecn{+}1]{M} = \qlimi \ndual[\vecn{+}1]{M_i}$.

    The Kummer isomorphism of~\cref{thm:kummer} is a natural isomorphism
    \begin{equation*}
        \Th\circ T \colon \Map_{\cnSp}(-, \cC\units) \;\isoToo\; \Gal_{\ndual[\vecn{+}1]{(-)}}(\cC) \qin \Fun((\D(\vec{R})\pifin[{[0,\vecn{+}1]}])\op,\An).
    \end{equation*}
    The formal extension of $\Map_{\cnSp}(-, \cC\units)$ to $(\Ind\D(\vec{R})\pifin[{[0,\vecn{+}1]}])\op$ sends $M = \qcolimi M_i$ to
    \begin{equation*}
        \Map_{\cnSp}(M, \cC\units) \;\simeq\; \Map_{\cnSp}(\colim_i M_i, \cC\units).
    \end{equation*}
    The formal extension of $\Gal_{\ndual[\vecn{+}1]{(-)}}(\cC)$ is $\ProGal_{\ndual[\vecn{+}1]{(-)}}(\cC)$.
    We obtain the following extension of~\cref{thm:kummer}.
    \begin{corollary}
    \label{cor:kummer-pro}
        Let $\cC \in \CAlg(\Pr)$ be $(\vecn{+}1)$-semiadditive and $(\vec R,\vecn)$-oriented, where each $R_p$ is an $\chrHeight_p$-truncated $p$-local connective ring spectrum.
        For every $M\in \Ind \D(\vec{R})\pifin[{[0,\vecn{+}1]}]$, there is a natural isomorphism
        \begin{equation*}
            \Th \circ T \colon \Map_{\cnSp}(M,\cC\units) \;\isotoo\; \ProGal_{\ndual[\vecn{+}1]{M}}(\cC).
        \end{equation*}
    \end{corollary}

    Concretely, if $M=\qcolimi M_i \in \Ind \D(\vec{R})\pifin[{[0,\vecn{+}1]}]$ and $\phi \colon M \to \cC\units$ corresponds to the compatible maps $\phi_i\colon M_i \to \cC\units$, then
    \begin{equation*}
        (\Th\circ T)(\phi) \;=\; \big(\,\Th(T \phi_i)\in\Gal_{\ndual[\vecn{+}1]{M_i}}(\cC)\,\big)_i,
    \end{equation*}
    where each $T \phi_i$ uses the character for $M_i$. At each stage, the fiber at $0$ is the Thom algebra $\Th(\phi_i)$~(\cref{rmrk:Kummer-underlying-Thom}). When all the Galois animae $\ndual[\vecn{+}1]{M_i}$ are connected, we also write $\Th(\phi)$ for this pro-Galois extension.

% ==============================================================================
\section{Connectedness and Galois closure}
\label{sec:connectedness-and-Galois-closure}
% ==============================================================================
Let $\cC \in \PrVOn$. If the Galois anima $\pimax \cC$ is contractible, then all Galois extensions of $\ounit_{\cC}$ indexed by $(\vecn{+}1)$-finite animae are trivial. In this case, we say that $\ounit_{\cC}$ is Galois-closed. More generally, connectedness gives a filtration on Galois-closedness. The anima $\pimax \cC$ is $\vecm$-connected if and only if all Galois extensions of $\ounit_{\cC}$ indexed by $\vecm$-finite animae are trivial.

For $\vecm \le \vecn{+}1$, the truncation map $\pimax \cC \to \pim \cC$ corresponds to a pro-Galois extension $\ounit_{\cC}\msep$, which we call the $\vecm$-Galois closure of $\ounit_{\cC}$.
The continuous Galois anima of each of its fibers is $\vecm$-connected. In particular, $\ounit_{\cC}\sep \coloneq \ounit_{\cC}\msep[(\vecn{+}1)]$ is a $\pimax \cC$-pro-Galois extension whose fibers have contractible continuous Galois animae. This does not in general imply that their underlying algebras are Galois-closed.

This allows us to study $\pimax \cC$ one degree at a time. For example, when $\vecn = \chrHeight\delta_P$ for some $P \subseteq \PP$, the $P$-typical Postnikov filtration gives a tower of pro-Galois extensions
\begin{equation*}
    \ounit_{\cC}\msep[0] \;\too\; \ounit_{\cC}\msep[\delta_P] \;\too\; \ounit_{\cC}\msep[2\delta_P] \;\too\; \cdots \;\too\; \ounit_{\cC}\msep[(\chrHeight{+}1)\delta_P].
\end{equation*}
Thus, at each step, one only has to Galois-close in a single degree.
The $0$-th Galois closure chooses a connected component, while the $1$-st is the classical Galois closure with respect to finite $P$-groups.
Higher Galois closures are controlled by animae of the form $\B^k M$, for $M$ a finite abelian group. These are the underlying animae of $\pi$-finite spectra, so Kummer theory can be used to classify the corresponding Galois extensions.

When $\cC$ itself is obtained by categorification, say $\cC = \ModC[\cD]$ with $\cD \in \PrVOn[\vecn{-}1]$, its unit is $\ounit_{\cC} = \cD$. For $\vecm \le \vecn$, categorification also identifies the Galois closures~(\cref{cor:categorification-and-closure})
\begin{equation*}
    \ounit_{\cC}\msep \;\simeq\; \Mod_{\ounit_{\cD}\msep[\vecm]}(\cD),
\end{equation*}
so only the top Galois closure remains to be studied separately.

In~\cref{subsec:connectedness}, we study connectedness and define Galois closures. 
In~\cref{subsec:pi-finite-and-pi-torsion}, we relate connectedness to $\pi$-torsion units and the Brown--Comenetz dual. 
We then identify the \emph{continuous $\pi$-torsion units} of Galois closures with the Brown--Comenetz dual~(\cref{prop:continuous-mu-of-Galois-closure}). 
Finally, in~\cref{subsec:cyclotomic-map}, we use the \emph{cyclotomic local system} to compute the top Galois group and construct the corresponding Galois closure.

% ==============================================================================
\subsection{Connectedness}
\label{subsec:connectedness}
% ==============================================================================
    We now study categorical connectedness, defined as the connectedness of the Galois anima.
    
    \begin{definition}
        Let $\cC \in \PrVOn$ and $\vecm \le \vecn{+}1$. We say that $\cC$ is $\vecm$-connected if $\pimax \cC$ is $\vecm$-connected, equivalently if $\pim \cC \simeq \pt$.
        By~\cref{lem:truncation-of-Galois-anima}, this holds if and only if all Galois extensions of $\ounit_{\cC}$ indexed by $\vecm$-finite animae are trivial.
    \end{definition}

    \begin{definition}
        We say that $\cC$ is $\sadeg$-connected if it is $\vecm$-connected for the constant connectivity function with value $\sadeg$. 
        We say that $\cC$ is $\sadeg$-connected at the prime $p$ if it is $\sadeg \delta_p$-connected.
    \end{definition}

    \begin{remark}
        For $0 \le \sadeg \le \chrHeight_p{+}1$, our notion of $\sadeg$-connectedness at $p$ agrees with the $\sadeg$-connectedness of $\ModC$ at $p$ in the sense of~\cite[Definition~6.25]{BCSY-Fourier}.
        Indeed, \cref{prop:galois-anima-of-categorification} identifies the relevant Galois animae, while~\cref{prop:dualizability-of-m-finite,cor:Mod-affine-in-VO} and~\cite[Corollary~3.11]{Keidar-2026-coGalois} identify $A$-Galois extensions with the categorical augmentations used there. 
        For $\sadeg \le \chrHeight_p$, the same argument applied directly to $\cC$, using~\cref{thm:affine-in-VO}, shows that our notion also agrees with the $\sadeg$-connectedness of $\cC$ in that sense; compare~\cite[Corollary~6.40]{BCSY-Fourier}.
    \end{remark}

    \begin{warn}
        As our definition of connectedness is categorified compared to that of~\cite{BCSY-Fourier}, there is a shift in the top degree.
        For $\cC \in \PrVOn$, our definition allows $\cC$ to be $(\chrHeight_p{+}1)$-connected at $p$. By contrast, the notion of connectedness in~\cite{BCSY-Fourier}, when applied directly to $\cC$, never allows $(\chrHeight_p{+}1)$-connectedness at $p$; see~\cite[Proposition~6.37]{BCSY-Fourier}.
    \end{warn}

    We first show that connectedness implies orientability. 
    This is analogous to the fact that a separably closed field is cyclotomically closed.
    The following was proved in~\cite[Proposition~6.44]{BCSY-Fourier} for $0 \le \vecm \le \vecn{-}1$. We give a different proof extending the range to $0 \le \vecm \le \vecn$.
    \begin{proposition}
    \label{prop:connectedness=>orientability}
        Let $\cC \in \PrVOn$ be $(\vecm{+}1)$-connected for $0 \le \vecm \le \vecn$. Then $\cC$ is $(\tau_{\le \vecm}\SS, \vecn)$-orientable.
    \end{proposition}
    \begin{proof}
        By~\cref{prop:orientation-ring-of-the-sphere}, the universal oriented algebra $\ounit_{\cC}[\omega_{\tau_{\le \vecm}\SS}^{(\vecn)}]$ is pro-Galois with Galois pro-anima $\bigsqcap_p \B\tau_{\le \sadeg_p}\SS_p\units$. 
        Write $\bigsqcap_p\tau_{\le\sadeg_p}\SS_p\units=\qlimi G_i$ with each $\B G_i$ an $(\vecm{+}1)$-finite anima. By $(\vecm{+}1)$-connectedness, $\triv \colon \B G_i \to \Gal_{\B G_i}(\cC)$ is an isomorphism. Thus the space of trivializations of each finite-stage extension at the basepoint of $\B G_i$ is nonempty and $\pi$-finite. These spaces form a cofiltered system, whose limit is nonempty by~\cite[Lemma~E.4.5.3]{Lurie-SAG}. Choosing compatible trivializations, we get an isomorphism of underlying algebras
        \begin{equation*}
            \ounit_{\cC}[\omega_{\tau_{\le\vecm}\SS}^{(\vecn)}] \;\simeq\; \colim_i\ounit_{\cC}^{G_i} \qin \CAlg(\cC).
        \end{equation*}
        Evaluation at the unit of each $G_i$ gives compatible augmentations, and hence a (non-equivariant) map of commutative algebras
        \begin{equation*}
            \ounit_{\cC}[\omega_{\tau_{\le\vecm}\SS}^{(\vecn)}] \;\simeq\; \colim_i\ounit_{\cC}^{G_i} \;\too\; \ounit_{\cC}.
        \end{equation*}
        As $\ounit_{\cC}[\omega_{\tau_{\le \vecm}\SS}^{(\vecn)}]$ represents $(\tau_{\le \vecm}\SS, \vecn)$-orientations, this provides an orientation of $\cC$.
    \end{proof}

    \begin{definition}
        Let $\cC \in \PrVOn$, $\vecm \le \vecn{+}1$ and $R \in \CAlg(\cC)$. We say that $R$ is $\vecm$-connected if $\Mod_R(\cC)$ is $\vecm$-connected.
    \end{definition}

    \begin{definition}
        Let $\cC \in \PrVOn$ and let $A$ be a $(\vecn{+}1)$-finite anima. We say that $A$ is \emph{$\cC$-reflective} if the map $\triv \colon A \to \Gal_A(\cC)$ is an isomorphism of animae.
    \end{definition}

    Thus, $\cC$ is $\vecm$-connected if and only if every $\vecm$-finite anima is $\cC$-reflective.
    
    The following closure properties give criteria for detecting connectedness.

    \begin{lemma}[{\cite[Proposition~6.33]{BCSY-Fourier}}]
    \label{lem:reflective-closed-under-pullbacks}
        $\cC$-reflective $(\vecn{+}1)$-finite animae are closed under pullbacks.
    \end{lemma}
    \begin{proof}
        Let $A \to B \gets C$ be a pullback diagram of $\cC$-reflective $(\vecn{+}1)$-finite animae. Since $\Gal_{(-)}(\cC) \simeq \Map(\pimax \cC,-)$ preserves pullbacks,
        \begin{equation*}
            \Gal_{A \times_B C}(\cC) \;\simeq\; \Gal_A(\cC) \times_{\Gal_B(\cC)} \Gal_C(\cC).
        \end{equation*}
        Under this isomorphism, the trivial extension map for $A \times_B C$ is the pullback of the trivial extension maps for $A$, $B$ and $C$, and is therefore an isomorphism.
    \end{proof}

    \begin{corollary}
    \label{cor:simply-connected-reflective}
        Let $\cC \in \PrVOn$ and $\vecm \le \vecn{+}1$. Assume that $\cC$ is $\sadeg_p$-connected at $p$ for every prime $p$. Then every simply connected $\vecm$-finite anima is $\cC$-reflective.
    \end{corollary}
    \begin{proof}
        Let $A$ be a simply connected $\vecm$-finite anima.
        Then $A \simeq \bigsqcap_p A_{(p)}$. Each $A_{(p)}$ is an $\sadeg_p$-finite $p$-anima and is therefore $\cC$-reflective by assumption. Only finitely many of the $A_{(p)}$ are non-contractible, so~\cref{lem:reflective-closed-under-pullbacks} implies that $A$ is $\cC$-reflective.
    \end{proof}

    \begin{lemma}[{\cite[Proposition~6.34]{BCSY-Fourier}}]
    \label{lem:reflective-closed-under-extensions}
        Let $f \colon A \to B$ be a map of $(\vecn{+}1)$-finite animae with $\pi$-finite fibers. Assume that $B$ is $\cC$-reflective and that the fibers $A_b$ are all $\cC$-reflective. Then $A$ is $\cC$-reflective.
    \end{lemma}
    \begin{proof}
        Consider the commutative diagram
        \begin{equation*}
            \begin{tikzcd}
                A & B \\
                {\Gal_A(\cC)} & {\Gal_B(\cC).}
                \arrow[from=1-1, to=1-2]
                \arrow["{\rotatebox{90}{$\sim$}}", from=1-2, to=2-2]
                \arrow[from=1-1, to=2-1]
                \arrow[from=2-1, to=2-2]
            \end{tikzcd}
        \end{equation*}
        Since $\Gal_{(-)}(\cC) \simeq \Map(\pimax\cC,-)$ preserves pullbacks, the fiber of $\Gal_A(\cC) \to \Gal_B(\cC)$ over the point corresponding to $b \in B$ is $\Gal_{A_b}(\cC)$. Since $A_b$ is $\cC$-reflective, this gives the diagram
        \begin{equation*}
            \begin{tikzcd}
                {A_b} & A & B \\
                {\Gal_{A_b}(\cC)} & {\Gal_A(\cC)} & {\Gal_B(\cC)}
                \arrow[from=1-1, to=1-2]
                \arrow["{\rotatebox{90}{$\sim$}}", from=1-1, to=2-1]
                \arrow[from=2-1, to=2-2]
                \arrow[from=1-2, to=1-3]
                \arrow["{\rotatebox{90}{$\sim$}}", from=1-3, to=2-3]
                \arrow[from=1-2, to=2-2]
                \arrow[from=2-2, to=2-3]
            \end{tikzcd}
        \end{equation*}
        at each $b \in B$. Therefore $A \to \Gal_A(\cC)$ is an isomorphism.
    \end{proof}

    \begin{corollary}
    \label{cor:1-connected+conneted-at-all-p}
        Let $\cC \in \PrVOn$ and $\vecm \le \vecn{+}1$. Assume that $\cC$ is both $1$-connected and $\sadeg_p$-connected at $p$ for all primes $p$. Then $\cC$ is $\vecm$-connected.
    \end{corollary}
    \begin{proof}
        Let $A$ be a $\vecm$-finite anima and consider the map $A \to \tau_{\le 1} A$. Since $\cC$ is $1$-connected, $\tau_{\le 1} A$ is $\cC$-reflective.
        Every fiber is simply connected and $\vecm$-finite, and is therefore $\cC$-reflective by~\cref{cor:simply-connected-reflective}. The result now follows from~\cref{lem:reflective-closed-under-extensions}.
    \end{proof}

    \begin{proposition}[{\cite[Proposition~6.35]{BCSY-Fourier}}]
    \label{cor:connctedness-at-p-iff-Cp-refelctive}
        Let $\cC \in \PrVOn$ and $0 \le \sadeg \le \chrHeight_p{+}1$. Then $\cC$ is $\sadeg$-connected at $p$ if and only if the anima $\B^{\sadeg} \Cp$ is $\cC$-reflective.
    \end{proposition}
    \begin{proof}
        The \quotes{only if} direction is immediate.
        Conversely, assume that $\B^{\sadeg}\Cp$ is $\cC$-reflective.\linebreak
        By~\cref{lem:reflective-closed-under-pullbacks}, reflective animae are closed under loops, so $\B^k\Cp$ is $\cC$-reflective for every $0 \le k \le \sadeg$. As $\Cp$ is $\cC$-reflective, the unit $\ounit_{\cC}$ is nonzero and has no nontrivial idempotents. Thus $\cC$ is $0$-connected, and every finite set is $\cC$-reflective.
        Every connected $\sadeg$-finite $p$-anima can be constructed from $\B^k \Cp$, $1 \le k \le \sadeg$, by finitely many extensions, and is therefore $\cC$-reflective by~\cref{lem:reflective-closed-under-extensions}.
        Again, by~\cref{lem:reflective-closed-under-extensions}, every $\sadeg$-finite $p$-anima is $\cC$-reflective.
    \end{proof}
    
    % \begin{lemma}
    % \label{lem:endomorphisms-of-connected-Galois}
    %     Let $\cC \in \PrVOn$ and $\vecm \le \vecn$. Let $A$ be an $(\vecm{+}1)$-finite anima. Let $R \in \Gal_A(\cC)$ such that $R_a$ is $\vecm$-connected for any $a \in A$.
    %     Then there is an isomorphism of $A \times A$-local systems
    %     \begin{equation*}
    %         \lhom_{\CAlg(\cC)}(\pr_2^* R, \pr_1^* R) \;\simeq\; \univcogal{A} \qin \An^{A \times A}.
    %     \end{equation*}
    %     In particular, for any $a \in A$, there is an isomorphism of groups
    %     \begin{equation*}
    %         \End_{\CAlg(\cC)}(R_a) \;\simeq\; \Omega_a A.
    %     \end{equation*}
    % \end{lemma}
    
    % \begin{proof}
    %     By~\cref{???}, 
    %     \begin{equation*}
    %         \hom_{\CAlg(\cC)}(\pr_2^* R, \pr_1^* R) \;\simeq\; \G_{\id, R, \cC}.
    %     \end{equation*}
    %     The canonical map $\univcogal{A} \to \hom_{\CAlg(\cC)}(\pr_2^* R, \pr_1^* R)$, at $(a,b) \in A \times A$ is  the loops of the trivial Galois extension map
    %     \begin{equation*}
    %         \Omega_a A \to \Omega_{\triv_a} \Gal_A(\Mod_{R_a}(\cC)) \;\simeq\; \Omega_{\triv_a}\Map(\pim[\vecm{+}1](R_a), A) \;\simeq\; \Map(\pim[\vecm{+}1](R_a), \Omega_a A).
    %     \end{equation*}
    %     As $R_a$ is $\vecm$-connected, and $\Omega_a A$ is $\vecm$-truncated
    %     \begin{equation*}
    %         \Map(\pim[\vecm{+}1](R_a), \Omega_a A) \;\simeq\; \Map(\pt, \Omega_a A) \;\simeq\; \Omega_a A.
    %     \end{equation*}
    % \end{proof}
    
    % -----------------------------------------------------------------------------
    \subsubsection*{Galois closures}
    % -----------------------------------------------------------------------------
    
    We now define Galois closures, using the truncation maps of the Galois anima.
    
    \begin{definition}
        Let $\cC \in \PrVOn$ and $\vecm \le \vecn{+}1$. 
        We define the $\vecm$-Galois closure of $\ounit_{\cC} \in \CAlg(\cC)$ as the pro-Galois extension $\ounit_{\cC}\msep \in \ProGal_{\pim \cC}(\cC)$ corresponding to the truncation map
        \begin{equation*}
            \pimax \cC \;\too\; \tau_{\le \vecm} \pimax \cC \;\simeq\; \pim \cC.
        \end{equation*}
        We denote the $(\vecn{+}1)$-Galois closure of $\ounit_{\cC}$ simply by $\ounit_{\cC}\sep \coloneq \ounit_{\cC}\msep[(\vecn{+}1)]$.
    \end{definition}
        
    \begin{proposition}
    \label{prop:galois-closure-is-closed}
        Let $\cC \in \PrVOn$ and $\vecm \le \vecn{+}1$. For every point $x \in \lim \pim \cC$, the continuous Galois anima
        \begin{equation*}
            \pimaxcts((\ounit_{\cC}\msep)_x)
        \end{equation*}
        is $\vecm$-connected. In particular, the continuous Galois anima of every fiber of $\ounit_{\cC}\sep$ is contractible.
    \end{proposition}
    \begin{proof}
        The extension $\ounit_{\cC}\msep$ is classified by the identity of $\pim\cC$. By~\cref{cor:fiber-sequence-pro-galois}, $\pimcts((\ounit_{\cC}\msep)_x)$ is the fiber of this identity over $x$, and is therefore contractible. Since $\vecm$-truncation commutes with cofiltered limits of pro-animae, we get
        \begin{equation*}
            \tau_{\le\vecm}\pimaxcts((\ounit_{\cC}\msep)_x) \;\simeq\; \pimcts((\ounit_{\cC}\msep)_x) \;\simeq\; \pt.
        \end{equation*}
    \end{proof}

    \begin{corollary}
        In the notation of~\cref{prop:galois-closure-is-closed}, assume in addition that $\pim \cC \in \Anpi[\vecm] \subseteq \Pro\Anpi[\vecm]$. Then for every $x \in \pim\cC$ the Galois anima $\pimax((\ounit_{\cC}\msep)_x)$ is $\vecm$-connected. In particular, if $\pimax\cC \in \Anpi[(\vecn{+}1)]$, every fiber of $\ounit_{\cC}\sep$ is Galois-closed.
    \end{corollary}
    \begin{proof}
        When $\pim\cC$ is an actual $\vecm$-finite anima, the pro-Galois extension $\ounit_{\cC}\msep$ is represented by an actual Galois extension. 
        For each fiber, the continuous Galois anima therefore agrees with the ordinary Galois anima, and the result follows from~\cref{prop:galois-closure-is-closed}.
    \end{proof}

    \begin{warn}
    \label{warn:continuous-vs-underlying-Galois-closure}
        \cref{prop:galois-closure-is-closed} concerns the continuous Galois anima of the filtered system. If $\ounit_{\cC}\msep$ is represented by a compatible system $R_i \in \Gal_{A_i}(\cC)$, the corresponding fiber of its underlying $(\lim \pim \cC)$-local system is
        \begin{equation*}
            {(\underline{\ounit_{\cC}\msep})}_x \;=\; \colim_i (R_i)_{x_i}.
        \end{equation*}
        Since $\pimax$ does not generally commute with filtered colimits, it does not follow that $\pimax({(\underline{\ounit_{\cC}\msep})}_x)$ is $\vecm$-connected. In particular, for the full Galois closure it need not be contractible. This additional conclusion does hold in some examples computed in this paper.
    \end{warn}

    \begin{corollary}
    \label{cor:categorification-and-closure}
        Let $\cC \in \PrVOn$. Then for any $\vecm \le \vecn{+}1$ there is an isomorphism of pro-Galois extensions
        \begin{equation*}
            \cC\msep \;\simeq\; \Mod_{\ounit_{\cC}\msep}(\cC).
        \end{equation*}
    \end{corollary}
    \begin{proof}
        The isomorphism of~\cref{rmrk:explicit-iso-of-categorification}, applied at every finite stage, sends the system $\ounit_{\cC}\msep$ to the system $\Mod_{\ounit_{\cC}\msep}(\cC)$. Both systems correspond to the truncation map $\pimax\cC \to \pim\cC$, so the latter is $\cC\msep$.
    \end{proof}

\subsection{Connectedness and \texorpdfstring{$\pi$}{pi}-torsion}
\label{subsec:pi-finite-and-pi-torsion}
% ==============================================================================
    Following~\cite{BCSY-Fourier}, we recall the notion of $\pi$-torsion spectra and relate it to connectedness via Kummer theory.
    The maps from $\pi$-finite spectra to $\cC\units$ in Kummer theory~(\cref{thm:kummer}) depend only on the $\pi$-torsion of $\cC\units$.
    
    \begin{definition}
        Let $\Sp\pitor \subseteq \cnSp$ be the full subcategory generated under colimits by connective $\pi$-finite spectra. A spectrum in $\Sp\pitor$ is said to be $\pi$-torsion. Denote the right adjoint to the inclusion by
        \begin{equation*}
            (-)\pitor \colon \cnSp \;\too\; \Sp\pitor.
        \end{equation*}
    \end{definition}

    \begin{lemma}
        Let $X \in \Sp\pitor$. Then $X \simeq \bigoplus_p X_{(p)}$.
    \end{lemma}
    \begin{proof}
        The claim holds for $\pi$-finite spectra and is preserved under colimits. It therefore holds for all $\pi$-torsion spectra.
    \end{proof}

    \begin{remark}
        The above lemma gives a fully faithful embedding $\Sp\pifin \subseteq \Sp\pitor \into \bigsqcap_p \cnSp_{(p)}$.
    \end{remark}

    \begin{definition}
        Let $\vecm \colon \PP \to \ZZ_{\ge 0}$. The iterated loops, iterated suspension, truncation, and connected cover functors 
        \begin{equation*}
            \Omega^{\sadeg_p}, \Sigma^{\sadeg_p}, \tau_{\le \sadeg_p}, \tau_{> \sadeg_p} \colon \cnSp_{(p)} \;\too\; \cnSp_{(p)}
        \end{equation*}
        induce endofunctors
        \begin{equation*}
            \Omega^{\vecm}, \Sigma^{\vecm}, \tau_{\le \vecm}, \tau_{> \vecm} \colon \bigsqcap_p \cnSp_{(p)} \;\too\; \bigsqcap_p \cnSp_{(p)}
        \end{equation*}
        which restrict to endofunctors of $\Sp\pifin$, $\Sp\pitor$.
    \end{definition}

    \begin{remark}
        For a $\pi$-finite spectrum $X$, the underlying anima of the $\vecm$-truncation $\tau_{\le \vecm} X$ is the $\vecm$-truncation of the underlying anima in the sense of~\cref{def:pro-truncation} (thought of as a constant pro-anima).
    \end{remark}

    \begin{definition}
        Let $\Sp\pifin[{[0,\vecn]}] \subseteq \Sp\pifin$ and $\Sp\pitor[{[0,\vecn]}] \subseteq \Sp\pitor$ be the full subcategories consisting of spectra whose $p$-localizations are $\chrHeight_p$-truncated for all $p$.
    \end{definition}

    \begin{proposition}[{cf.~\cite[Lemma~6.57]{BCSY-Fourier}}]
    \label{prop:pitor-is-Ind-pifin}
        There is an isomorphism of categories
        \begin{equation*}
            \Sp\pitor[{[0,\vecn]}] \;\simeq\; \Ind(\Sp\pifin[{[0,\vecn]}]).
        \end{equation*}
    \end{proposition}
    \begin{proof}
        As in the cited lemma, $\Sp\pifin[{[0,\vecn]}]$ generates $\Sp\pitor[{[0,\vecn]}]$ under filtered colimits, so it remains to show that every $X \in \Sp\pifin[{[0,\vecn]}]$ is compact in $\Sp\pitor[{[0,\vecn]}]$.
        For $X \in \Sp\pifin[{[0,\vecn]}]$ and $Y \in \Sp\pitor[{[0,\vecn]}]$, primary decomposition gives
        \begin{equation*}
            \Map(X,Y) \;\simeq\; \bigsqcap_p \Map(X_{(p)},Y_{(p)}).
        \end{equation*}
        Only finitely many factors are nontrivial since $X$ is $\pi$-finite. By the cited lemma, each $X_{(p)}$ is compact among $\chrHeight_p$-truncated $p$-local $\pi$-torsion spectra. Since $p$-localization and finite products commute with filtered colimits, $X$ is compact in $\Sp\pitor[{[0,\vecn]}]$.
    \end{proof}
    
    \begin{definition}
    \label{def:pi-torsion}
        For a symmetric monoidal category $\cC$ and $R \in \CAlg(\cC)$, define
        \begin{equation*}
            \mu_{\SS}(R) \;\coloneq\; (R\units)\pitor, \qquad \mu_p(R) \;\coloneq\; \hom(\Cp, R\units) \;\simeq\; \hom(\Cp, \mu_{\SS}(R)).
        \end{equation*}
        In particular, we denote the spectra of $\pi$-torsion and $p$-torsion Picard elements by $\mu_{\SS}(\cC)$ and $\mu_p(\cC)$, respectively.
    \end{definition}

    \begin{corollary}
    \label{cor:kummer-pi-torsion}
        Let $\cC\in\PrVOn$ and let $\vec R \in \bigsqcap_p \CAlg(\plocSp^{[0,\chrHeight_p]})$. Assume that $\cC$ is $(\vec R, \vecn)$-oriented. Then for any $M \in \D(\vec{R})\pifin[{[0,\vecn{+}1]}]$ there is a natural isomorphism
        \begin{equation*}
            \Map_{\cnSp}(M, \mu_{\SS}(\cC)) \;\isotoo\; \Gal_{\ndual[\vecn{+}1]{M}}\cC.
        \end{equation*}
    \end{corollary}
    \begin{proof}
        Since $M$ is $\pi$-torsion, the adjunction defining $\mu_{\SS}(\cC)$ gives
        \begin{equation*}
            \Map_{\cnSp}(M,\mu_{\SS}(\cC)) \;\simeq\; \Map_{\cnSp}(M,\cC\units).
        \end{equation*}
        The result now follows from Kummer theory~(\cref{thm:kummer}).
    \end{proof}

    % -----------------------------------------------------------------------------
    \subsubsection*{Detecting connectedness}
    % -----------------------------------------------------------------------------

    Virtual orientability gives a primewise truncation bound on $\pi$-torsion units.
    \begin{proposition}[{cf.~\cite[Proposition~6.56]{BCSY-Fourier}}]
    \label{prop:pi-tor-and-height}
        Let $\cC \in \PrVOn$ and $R \in \CAlg(\cC)$. Then $\mu_{\SS}(R) \in \Sp\pitor[{[0,\vecn]}]$.
    \end{proposition}
    \begin{proof}
        For every prime $p$, the $p$-localization of $\mu_{\SS}(R)$ is the spectrum $\mu_{\SS_p}(R)$ of $p$-local $\pi$-torsion units. The algebra $R$ has height $\chrHeight_p$ at $p$, so~\cite[Proposition~6.56]{BCSY-Fourier} shows that $\mu_{\SS_p}(R)$ is $\chrHeight_p$-truncated.
    \end{proof}

    \begin{proposition}[{cf.~\cite[Theorem~6.58]{BCSY-Fourier}}]
    \label{cor:connected=>In}
        Let $0 \le \vecm \le \vecn$ and $\cC \in \PrVOn$. Assume that $\cC$ is $(\vecm{+}1)$-connected. Then
        \begin{equation*}
            \Omega^{\vecn{+}1 - \vecm} \mu_{\SS}(\cC) \;\simeq\; \Omega^{\vecn-\vecm}\mu_{\SS}(\ounit_{\cC}) \;\simeq\; \In[\vecm].
        \end{equation*}
    \end{proposition}
    \begin{proof}
        By \cref{prop:connectedness=>orientability}, $\cC$ is $(\tau_{\le \vecm}\SS,\vecn)$-orientable.
        Let $M \in \Sp\pifin[{[0,\vecm]}]$. Since $M$ is $\vecm$-truncated, it is naturally a $\tau_{\le \vecm}\SS$-module, and hence so is $\Sigma^{\vecn{+}1-\vecm}M$. Moreover,
        \begin{equation*}
            \ndual[\vecn{+}1]{\Sigma^{\vecn{+}1-\vecm}M} \;\simeq\; \ndual[\vecm]{M} \qin \Sp\pifin[{[0,\vecm]}].
        \end{equation*}
        Choosing a $(\tau_{\le \vecm}\SS, \vecn)$-orientation, Kummer theory and $(\vecm{+}1)$-connectedness now give natural isomorphisms
        \begin{equation*}
            \begin{aligned}
                \Map_{\cnSp}(M,\Omega^{\vecn{+}1-\vecm}\mu_{\SS}(\cC)) &\;\simeq\; \Map_{\cnSp}(\Sigma^{\vecn{+}1-\vecm}M,\mu_{\SS}(\cC)) \\
                &\;\simeq\; \Gal_{\ndual[\vecm]{M}}(\cC) \;\simeq\; \ndual[\vecm]{M} \;\simeq\; \Map_{\cnSp}(M,\In[\vecm]).
            \end{aligned}
        \end{equation*}
        The result follows from \cref{prop:pitor-is-Ind-pifin} and the Yoneda lemma, using $\mu_{\SS}(\ounit_{\cC}) \simeq \Omega\mu_{\SS}(\cC)$.
    \end{proof}

    \begin{proposition}[{cf.~\cite[Proposition~6.38]{BCSY-Fourier}}]
    \label{prop:connected-at-p-iff-mup}
        Let $\cC \in \PrVOn$ be $(\Fp,\chrHeight_p)$-oriented and $0$-connected, and let $0 \le d \le \chrHeight_p{+}1$. Then $\cC$ is $d$-connected at $p$ if and only if there exists an isomorphism
        \begin{equation*}
            \Omega^{\chrHeight_p{+}1-d} \mu_p(\cC) \;\simeq\; \Sigma^d \Cp \qin \cnSp.
        \end{equation*}
    \end{proposition}
    \begin{proof}
        Kummer theory~(\cref{thm:kummer}) gives a natural isomorphism
        \begin{equation*}
            \Gal_{\B^d\Cp}(\cC) \;\simeq\; \Map_{\cnSp}(\Sigma^{\chrHeight_p{+}1-d}\Cp,\cC\units) \;\simeq\; \Omega^{\chrHeight_p{+}1-d}\mu_p(\cC),
        \end{equation*}
        where we used $\ndual[\vecn{+}1]{\Sigma^{\chrHeight_p{+}1-d}\Cp} \simeq \B^d\Cp$. If $\cC$ is $d$-connected at $p$, the canonical map $\B^d\Cp \to \Gal_{\B^d\Cp}(\cC)$ is an isomorphism. It follows that the underlying anima of $\Omega^{\chrHeight_p{+}1-d}\mu_p(\cC)$ is $\B^d\Cp$, and hence
        \begin{equation*}
            \Omega^{\chrHeight_p{+}1-d}\mu_p(\cC) \;\simeq\; \Sigma^d\Cp.
        \end{equation*}
        
        Conversely, assume that such an isomorphism exists. By~\cref{cor:connctedness-at-p-iff-Cp-refelctive} it is enough to prove that $\B^d\Cp$ is $\cC$-reflective.
        Consider its composition with the Kummer isomorphism and the trivial Galois extension map
        \begin{equation*}
            f \colon \B^d\Cp \;\xtoo{\triv}\; \Gal_{\B^d\Cp}(\cC) \;\simeq\; \Omega^{\chrHeight_p{+}1-d}\mu_p(\cC) \;\simeq\; \B^d\Cp.
        \end{equation*}
        As both its source and target are $(d-1)$-connected, it is enough to show that $\Omega^d f$ is an isomorphism.
        The functor $\Gal_{(-)}(\cC)$ preserves finite limits, so $\Omega^d f$ is the trivial-extension map followed by an isomorphism,
        \begin{equation*}
            \Cp \;\xtoo{\triv}\; \Gal_{\Cp}(\cC) \;\isotoo\; \Cp.
        \end{equation*}
        The first map is an isomorphism since $\cC$ is $0$-connected.
    \end{proof}

    \begin{corollary}
    \label{cor:1-connected-and-mup}
        Let $\cC \in \PrVOn$. Assume that $\cC$ is $1$-connected. Then for any $1 \le \vecd \le \vecn{+}1$, $\cC$ is $\vecd$-connected if and only if $\Omega^{\chrHeight_p{+}1-d_p} \mu_p(\cC) \simeq \Sigma^{d_p} \Cp$ for all $p$.
    \end{corollary}
    \begin{proof}
        By \cref{prop:connectedness=>orientability}, $\cC$ is $(\tau_{\le 0}\SS,\vecn)$-orientable, and hence $(\Fp,\chrHeight_p)$-orientable at every prime $p$. The claim now follows from~\cref{cor:1-connected+conneted-at-all-p,prop:connected-at-p-iff-mup}.
    \end{proof}

    The following summarizes the relation between Galois-closedness and the Brown--Comenetz dual.
    \begin{proposition}
    \label{prop:Galois-closure-iff-In}
        Let $\cC \in \PrVOn$ and assume that $\cC$ is $1$-connected. Then:
        \begin{enumerate}[label=(\arabic*)]
            \item \label{item:In=>Galois-closed}
            If $\mu_{\SS}(\cC) \simeq \In[\vecn{+}1]$ then $\ounit_{\cC}$ is Galois-closed in $\cC$.
            \item \label{item:Galois-closed=>In}
            If $\ounit_{\cC}$ is Galois-closed in $\cC$, then $\Omega \mu_{\SS}(\cC) \simeq \mu_{\SS}(\ounit_{\cC}) \simeq \In[\vecn] \simeq \Omega \In[\vecn{+}1]$.
        \end{enumerate}
    \end{proposition}
    \begin{proof}
        The first claim follows from~\cref{cor:1-connected-and-mup}. Indeed,
        \begin{equation*}
            \mu_p(\cC) \;\simeq\; \hom(\Cp, \mu_{\SS}(\cC)) \;\simeq\; \hom(\Cp, \In[\vecn{+}1]) \;\simeq\; \Sigma^{\chrHeight_p{+}1}\Cp.
        \end{equation*}
        The second claim is~\cref{cor:connected=>In} for $(\vecn{+}1)$-connectedness.
    \end{proof}        

    \begin{remark}
        Applied primewise to $\ModC$,~\cite[Corollary~6.59]{BCSY-Fourier} identifies the condition $\mu_{\SS}(\cC) \simeq \In[\vecn{+}1]$ with the conjunction of $(\vecn{+}1)$-connectedness of $\cC$ and $(\SS,\vecn{+}1)$-orientability of $\ModC$.
    \end{remark}

% ==============================================================================
\subsection{Continuous \texorpdfstring{$\pi$}{pi}-torsion}
% ==============================================================================

    The fibers of pro-Galois extensions are ind-algebras. To study their torsion units, we extend the functor $\mu_{\SS}$ and the results of the preceding subsection to ind-algebras.

    \begin{definition}
        Let $\cC$ be a presentably symmetric monoidal category. Define
        \begin{equation*}
            \mucts \colon \Ind\CAlg(\cC) \;\too\; \Sp\pitor
        \end{equation*}
        as the filtered-colimit-preserving functor extending $\mu_{\SS}$.
    \end{definition}

    \begin{corollary}
        Let $\cC \in \PrVOn$ and $R \in \Ind\CAlg(\cC)$. Then $\mucts(R) \in \Sp\pitor[{[0,\vecn]}]$.
    \end{corollary}
    \begin{proof}
        By~\cref{prop:pi-tor-and-height}, the claim holds at every stage of $R$. The result follows since $\Sp\pitor[{[0,\vecn]}]$ is closed under filtered colimits by~\cref{prop:pitor-is-Ind-pifin}.
    \end{proof}

    By~\cref{prop:Galois-closure-iff-In}\labelcref{item:Galois-closed=>In}, if $\ounit_{\cC}$ is Galois-closed, then $\mu_{\SS}(\ounit_{\cC}) \simeq \In[\vecn]$. If the Galois closure $\ounit_{\cC}\sep$ is represented by an honest Galois extension, the same result applies to each of its fibers $(\ounit_{\cC}\sep)_x$. We now prove the continuous analogue for a pro-Galois closure.

    \begin{proposition}
    \label{prop:continuous-mu-of-Galois-closure}
        Let $\cC \in \PrVOn$. Then for any $x \in \lim\pimax \cC$
        \begin{equation*}
            \mucts((\ounit_{\cC}\sep)_x) \;\simeq\; \In[\vecn].
        \end{equation*}
    \end{proposition}

    The proof uses two results. We first characterize $\In[\vecn]$ by its groups of homotopy classes of maps from $\pi$-finite spectra, without requiring naturality~(\cref{lem:universal-property-In}). 
    We then show that every $\pi$-finite spectrum is a module over a $\pi$-finite ring~(\cref{cor:pifin-spectrum-over-pifin-ring}), whose cyclotomic extension provides compatible orientations at finite stages of the Galois closure.

    % -----------------------------------------------------------------------------
    \subsubsection*{A universal property of $\In$}
    % -----------------------------------------------------------------------------

    For any $X\in\Sp\pitor$, homotopy classes of maps $X \to \In[\vecn]$ correspond to choices of characters $\pi_{\chrHeight_p} X_{(p)} \to \QQ_p/\ZZ_p$ for all $p$. This property classifies $\In[\vecn]$, even without requiring naturality.
    \begin{lemma}
    \label{lem:universal-property-In}
        Let $I \in \Sp\pitor[{[0,\vecn]}]$ such that for all $X \in \Sp\pifin[{[0,\vecn]}]$
        \begin{equation*}
            [X, I] \;\simeq\; \bigoplus_p \widehat{\pi_{\chrHeight_p} X_{(p)}}.
        \end{equation*}
        Then $I \simeq \In[\vecn]$.
    \end{lemma}
    \begin{proof}
        By primary decomposition it is enough to assume $\vecn = \chrHeight \delta_p$ and that $I$ is $p$-local.
        Since $I$ is $\chrHeight$-truncated
        \begin{equation*}
            \pi_{\chrHeight}(I)[p^k] \;\simeq\; [\Sigma^{\chrHeight}\ZZ/p^k,I] \;\simeq\; \ZZ/p^k.
        \end{equation*}
        Since $\pi_{\chrHeight} I$ is $p$-torsion, it is the union of its cyclic $p^k$-torsion subgroups, so $\pi_{\chrHeight}I \simeq \QQ_p/\ZZ_p$. 
        Choose such an isomorphism. By the above, it corresponds to a map $f \colon I \to \Inprime$ inducing this isomorphism on $\pi_{\chrHeight}$.

        By~\cref{prop:pitor-is-Ind-pifin}, it is enough to show that
        \begin{equation*}
            \Map(X,f) \colon \Map(X,I) \;\too\; \Map(X,\Inprime)
        \end{equation*}
        is an isomorphism for every $X\in\plocSp\pifin[{[0,\chrHeight]}]$. These mapping animae are $\chrHeight$-truncated, so it is enough to show that
        \begin{equation*}
            [\Sigma^kX,f] \colon [\Sigma^kX,I] \;\too\; [\Sigma^kX,\Inprime]
        \end{equation*}
        is an isomorphism for $0\le k\le\chrHeight$. Since $[\Sigma^kX,f]=[\tau_{\le\chrHeight}\Sigma^kX,f]$ and $\tau_{\le\chrHeight}\Sigma^kX$ is again $p$-local and $\chrHeight$-finite, we may assume $k=0$.

        Consider the cofiber sequence
        \begin{equation*}
            \Sigma^{\chrHeight}\pi_{\chrHeight}X \;\too\; X \;\too\; \tau_{\le\chrHeight-1}X.
        \end{equation*}
        The map $f$ induces a map of exact sequences of abelian groups
        \begin{equation*}
            \begin{tikzcd}
                {[\tau_{\le\chrHeight-1}X,I]} & {[X,I]} & {[\Sigma^{\chrHeight}\pi_{\chrHeight}X,I]} \\
                {[\tau_{\le\chrHeight-1}X,\Inprime]} & {[X,\Inprime]} & {[\Sigma^{\chrHeight}\pi_{\chrHeight}X,\Inprime].}
                \arrow[from=1-1,to=1-2]
                \arrow[from=1-1,to=2-1]
                \arrow[from=1-2,to=1-3]
                \arrow[from=1-2,to=2-2]
                \arrow[from=1-3,to=2-3]
                \arrow[from=2-1,to=2-2]
                \arrow[from=2-2,to=2-3]
            \end{tikzcd}
        \end{equation*}
        Both left terms are zero, by the hypothesis and the defining property of $\Inprime$, respectively. Therefore, the right horizontal maps are injective. Each is a map between finite groups of order $|\pi_{\chrHeight}X|$, so both are isomorphisms. Moreover, since $I$ and $\Inprime$ are $\chrHeight$-truncated,
        \begin{equation*}
            \begin{aligned}
                [\Sigma^{\chrHeight}\pi_{\chrHeight}X,I] &\;\simeq\; \Hom_{\Ab}(\pi_{\chrHeight}X,\pi_{\chrHeight}I), \\
                [\Sigma^{\chrHeight}\pi_{\chrHeight}X,\Inprime] &\;\simeq\; \Hom_{\Ab}(\pi_{\chrHeight}X,\pi_{\chrHeight}\Inprime).
            \end{aligned}
        \end{equation*}
        Thus the map of exact sequences becomes
        \begin{equation*}
            \begin{tikzcd}
                0 & {[X,I]} & {\Hom_{\Ab}(\pi_{\chrHeight}X,\pi_{\chrHeight}I)} \\
                0 & {[X,\Inprime]} & {\Hom_{\Ab}(\pi_{\chrHeight}X,\pi_{\chrHeight}\Inprime),}
                \arrow[from=1-1,to=1-2]
                \arrow[from=1-1,to=2-1]
                \arrow["{\raisebox{-0.4ex}[0pt][0pt]{$\sim$}}",from=1-2,to=1-3]
                \arrow[from=1-2,to=2-2]
                \arrow["{\rotatebox{90}{\raisebox{-0.7ex}[0pt][0pt]{$\sim$}}}",from=1-3,to=2-3]
                \arrow[from=2-1,to=2-2]
                \arrow["{\raisebox{-0.4ex}[0pt][0pt]{$\sim$}}",from=2-2,to=2-3]
            \end{tikzcd}
        \end{equation*}
        where the right vertical map is an isomorphism by the choice of $f$. Hence $[X,f]$ is an isomorphism, which completes the proof.
    \end{proof}

    % -----------------------------------------------------------------------------
    \subsubsection*{$\pi$-finite spectra as modules}
    % -----------------------------------------------------------------------------

    We now realize $\pi$-finite spectra as modules over $\pi$-finite rings, whose cyclotomic extensions will provide orientations at finite stages of the Galois closure.

    Consider the cobar complex of the map $\SS_{(p)} \to \Fp$
    \begin{equation*}
        \begin{tikzcd}
            {\SS_{(p)}} & \Fp & {\Fp\otimes \Fp} & {\Fp\otimes\Fp\otimes\Fp}
            \arrow[from=1-1, to=1-2]
            \arrow[shift right, from=1-2, to=1-3]
            \arrow[shift left, from=1-2, to=1-3]
            \arrow[between={0.2}{0.8}, from=1-3, to=1-2]
            \arrow[from=1-3, to=1-4]
            \arrow[shift left=2, from=1-3, to=1-4]
            \arrow[shift right=2, from=1-3, to=1-4]
            \arrow[shift left, between={0.2}{0.8}, from=1-4, to=1-3]
            \arrow[shift right, between={0.2}{0.8}, from=1-4, to=1-3]
        \end{tikzcd}\cdots
    \end{equation*}
    and define the rings $\SS_{p,s}$ as the partial totalizations
    \begin{equation*}
        \SS_{p,s} \;\coloneq\; \Tot_s\big(\Fp^{\otimes(\bullet{+}1)}\big).
    \end{equation*}
    By~\cite[Lemma~6.21]{BCSY-Fourier}, the rings $\SS_{p,s}$ are connective and have finite homotopy groups in every degree. In particular, each $\tau_{\le d}\SS_{p,s}$ is $\pi$-finite.

    \begin{lemma}
    \label{lem:pro-constancy-for-pi-finite}
        Let $X$ be a $\pi$-finite $p$-local spectrum. Then the unit map gives an isomorphism
        \begin{equation*}
            X \;\isotoo\; \qlimi[s](\SS_{p,s} \otimes X) \qin \ProSp.
        \end{equation*}
    \end{lemma}
    \begin{proof}
        We follow the proof of~\cite[Proposition~3.20]{Mathew-2016-Galois}. Let $\cC_{\mrm{good}}$ be the category of $p$-local $\pi$-finite spectra $X$ such that
        \begin{equation*}
            X \;\isotoo\; \qlimi[s](\SS_{p,s} \otimes X) \qin \ProSp.
        \end{equation*}
        After tensoring with $\Fp$, the augmented cobar complex is split. Its tower of partial totalizations therefore agrees with the pro-constant object $\Fp$ by~\cite[Example~3.11]{Mathew-2016-Galois}. Tensoring in spectra preserves finite limits, so
        \begin{equation*}
            \Tot_s\big(\Fp^{\otimes(\bullet{+}1)}\otimes\Fp\big) \;\simeq\; \SS_{p,s}\otimes\Fp.
        \end{equation*}
        Thus $\Fp$ lies in $\cC_{\mrm{good}}$. Moreover, $\cC_{\mrm{good}}$ is closed under extensions and shifts. Every $p$-local $\pi$-finite spectrum can be constructed by finitely many extensions and shifts of $\Fp$, and therefore lies in $\cC_{\mrm{good}}$.
    \end{proof}

    \begin{lemma}
    \label{lem:maps-of-pi-finite-are-eventually-module-maps}
        Let $s_0 \ge 0$ and $X,Y$ be connective $\pi$-finite $\SS_{p,s_0}$-modules. Then
        \begin{equation*}
            \Map_{\Sp}(X,Y) \;\simeq\; \colim_{s \ge s_0} \Map_{\Mod_{\SS_{p,s}}}(X,Y).
        \end{equation*}
    \end{lemma}
    \begin{proof}
        Applying the pro-isomorphism of~\cref{lem:pro-constancy-for-pi-finite} iteratively, we get for every $t \ge 0$
        \begin{equation*}
            X \;\isotoo\; \qlimi[s_1,\dots,s_t]\,\SS_{p,s_1} \otimes \cdots \otimes \SS_{p,s_t} \otimes X \qin \ProSp.
        \end{equation*}
        Using the cofinality of the diagonal $\NN\to\NN^t$, we get
        \begin{equation*}
            X \;\isotoo\; \qlimi[s]\,\SS_{p,s}^{\otimes t}\otimes X \qin \ProSp.
        \end{equation*}
        Therefore
        \begin{equation*}
            \Map_{\Sp}(X,Y) \;\simeq\; \Map_{\ProSp}(X,Y) \;\simeq\; \colim_s\Map_{\Sp}(\SS_{p,s}^{\otimes t}\otimes X,Y).
        \end{equation*}
        For $s\ge s_0$, regard $X,Y$ as $\SS_{p,s}$-modules by restriction of scalars. Their mapping anima is computed by the bar resolution:
        \begin{equation*}
            \Map_{\Mod_{\SS_{p,s}}}(X,Y) \;\simeq\; \Tot_{[t]\in\Delta}\Map_{\Sp}(\SS_{p,s}^{\otimes t}\otimes X,Y).
        \end{equation*}
        Choose $d \ge 0$ such that $Y$ is $d$-truncated. Since $\SS_{p,s}$ and $X$ are connective, all the mapping animae in this totalization are $d$-truncated, uniformly in $s,t$.
        Their totalization is therefore computed at stage $d{+}1$ and commutes with filtered colimits~(\cite[Proposition~4.3.5 and proof of Corollary~4.3.7]{Lurie-2011-DAG-VIII}; see also the proof of the sublemma following~\cite[Lemma~6.21]{Mathew-2016-Galois}).Therefore
        \begin{equation*}
            \begin{split}
                \colim_{s\ge s_0}\Map_{\Mod_{\SS_{p,s}}}(X,Y)
                & \;\simeq\; \colim_{s\ge s_0}\Tot_{d{+}1}\Map_{\Sp}(\SS_{p,s}^{\otimes\bullet}\otimes X,Y) \\
                & \;\simeq\; \Tot_{d{+}1}\colim_{s\ge s_0}\Map_{\Sp}(\SS_{p,s}^{\otimes\bullet}\otimes X,Y) \\
                & \;\simeq\; \Tot_{d{+}1}\Map_{\Sp}(X,Y) \;\simeq\; \Map_{\Sp}(X,Y).
            \end{split}
        \end{equation*}
    \end{proof}

    \begin{proposition}
        Let $M$ be a $p$-local connective $\pi$-finite spectrum. Then $M$ is a module over $\SS_{p,s}$ for some finite $s$.
    \end{proposition}
    \begin{proof}
        We prove this by induction on the exponent of nilpotence of $M$ with respect to $\Fp$, that is, the minimal length of a resolution of $M$ by $\Fp$-modules.

        If $M$ is an $\Fp$-module then it is an $\Fp = \SS_{p,0}$-module.
        Otherwise, $M$ sits in an exact sequence
        \begin{equation*}
            M' \;\too\; M \;\too\; M''
        \end{equation*}
        where $M',M''$ have exponent of nilpotence smaller than that of $M$.
        Therefore, by induction, there exists $s_0 \ge 0$ such that $M', M''$ are $\SS_{p,s_0}$-modules.
        By~\cref{lem:maps-of-pi-finite-are-eventually-module-maps}, the boundary map $M''\to\Sigma M'$ lifts to a map of $\SS_{p,s}$-modules for some $s\ge s_0$. Its fiber has underlying spectrum $M$, so $M$ is an $\SS_{p,s}$-module.
    \end{proof}

    \begin{corollary}
    \label{cor:pifin-spectrum-over-pifin-ring}
        Let $M \in \Sp\pifin[{[0,\vecn]}]$. Then $M$ admits a module structure over a $[0,\vecn]$-finite ring $R \in \CAlg(\cnSp)$. For every $p$:
        \begin{enumerate}
            \item if $M_{(p)} = 0$ then $R_{(p)} = 0$,
            \item if $M_{(p)} \neq 0$ then $\pi_0 R_{(p)}$ is local with residue field $\Fp$.
        \end{enumerate}
    \end{corollary}
    \begin{proof}
        First, $M \simeq \bigoplus_p M_{(p)}$ and only finitely many summands are nonzero. Each nonzero $M_{(p)}$ is an $\SS_{p,s_p}$-module for some $s_p \ge 0$. Since $M_{(p)}$ is connective and $\chrHeight_p$-truncated, its connective endomorphism ring is $\chrHeight_p$-truncated, so the action factors through $\tau_{\le \chrHeight_p} \SS_{p,s_p}$. 
        By~\cite[Lemma~6.21]{BCSY-Fourier}, $\pi_0\SS_{p,s_p}$ is local with residue field $\Fp$. The finite product
        \begin{equation*}
            R \;\coloneq\; \bigsqcap_{p:\,M_{(p)}\ne0}\tau_{\le \chrHeight_p}\SS_{p,s_p}
        \end{equation*}
        is therefore an $\vecn$-truncated connective $\pi$-finite ring acting on $M$ and satisfying the required properties.
    \end{proof}

    We now apply these results to the Galois closure.
    \begin{proof}[Proof of~\cref{prop:continuous-mu-of-Galois-closure}]
        Let $M \in \Sp\pifin[{[0,\vecn]}]$. Let $R$ be a ring as in~\cref{cor:pifin-spectrum-over-pifin-ring} such that $M$ is a module over it.
        By~\cref{prop:orientation-ring-is-Galois}, $\ounit_{\cC}[\omega_R^{(\vecn)}]$ is $\B R\units$-Galois, and $\B R\units$ is $(\vecn{+}1)$-finite. 
        It is therefore represented by a character $\chi_R \colon \pimax \cC \to \B R\units$. Without loss of generality, $\chi_R$ sends $x$ to the base-point of $\B R\units$.

        Write $\pimax \cC = \qlimi A_i$. Since $\B R\units$ is $(\vecn{+}1)$-finite, $\chi_R$ factors through some $A_{i_0}$. Restrict to the cofinal category of indices equipped with a map $i \to i_0$, and let $f_i \colon A_i \to \B R\units$ be the resulting compatible factorizations of $\chi_R$ through $p_i \colon \pimax \cC \to A_i$.

        Let $S_i$ be the Galois extension represented by $p_i$. Then $\ounit_{\cC}\sep$ is represented by the compatible system $(S_i\in\Gal_{A_i}(\cC))$. The point $x$ gives compatible points $x_i\in A_i$, and
        \begin{equation*}
            \mucts((\ounit_{\cC}\sep)_x) \;\simeq\; \colim_i\mu_{\SS}((S_i)_{x_i}).
        \end{equation*}
        The factorization $\chi_R=f_i p_i$ gives $(f_i)_*S_i\simeq\ounit_{\cC}[\omega_R^{(\vecn)}]$, whose mate is
        \begin{equation*}
            f_i^*\ounit_{\cC}[\omega_R^{(\vecn)}] \;\too\; S_i \qin \CAlg(\cC)^{A_i}.
        \end{equation*}
        Evaluating at $x_i$ therefore gives compatible maps
        \begin{equation*}
            \ounit_{\cC}[\omega_R^{(\vecn)}] \;\too\; (S_i)_{x_i} \qin \CAlg(\cC).
        \end{equation*}
        By the universal property of the cyclotomic extension, these equip $\Mod_{(S_i)_{x_i}}(\cC)$ with compatible $(R,\vecn)$-orientations.

        Using the compactness of $M$~(\cref{prop:pitor-is-Ind-pifin}) and applying Kummer theory~(\cref{cor:kummer-pi-torsion}) to $\Sigma M$, we get
        \begin{equation*}
            \begin{split}
                \Map_{\Sp}(M,\mucts((\ounit_{\cC}\sep)_x))
                & \;\simeq\; \colim_i\Map_{\Sp}(M,\mu_{\SS}((S_i)_{x_i})) \\
                & \;\simeq\; \colim_i\Map_{\Sp}(\Sigma M,\mu_{\SS}(\Mod_{(S_i)_{x_i}}(\cC))) \\
                & \;\simeq\; \colim_i\Map(\pimax((S_i)_{x_i}),\ndual[\vecn{+}1]{\Sigma M}) \\
                & \;\simeq\; \Map(\pimaxcts((\ounit_{\cC}\sep)_x),\ndual[\vecn]{M}) \;\simeq\; \ndual[\vecn]{M}.
            \end{split}
        \end{equation*}
        The last isomorphism follows from~\cref{prop:galois-closure-is-closed}. Taking $\pi_0$, we conclude by~\cref{lem:universal-property-In}.
    \end{proof}

% ==============================================================================
\subsection{The cyclotomic local system}
\label{subsec:cyclotomic-map}
% ==============================================================================        
    Let $\cC \in \PrVOn$ and consider the Galois closure $\ounit_{\cC}\sep$ of $\ounit_{\cC}$ in $\cC$. If $\pimax\cC$ is a $\pi$-finite anima, then $\ounit_{\cC}\sep$ is an honest Galois extension and we obtain a local system of $\pi$-torsion spectra
    \begin{equation*}
        \mu_{\SS}(\ounit_{\cC}\sep) \colon \pimax\cC \;\xtoo{\ounit_{\cC}\sep}\; \CAlg(\cC) \;\xtoo{\mu_{\SS}}\; \Sp\pitor[{[0,\vecn]}].
    \end{equation*}
    Its fibers are isomorphic to $\In[\vecn]$, while its global sections are $\mu_{\SS}(\ounit_{\cC})$. We now extend this construction to pro-Galois extensions. Its categorification will produce the cyclotomic homomorphism controlling the final step of the Galois closure.

    \begin{definition}
        Let $A$ be a pro-$\pi$-finite anima. The adjunction of presentable categories
        \begin{equation*}
            \ounit_{\cC}[-] \colon \Sp\pitor[{[0,\vecn]}] \;\longadj\; \CAlg(\cC) \;\cocolon\; \mu_{\SS}(-)
        \end{equation*}
        extends to an adjunction
        \begin{equation*}
            \ounit_{\cC}[-] \colon (\Sp\pitor[{[0,\vecn]}])^A_{\cts} \;\longadj\; \CAlg(\cC)_{\cts}^A \;\cocolon\; \mu_{\SS}(-).
        \end{equation*}
    
        For $A = \pimax\cC$, the \emph{cyclotomic local system} of $\ounit_{\cC}\sep$ is
        \begin{equation*}
            \mu_{\SS}(\ounit_{\cC}\sep) \;\in\; (\Sp\pitor[{[0,\vecn]}])_{\cts}^{\pim[\scriptscriptstyle{\vecn{+}1}] \cC}.
        \end{equation*}
    \end{definition}

    \begin{remark}
        Write $A = \qlimi A_i$ and let $p_{ij} \colon A_i \to A_j$ be a transition map. If $(R_i \in \CAlg(\cC)^{A_i})$ represents $R \in \CAlg(\cC)_{\cts}^A$, then $(p_{ij})_* R_i \simeq R_j$. Since $\mu_{\SS}$ is a right adjoint, it preserves right Kan extensions. Hence
        \begin{equation*}
            (p_{ij})_*\mu_{\SS}(R_i) \;\simeq\; \mu_{\SS}((p_{ij})_*R_i) \;\simeq\; \mu_{\SS}(R_j).
        \end{equation*}
        This is the compatibility of the local system $\mu_{\SS}(R) = (\mu_{\SS}(R_i))$.
    \end{remark}

    \begin{proposition}
    \label{prop:fibers-of-cyclotomic-local-system}
        For every $x \in \lim\pimax\cC$, the fiber of the cyclotomic local system at $x$ is
        \begin{equation*}
            x^* \mu_{\SS}(\ounit_{\cC}\sep) \;\simeq\; \mucts((\ounit_{\cC}\sep)_x) \;\simeq\; \In[\vecn].
        \end{equation*}
        Its global sections are
        \begin{equation*}
            (\pimax\cC)_*\mu_{\SS}(\ounit_{\cC}\sep) \;\simeq\; \mu_{\SS}(\ounit_{\cC}).
        \end{equation*}
    \end{proposition}
    \begin{proof}
        The fiber identification follows from the definition of $\mucts$ and~\cref{prop:continuous-mu-of-Galois-closure}.
        Write $\pimax\cC = \qlimi A_i$ and represent $\ounit_{\cC}\sep$ by $A_i$-Galois extensions $R_i$.
        Then for all $i$
        \begin{equation*}
            (\pimax \cC)_* \mu_{\SS}(\ounit_{\cC}\sep) \;\simeq\; (A_i)_* \mu_{\SS}(R_i).
        \end{equation*}
        Since $\mu_{\SS}$ preserves limits and $(A_i)_*R_i \simeq \ounit_{\cC}$,
        \begin{equation*}
            (\pimax\cC)_*\mu_{\SS}(\ounit_{\cC}\sep) \;\simeq\; (A_i)_*\mu_{\SS}(R_i) \;\simeq\; \mu_{\SS}((A_i)_*R_i) \;\simeq\; \mu_{\SS}(\ounit_{\cC}).
        \end{equation*}
    \end{proof}
    
    By~\cref{prop:VO-and-categorification}, $\ModC$ is virtually $(\vecn{+}1)$-orientable. Let $\cC\sep$ be the full Galois closure of its unit $\cC$ and put $A \coloneq \pim[\vecn{+}2] \ModC$. 
    Applying the preceding construction to $\ModC$ gives the \emph{categorified cyclotomic local system}
    \begin{equation*}
        \mu_{\SS}(\cC\sep) \;\in\; (\Sp\pitor[{[0,\vecn{+}1]}])_{\cts}^A.
    \end{equation*}
    Its fibers and continuous global sections are
    \begin{equation*}
        \mucts((\cC\sep)_x) \;\simeq\; \In[\vecn{+}1], \qquad A_*\mu_{\SS}(\cC\sep) \;\simeq\; \mu_{\SS}(\cC).
    \end{equation*}

    \begin{definition}
        Choose a point $a \in \lim A$.
        Evaluating the mate of the identification of continuous global sections
        \begin{equation*}
            A^* \mu_{\SS}(\cC) \;\too\; \mu_{\SS}(\cC\sep)
        \end{equation*}
        at $a$ gives the \emph{cyclotomic homomorphism}
        \begin{equation*}
            \varphi_{\cC,a} \colon \mu_{\SS}(\cC) \;\too\; \mucts((\cC\sep)_a) \;\simeq\; \In[\vecn{+}1].
        \end{equation*}
        When $A$ is connected, we write $\varphi_{\cC}$ for the cyclotomic homomorphism at a chosen basepoint.
    \end{definition}

    Suppose that $\cC = \ModC[\cD]$ for some $\cD \in \PrVOn[\vecn{-}1]$.
    By~\cref{cor:categorification-and-closure}, the Galois closures of $\ounit_{\cC} = \cD$ through degree $\vecn$ are obtained by categorifying those of $\ounit_{\cD}$. After Galois-closing $\ounit_{\cD}$, only the top homotopy group of the Galois anima remains.

    We now consider the case $\vecn = \chrHeight\delta_P$ with $\chrHeight \ge 1$ and $\pimax \cC \simeq \B^{\chrHeight{+}1}\pi$ for a profinite abelian $P$-group $\pi$.
    This includes the integral case $P=\PP$ and the $p$-typical case $P=\{p\}$. 

    In this case, we identify $\widehat\pi$ with the fiber of the $P$-localized cyclotomic homomorphism. Kummer theory then identifies the Galois closure with the Thom construction applied to the resulting map $\widehat\pi\to\mu_{\SS}(\cC)$.

    \begin{remark}
    \label{rmrk:extended-Pontryagin-duality}
        As in~\cref{subsecsec:cts-kummer}, higher Pontryagin duality gives an isomorphism
        \begin{equation*}
            \ndual[\vecn]{(-)} \colon \Sp\pitor[{[0,\vecn]}] \;\simeq\; \Ind \Sp\pifin[{[0,\vecn]}] \;\isotoo\; (\Pro\Sp\pifin[{[0,\vecn]}])\op.
        \end{equation*}
    \end{remark}

    \begin{definition}
        Let $X \in \Sp\pitor$ and $P \subseteq \PP$. Define the $P$-localization of $X$ as
        \begin{equation*}
            X_{(P)} \;\coloneq\; \bigoplus_{p \in P} X_{(p)}.
        \end{equation*}
    \end{definition}

    \begin{theorem}
    \label{thm:fiber-of-cyclotomic-homomorphism}
        Let $P \subseteq \PP$ and $\chrHeight \ge 1$, and put $\vecn = \chrHeight\delta_P$. Let $\cC \in \PrVOn$ with $\pimax\cC \simeq \B^{\chrHeight{+}1}\pi$, where $\pi$ is a profinite abelian $P$-group.
        Let $\widehat\pi \in \Ind\Ab^{\mrm{fin}} \subseteq \Sp\pitor$ be the Pontryagin dual of $\pi$. Then
        \begin{equation*}
            \widehat\pi \;\simeq\; \fib\big(\,\mu_{\SS}(\cC)_{(P)} \xtoo{\varphi_{\cC, (P)}} (\In[\vecn{+}1])_{(P)}\,\big) \qin \cnSp.
        \end{equation*}
    \end{theorem}
    \begin{proof}
        Let $a$ be a basepoint of $A$.
        Write $\pim[\vecn{+}2](\ModC)=\qlimi A_i$, and let $a_i$ be the image of $a$ in $A_i$. Let $\cD_i\in\CAlgC$ be the fiber at $a_i$ of the $A_i$-Galois extension representing $\cC\sep$. Thus $(\cC\sep)_a=\qcolimi \cD_i$.
        
        Let $F$ be the fiber of $\varphi_{\cC,(P)}$ in $\cnSp$. Both terms are bounded $P$-local $\pi$-torsion spectra, so the same holds for $F$. 
        Since $\pimax \cC = \B^{\chrHeight{+}1}\pi$, $\cC$ is $(1 + (\chrHeight-1)\delta_P)$-connected and in particular $1$-connected. By~\cref{prop:connectedness=>orientability} it is $(\tau_{\le 0}\SS, \vecn)$-orientable.
        Fix such an orientation. It induces compatible orientations on $\cD_i$.

        Let $M$ be a finite abelian $P$-group. The spectra $M, \Sigma M$ are compact in $\Sp\pitor[{[0,\vecn{+}1]}]$, so for $k = 0,1$
        \begin{equation*}
            \Map_{\cnSp}(\Sigma^k M,\mucts((\cC\sep)_a)) \;\simeq\; \Map_{\cnSp}(\Sigma^k M,\colim_i\mu_{\SS}(\cD_i)) \;\simeq\; \colim_i\Map_{\cnSp}(\Sigma^k M,\mu_{\SS}(\cD_i)).
        \end{equation*}
        By Kummer theory~(\cref{cor:kummer-pi-torsion}),
        \begin{equation*}
            \begin{split}
                \Map_{\cnSp}(\Sigma^k M,\mucts((\cC\sep)_a)) 
                & \;\simeq\; \colim_i\Map_{\ProAn}(\pimax(\cD_i),\B^{\chrHeight{+}1-k}\widehat M) \\
                & \;\simeq\; \Map_{\ProAn}(\pimaxcts((\cC\sep)_a),\B^{\chrHeight{+}1-k}\widehat M)
                \;\simeq\; \B^{\chrHeight{+}1-k}\widehat M,
            \end{split}
        \end{equation*}
        where the last isomorphism uses the contractibility of $\pimaxcts((\cC\sep)_a)$ by~\cref{prop:galois-closure-is-closed}.

        Similarly,
        \begin{equation*}
            \Map_{\cnSp}(\Sigma^k M,\mu_{\SS}(\cC)) \;\simeq\; \Map_{\ProAn}(\pimax(\cC),\B^{\chrHeight{+}1-k}\widehat M),
        \end{equation*}
        and, by~\cref{cor:fiber-sequence-pro-galois} and the naturality of Kummer theory, the cyclotomic homomorphism corresponds to evaluation at $a$
        \begin{equation*}
            \Map_{\ProAn}(\pimax\cC,\B^{\chrHeight{+}1-k}\widehat{M}) \;\too\; \B^{\chrHeight{+}1-k}\widehat{M}.
        \end{equation*}
        Taking fibers gives
        \begin{equation*}
            \Map_{\cnSp}(\Sigma^k M,F) \;\simeq\; \Map_{\ProAn_*}(\B^{\chrHeight{+}1}\pi,\B^{\chrHeight{+}1-k}\widehat{M}).
        \end{equation*}

        For $k=1$, the right-hand side is contractible, since the source is $\chrHeight$-connected and the target is $\chrHeight$-truncated. Thus $\Map_{\cnSp}(M,\Omega F)$ is contractible for every finite abelian $P$-group $M$. As $F$ is $P$-local, the same holds for every finite abelian $M$. Using the Postnikov filtration we see that $\Map_{\cnSp}(X, \Omega F)$ is contractible for any $\pi$-finite $X$. Therefore, $\Omega F \simeq 0$ and $F$ is $0$-truncated.

        For $k=0$, using~\cref{rmrk:extended-Pontryagin-duality}, we obtain natural isomorphisms of $0$-truncated animae
        \begin{equation*}
            \begin{split}
                \Map_{\Ab}(M,F) 
                & \;=\; \Map_{\cnSp}(M,F) \\
                & \;\simeq\; \Map_{\ProAn_*}(\B^{\chrHeight{+}1}\pi,\B^{\chrHeight{+}1}\widehat{M}) \\
                & \;\simeq\; \Map_{\Pro\Ab}(\pi, \widehat{M}) \\
                & \;\simeq\; \Map_{\Ab}(M,\widehat\pi).
            \end{split}
        \end{equation*}
        Since $F, \widehat{\pi} \in \Ab^{\mrm{tor}} = \Ind\Ab^{\mrm{fin}}$, the Yoneda lemma gives $F \simeq \widehat\pi$.
    \end{proof}

    \begin{corollary}
    \label{cor:Galois-closure-as-Thom}
        Let $\cC$ be as in~\cref{thm:fiber-of-cyclotomic-homomorphism}. Then
        \begin{equation*}
            \ounit_{\cC}\sep \;\simeq\; \Th(\widehat{\pi} \too \mu_{\SS}(\cC)).
        \end{equation*}
    \end{corollary}
    \begin{proof}
        Use the orientation chosen in the proof of~\cref{thm:fiber-of-cyclotomic-homomorphism}. For every finite quotient $\pi\to\pi_i$, the Kummer isomorphism in that proof identifies the composite $\widehat{\pi_i}\to\widehat\pi\to\mu_{\SS}(\cC)$ with the projection
        \begin{equation*}
            \pimax\cC \;\simeq\; \B^{\chrHeight{+}1}\pi \;\too\; \B^{\chrHeight{+}1}\pi_i.
        \end{equation*}
        The corresponding Thom extensions therefore form the pro-Galois extension classified by the identity of $\pimax\cC = \B^{\chrHeight{+}1} \pi$, which is $\ounit_{\cC}\sep$.
    \end{proof}        
    
% ==============================================================================
% ==============================================================================
\section{Orientable Stefanich rings}
\label{sec:rational-gestalten}
% ==============================================================================
% ==============================================================================
In the preceding section, we related Galois-closedness to the $\pi$-torsion units of a category and its categorifications. 
In this section we consider all these categorical levels together, using the recently developed theory of Stefanich rings.
A virtually-orientable Stefanich ring $\cR$ has a (not necessarily truncated) pro-$\pi$-finite anima $\Pi_{< \infty} \cR$, whose truncations are the Galois animae of its levels $\cR_n$.

The spectra of $\pi$-torsion units assemble into a (non-connective) spectrum $\mu_{\SS}(\cR)$. For a virtually $\vecn$-orientable $1$-connected Stefanich ring, the criterion of~\cref{prop:Galois-closure-iff-In} then takes the more satisfying form
\begin{equation*}
    \cR \text{ is Galois-closed} \;\iff\; \mu_{\SS}(\cR) \;\simeq\; \Sigma^{\vecn}I_{\QQ/\ZZ},
\end{equation*}
with no need to pass separately to a categorification.

We first recall the definition of Stefanich rings, then construct these two invariants and deduce the criterion.

Based on recent works on higher presentability~\cite{stefanich-2020-presentable,Aoki-2025-higher-presentable}, Scholze and Stefanich have presented the theory of \emph{Stefanich rings} (see~\cite{Scholze-2026-Gestalten}), which are a presentable, coconnective analogue of categorical spectra. 
Formally,~\cite{Campion-2022-presentable},~\cite[Proposition~2.3]{Aoki-2025-higher-presentable} prove that $\Pr \in \CAlg(\Pr)$, where  $\Pr = \PrL_{\kappa}$ for a regular uncountable cardinal $\kappa$.
The category $\nPr$ of $n$-presentable categories is defined inductively by
\begin{equation*}
    \nPr[0] \;\coloneq\; \An, \qquad \nPr[(n{+}1)] \;\coloneq\; \Mod_{\nPr}(\Pr).
\end{equation*}
Thus for example, $\nPr[1] = \Pr$.

There is an adjunction
\begin{equation*}
    \Mod_{(-)}(\nPr) \colon \CAlg(\nPr) \;\longadj\; \CAlg(\nPr[(n{+}1)]) \;\cocolon\; \Omega,
\end{equation*}
where for $\cC \in \CAlg(\nPr[(n{+}1)])$, its loop object is $\Omega\cC\coloneq\End_{\cC}(\ounit_{\cC})\in\CAlg(\nPr)$, using the natural enrichment of $\cC\in\CAlg(\nPr[(n{+}1)])$ in $\nPr$.

The category of Stefanich rings is the colimit along the modules functors
\begin{equation*}
    \StRing \;\coloneq\; \colim\big(\CAlg(\nPr[0]) \;\too\; \CAlg(\nPr[1]) \;\too\; \CAlg(\nPr[2]) \;\too\; \cdots\big) \qin \CAlg(\Pr),
\end{equation*}
or equivalently, the limit along $\Omega$
\begin{equation*}
    \StRing \;\simeq\; \lim\big(\CAlg(\nPr[0]) \;\getss\; \CAlg(\nPr[1]) \;\getss\; \CAlg(\nPr[2]) \;\getss\; \cdots\big) \qin \Cat.
\end{equation*}

A Stefanich ring therefore consists of a sequence $\cR = (\cR_0, \cR_1, \cR_2, \dots)$ where $\cR_n \in \CAlg(\nPr)$, along with identifications $\cR_n \simeq \Omega \cR_{n{+}1}$.

\begin{definition}
    We say that a Stefanich ring $\cR$ is virtually $\vecn$-orientable if $\cR_1 \in \PrVOn$.
\end{definition}

In this case all levels are virtually orientable:
\begin{lemma}
    Let $\cR$ be a virtually $\vecn$-orientable Stefanich ring. Then $\cR_k \in \PrVOn[\vecn{+}k{-}1]$ for all $k \ge 1$.
\end{lemma}
\begin{proof}
    This follows by induction from~\cref{lem:2PrVOn=>PrVOn+1}.
\end{proof}

Therefore, a virtually $\vecn$-orientable Stefanich ring $\cR$ comes equipped with a family of truncated pro-animae
\begin{equation*}
    (\pim[\vecn{+}1] \cR_1, \pim[\vecn{+}2] \cR_2, \dots).
\end{equation*}
\begin{corollary}
\label{cor:truncation-Galois-anima-Stefanich}
    For all $1 \le k \le \ell$
    \begin{equation*}
        \pim[\vecn{+}k] \cR_k \;\simeq\; \tau_{\le \vecn{+}k} \pim[\vecn{+}\ell] \cR_{\ell}.
    \end{equation*}
\end{corollary}
\begin{proof}
    This follows by induction from~\cref{prop:galois-anima-of-categorification}.
\end{proof}

Taking the limit gives the Galois anima of the Stefanich ring.
\begin{definition}
    Let $\cR$ be a virtually $\vecn$-orientable Stefanich ring. Define
    \begin{equation*}
        \Pi_{< \infty} \cR \;\coloneq \; \lim_k \pim[\vecn{+}k] \cR_k \qin \Pro\Anpi.
    \end{equation*}
\end{definition}

\begin{definition}
    Let $\cC \in \PrVOn$. The $1$-affine Stefanich ring corresponding to $\cC$ is
    \begin{equation*}
        \operatorname{St}(\cC) \;=\; (\ounit_{\cC}, \cC, \ModC, 2\ModC, \dots).
    \end{equation*}
    We therefore define $\Pi_{< \infty}\cC \coloneq \Pi_{< \infty}\operatorname{St}(\cC)$.
\end{definition}

Working with Stefanich rings takes into account all categorical levels and therefore gives a cleaner form of~\cref{prop:Galois-closure-iff-In}.
\begin{definition}
    We say that a virtually $\vecn$-orientable Stefanich ring $\cR$ is $\vecm$-connected if $\Pi_{< \infty} \cR$ is $\vecm$-connected.
    We say that $\cR$ is Galois-closed if $\Pi_{< \infty} \cR$ is contractible.
\end{definition}

\begin{definition}
    Let $\cR$ be a Stefanich ring. Define
    \begin{equation*}
        \mu_{\SS}(\cR) \;\coloneq\; \colim_{k}\Sigma^{-k}\mu_{\SS}(\cR_k) \qin \Sp.
    \end{equation*}
    Equivalently, it is the $\Omega$-spectrum $(\mu_{\SS}(\cR_0), \mu_{\SS}(\cR_1), \dots)$.
\end{definition}

\begin{remark}
    The spectrum $\mu_{\SS}(\cR)$ is a non-connective analogue of $\pi$-torsion units. It is obtained by taking $\pi$-torsion at each level of $\GL_1(\cR)\simeq\colim_k\Sigma^{-k}\cR_k\units$, which plays an important role in~\cite{Scholze-2026-Gestalten}.
\end{remark}

Following the notation of~\cref{subsec:pi-finite-and-pi-torsion}:
\begin{definition}
    Define $\Sigma^{\vecn} I_{\QQ/\ZZ} \coloneq \bigoplus_p \Sigma^{\chrHeight_p} I_{\QQ_p / \ZZ_p}$ to be the $\vecn$-shifted Brown--Comenetz dual of the sphere. In particular $\Sigma^0 I_{\QQ/\ZZ} \simeq I_{\QQ/\ZZ}$.
\end{definition}

\begin{proposition}
    Let $\cR$ be a virtually $\vecn$-orientable $1$-connected Stefanich ring. Then $\cR$ is Galois-closed if and only if
    \begin{equation*}
        \mu_{\SS}(\cR) \;\simeq\; \Sigma^{\vecn} I_{\QQ/\ZZ}.
    \end{equation*}
\end{proposition}
\begin{proof}
    Assume first that $\cR$ is Galois-closed. By definition and~\cref{cor:truncation-Galois-anima-Stefanich},
    \begin{equation*}
        \pim[\vecn{+}k] \cR_k \;\simeq\; \tau_{\le \vecn{+}k} \Pi_{< \infty} \cR \;\simeq\; \pt,
    \end{equation*}
    so each $\cR_k$ with $k \ge 1$ is Galois-closed.
    Applying~\cref{prop:Galois-closure-iff-In}\labelcref{item:Galois-closed=>In} to $\cR_{k{+}1}$ gives
    \begin{equation*}
        \mu_{\SS}(\cR_k) \;\simeq\; \mu_{\SS}(\Omega \cR_{k{+}1}) \;\simeq\; \In[\vecn{+}k].
    \end{equation*}
    It follows that
    \begin{equation*}
        \mu_{\SS}(\cR) \;\simeq\; \colim_k\Sigma^{-k}\In[\vecn{+}k] \;\simeq\; \Sigma^{\vecn}I_{\QQ/\ZZ}.
    \end{equation*}
    Conversely, assume $\mu_{\SS}(\cR)\simeq\Sigma^{\vecn}I_{\QQ/\ZZ}$. Then
    \begin{equation*}
        \mu_{\SS}(\cR_k) \;\simeq\; \tau_{\ge 0}\Sigma^k \mu_{\SS}(\cR) \;\simeq\; \In[\vecn{+}k].
    \end{equation*}
    Each $\cR_k$ with $k \ge 1$ is $1$-connected by~\cref{cor:truncation-Galois-anima-Stefanich}. Thus~\cref{prop:Galois-closure-iff-In}\labelcref{item:In=>Galois-closed} shows that $\cR_{k{-}1}$ is Galois-closed for all $k$, and therefore so is $\cR$.
\end{proof}

\begin{remark}
    The appearance of the Brown--Comenetz dual here parallels the description in~\cite[Corollary~10.12]{Scholze-2026-Gestalten} of the internal spectrum object $\GL_1$ in Gestalten over $\D(\CC)$ as an internal Brown--Comenetz dual. 
    
    Here the statement is about the $\pi$-torsion of the global sections.
    For the Galois closure of the Gestalt corresponding to $\D(\CC)$, this gives the ordinary Brown--Comenetz dual of the sphere.
\end{remark}

% ==============================================================================
% ==============================================================================
\section{\texorpdfstring{$\Kn$}{K(n)}-local Galois theory}
\label{sec:chromatic}
% ==============================================================================
% ==============================================================================

Throughout this section, fix a prime $p$ and a height $\chrHeight\ge1$. Height $0$ will be considered in~\cref{subsec:categorified-chromatic}. 
The category $\SpKn$ of $\Kn$-local spectra is symmetric monoidal with unit the $\Kn$-local sphere $\SSKn$. 
It was shown to be $\infty$-semiadditive in~\cite{Hopkins-Lurie-2013-ambi} (see also~\cite{Ben-Moshe-2025-ambi}) and virtually $\chrHeight\delta_p$-orientable in~\cite{BCSY-Fourier}.
In this section we show that its $(\chrHeight\delta_p{+}1)$-finite Galois anima is still the classifying pro-anima of the extended Morava stabilizer group:
\begin{equation*}
    \pim[\chrHeight\delta_p{+}1]\SpKn \;\simeq\; \B\extMorStb.
\end{equation*}
We first prove in~\cref{subsec:Galois-Lubin-Tate} that the Lubin--Tate ring $\En = \En(\Fpbar)$ is Galois-closed. This does not by itself identify $\En$ as the Galois closure of $\SSKn$: the former concerns its underlying algebra, whereas the latter concerns the ind-algebra representing the pro-Galois extension.

To compute the Galois anima of $\SpKn$, we use Mor's categorical hyperdescent theorem~\cite{Mor-2023-Picard}. 
It provides a hypersheaf of symmetric monoidal categories $\ModcEn$ on the pro\'etale site of the extended Morava stabilizer group, with global sections $\SpKn$ and value $\Shv(T; \ModEn)$ on each free profinite $\extMorStb$-set $\extMorStb \times T$.

We prove in~\cref{prop:Galois-En-over-profinite-sets} that the Galois anima of $\Shv(T;\ModEn)$ is $T$. By Galois corepresentability, Mor's hypersheaf of categories gives a hypersheaf of $A$-Galois extensions $\Gal_A(\ModcEn)$, which this calculation identifies with the constant hypersheaf with value $A$. Taking global sections then gives the claimed Galois anima of $\SpKn$, as we show in~\cref{subsec:chromatic-hyperdescent}.

% ==============================================================================
\subsection{Galois theory of the Lubin--Tate ring}
\label{subsec:Galois-Lubin-Tate}
% ==============================================================================
    Let $\En = \En(\Fpbar)$ be a Lubin--Tate ring, also called Morava $E$-theory, associated to a fixed formal group of height $\chrHeight$ over $\Fpbar$.
    
    \begin{notation}
        For a commutative algebra $R \in \SpKn$, write $\widehat{D}(R) \coloneq \Mod_R(\SpKn)$.
    \end{notation}
    
    The works of Devinatz--Hopkins, Rognes, Baker--Richter, and Mathew identify $\En$ as the $1$-finite Galois closure of $\SSKn$ with Galois group the extended Morava stabilizer group $\extMorStb$. In the notation of this paper:
    \begin{theorem}[{\cite{Devinatz-Hopkins-2004-Morava-stabilizer,Rognes-2008-Galois,Baker-Richter-2008-Galois-En,Mathew-2016-Galois}}]
    \label{thm:En-is-1-connected}
        $\SSKn\msep[1] = \En$ and $\pim[1] \SpKn \simeq \B\extMorStb$. Moreover, the category $\ModEn$ is $1$-connected.
    \end{theorem}
    Here we write $\En$ both for the ind-algebra representing the pro-Galois extension and for its underlying algebra obtained by colimit.
    The $1$-connectedness of $\ModEn$ is an additional assertion: the underlying algebra of a pro-Galois $1$-closure is not automatically $1$-connected.

    A theorem of Barthel--Carmeli--Schlank--Yanovski extends this result by showing that $\ModEn$ is $\chrHeight\delta_p$-connected and $(\SS, \chrHeight\delta_p)$-orientable.
    Their proof extends to show that $\ModEn$ is $(\chrHeight{+}1)\delta_p$-connected, showing $\En$ is Galois-closed.
    
    \begin{theorem}[{cf.~\cite[Theorem~7.8]{BCSY-Fourier}}]
    \label{thm:En-is-Galois-closed}
        The algebra $\En$ is Galois-closed in $\SpKn$, i.e.\ $\ModEn$ is $(\chrHeight\delta_p{+}1)$-connected.
    \end{theorem}
    \begin{proof}
        By~\cref{thm:En-is-1-connected}, $\ModEn$ is $1$-connected. Therefore, by~\cref{cor:1-connected-and-mup}, it is enough to verify that
        \begin{equation*}
            \mu_p(\ModEn) \;=\; \hom(\Cp,\ModEn\units) \;\simeq\; \Sigma^{\chrHeight{+}1}\Cp,
        \end{equation*}
        which is~\cite[Proposition~8.14]{Burklund-Schlank-Yuan-2022-Nullstellensatz}.
    \end{proof}

% ==============================================================================
\subsection{Galois theory of sheaves valued in \texorpdfstring{$\En$}{En}-modules}
\label{sec:Galois-En^T}
% ==============================================================================
    In this subsection, $T = \qlimi T_i$ is a profinite set regarded as a topological space. We will show that
    \begin{equation*}
        \pim[\chrHeight\delta_p{+}1]\Shv(T;\ModEn) \;\simeq\; T \qin \Pro\Anpi[(\chrHeight\delta_p{+}1)].
    \end{equation*}
    More concretely, every Galois extension in the indicated range comes from trivial extensions on a finite clopen partition of $T$.
    We identify the sheaf category with the continuous local systems of~\cref{def:continuous-objects}.
    Using the Galois-closedness of $\En$, the desired calculation then amounts to showing that the assembly map
    \begin{equation*}
        \colim_i A^{T_i} \;\too\; \colim_i \Gal_A(\ModEn^{T_i}) \;\too\; \Gal_A(\Shv(T; \ModEn))
    \end{equation*}
    is an isomorphism for all $A \in \Anpi[(\chrHeight\delta_p{+}1)]$.
    
    In~\cref{subsubsec:one-finite-Galois-En-profinite}, we prove the $1$-truncated case using $\Kn$-homology and the $\En(-)\dashv(-)^{\flat}$ adjunction of~\cite{Burklund-Schlank-Yuan-2022-Nullstellensatz}. 
    
    Kummer theory reduces the higher cases to showing that the assembly map
    \begin{equation*}
        \colim_i \hom(M, \ModEn\units)^{T_i} \;\too\; \hom(M, \Shv(T; \ModEn)\units)
    \end{equation*}
    is an isomorphism for every finite abelian $p$-group $M$.

    The Picard spectrum need not commute with these colimits.
    To prove the torsion comparison, we construct a tower of spectra $P_s$ with countable homotopy groups such that
    \begin{equation*}
        \lim_s \colim_i P_s^{T_i} \;\simeq\; \Shv(T; \ModEn)\units.
    \end{equation*}
    Applying the units functor to the cobar resolution of $\tau_{\ge 0} \En \to \Fpbar$ gives a tower converging to $\En\units \simeq (\tau_{\ge 0} \En)\units$~(\cref{subsubsec:tower-of-units}).
    We construct $P_s$ from this tower and the component group of the Picard spectrum~(\cref{subsubsec:Picard-En-profinite}).

    The finiteness of the homotopy groups of $\hom(M,\ModEn\units)$ allows us to apply a countable-limit criterion proved in~\cref{subsubsec:countable-towers-profinite} and obtain the torsion comparison.
    The higher Galois comparison follows by Kummer theory and induction on the Postnikov tower.

    \begin{notation}
        Let $\cC\in\Pr$. For a profinite set $T=\qlimi \, T_i$ and $X\in\cC$, write
        \begin{equation*}
            X^T_{\cts} \;\coloneq\; \colim_i X^{T_i} \qin\cC.
        \end{equation*}
        We leave the category in which the colimit is computed implicit. In particular, $\ModEn^T_{\cts}$ is computed in $\CAlg(\Pr)$, $(\En)^T_{\cts}$ is computed in $\CAlg(\SpKn)$, while for an ordinary spectrum the same notation denotes the colimit in $\Sp$.
    \end{notation}

    \begin{example}
        For an anima $A$ and a profinite set $T$,
        \begin{equation*}
            A^T_{\cts} \;\simeq\; \Map_{\ProAn}(T, A).
        \end{equation*}
    \end{example}

    \begin{proposition}
    \label{prop:En-profinite-sheaves}
        For every profinite set $T$, there are natural isomorphisms in $\CAlg(\Pr)$
        \begin{equation*}
            \Shv(T;\ModEn) \;\simeq\; \ModEn^T_{\cts} \;\simeq\; \widehat{\D}((\En)^T_{\cts}).
        \end{equation*}
        Under these identifications, a sheaf $X$ corresponds to the module of global sections $\Gamma(T,X)$.
    \end{proposition}
    \begin{proof}
        Write $T=\qlimi \, T_i$. Pullback along the finite quotients gives
        \begin{equation*}
            \Shv(T;\ModEn) \;\simeq\; \colim_i\Shv(T_i;\ModEn) \;\simeq\; \colim_i\ModEn^{T_i}
        \end{equation*}
        by~\cite[Proof of Proposition~3.9, step~(2)]{Mor-2023-Picard}. This is the first isomorphism. The $\Kn$-local module-category functor $\widehat{\D}(-)$ preserves filtered colimits by~\cite[Proposition~2.5]{Mor-2023-Picard}, so
        \begin{equation*}
            \colim_i\ModEn^{T_i} \;\simeq\; \colim_i\widehat{\D}(\En^{T_i}) \;\simeq\; \widehat{\D}(\colim_i\En^{T_i}) \;\simeq\; \widehat{\D}((\En)^T_{\cts}).
        \end{equation*}
        The unit sheaf is sent to the free rank-one $(\En)^T_{\cts}$-module. Mapping out of it identifies the underlying module of the image of $X$ with $\Gamma(T,X)$. All the functors above commute with pullback in $T$.
    \end{proof}
    
    For $A\in\Anpi[(\chrHeight\delta_p{+}1)]$, trivial extensions over the finite quotients of $T$ give the assembly map
    \begin{equation*}
        A^T_{\cts} \;=\; \colim_i A^{T_i} \;\too\; \Gal_A(\ModEn^T_{\cts}).
    \end{equation*}
    In~\cref{prop:Galois-En-over-profinite-sets} we prove that this map is an isomorphism.

    % ==============================================================================
    \subsubsection{1-finite animae}
    \label{subsubsec:one-finite-Galois-En-profinite}
    % ==============================================================================
        We begin with the connected $1$-finite case $A=\BG$, where $G$ is a finite group.
        For this we identify $(\En)^T_{\cts}$ with $\En((\Fpbar)^T_{\cts})$. 
    
        \begin{notation}
            Write $\pi_* \En = \Witt(\Fpbar)[\![u_1,\dots,u_{\chrHeight-1}]\!][u^{\pm 1}]$ with $|u_i| = 0$, $|u| = -2$. Let $\mfrak{m} = (p, u_1,\dots,u_{\chrHeight-1})$ be the maximal ideal in $\pi_0 \En$.
        \end{notation}
    
        Let $\Perf$ be the category of perfect $\Fpbar$-algebras. Results of Goerss--Hopkins--Miller and Lurie produce a Lubin--Tate ring for every perfect $\Fpbar$-algebra, such that its $\pi_0$ is the deformation algebra of our fixed formal group law over $\Fpbar$.
        \begin{theorem}[\cite{Goerss-Hopkins-2004-En,Rezk-1998-Hopkins-Miller,Lurie-2018-Elliptic2}]
        \label{thm:En-functor}
            There exists a functor $\En(-) \colon \Perf \to \CAlg(\ModEn)$. For every $A \in \Perf$
            \begin{equation*}
                \pi_* \En(A) \;\simeq\; \Witt(A)[\![u_1,\dots,u_{\chrHeight-1}]\!][u^{\pm 1}].
            \end{equation*}
        \end{theorem}
        Burklund, Schlank and Yuan identify this functor as the left adjoint of the tilting functor $(-)^{\flat}$ sending $R \in \CAlg(\ModEn)$ to the flat perfection of $\pi_0 R / \mfrak{m}$.
    
        \begin{theorem}[{\cite[Theorem~2.38]{Burklund-Schlank-Yuan-2022-Nullstellensatz}}]
        \label{thm:En-tilt-adjunction}
            The Lubin--Tate functor is left adjoint to the tilting functor
            \begin{equation*}
                \En(-) \colon \Perf \;\longadj\; \CAlg(\ModEn) \;\cocolon\; (-)^{\flat},
            \end{equation*}
            and it identifies $\Perf$ as a colocalization of $\CAlg(\ModEn)$. 
            The functor $\En(-)$ preserves limits of perfect $\Fpbar$-algebras whose limit, taken in $\pcompSp$, is connective.
        \end{theorem}
    
        \begin{corollary}
        \label{lem:En-continuous-powers}
            For every profinite set $T$, there is a natural isomorphism
            \begin{equation*}
                (\En)^T_{\cts} \;\simeq\; \En\big((\Fpbar)^T_{\cts}\big).
            \end{equation*}
            In particular,
            \begin{equation*}
                \pi_*\big((\En)^T_{\cts}\big) \;\simeq\; \Witt\big((\Fpbar)^T_{\cts}\big)[\![u_1,\ldots,u_{\chrHeight-1}]\!][u^{\pm1}], \qquad |u|=-2.
            \end{equation*}
        \end{corollary}
        \begin{proof}
            Write $T=\qlimi \, T_i$. The functor $\En(-)$ is a left adjoint and preserves finite products by~\cref{thm:En-tilt-adjunction}. Consequently,
            \begin{equation*}
                \En\big((\Fpbar)^T_{\cts}\big) \;\simeq\; \colim_i\En\big((\Fpbar)^{T_i}\big) \;\simeq\; \colim_i\En^{T_i} \;\simeq\; (\En)^T_{\cts}.
            \end{equation*}
            The description of the homotopy groups is~\cref{thm:En-functor}.
        \end{proof}
        
        For an $\En$-algebra whose residue algebra is perfect, the tilting functor agrees with $\pi_0(-) / \mfrak{m}$.
        We study reduction modulo $\mfrak{m}$ using $\Kn$-homology, which takes values in graded modules over the graded field $\Kn_*$.

        Let $\Kn=\En/\mfrak{m} \in \ModEn$ be a Morava $K$-theory. The residue-homology functor
        \begin{equation*}
            \Kn_*^{\En}(-)\coloneq\pi_*(\Kn\otimes_{\En}-) \colon \ModEn \;\too\; \Mod_{\pi_*\Kn}(\GrAb)
        \end{equation*}
        is monoidal by the K\"unneth isomorphism of~\cite[Corollary~33]{Baker-Richter-2005-invertible}.
        After sheafification it gives a monoidal functor~\cite[Remark~3.16, Lemma~3.17]{Mor-2023-Picard}
        \begin{equation*}
            \Kn_*^{\En}(-) \colon \Shv(T; \ModEn) \;\too\; \Shv(T; \Mod_{\pi_*\Kn}(\GrAb)).
        \end{equation*}
        In particular, it preserves dualizable objects.
    
        \begin{lemma}[{cf.~\cite[Proof of Lemma~3.15]{Mor-2023-Picard}}]
        \label{lem:homotopy-sections-profinite}
            Let $X$ be a sheaf of spectra on a profinite set $T$. For every $q\in\ZZ$, the natural map
            \begin{equation*}
                \pi_q\Gamma(T,X) \;\too\; \Gamma(T,\pi_qX)
            \end{equation*}
            is an isomorphism.
        \end{lemma}
        \begin{proof}
            The clopen subsets form a basis for the topology of $T$. Every clopen subset is compact, so any open cover of it admits a finite clopen refinement. 
            Such a refinement can be made disjoint by successively removing the preceding members. Thus, on the clopen basis, it is enough to check the sheaf condition for finite disjoint clopen partitions.
            A presheaf $\cF$ on this basis is therefore a sheaf if and only if
            \begin{equation*}
                \Gamma(\emptyset, \cF) \;\simeq\; 0 
                \qand \Gamma(U_1 \sqcup U_2, \cF) \;\simeq\; \Gamma(U_1, \cF) \times \Gamma(U_2, \cF)
            \end{equation*}
            for any two disjoint clopen $U_1,U_2$.
        
            Consider the presheaf $U\mapsto\pi_q\Gamma(U,X)$ on this basis. Since $X$ is a sheaf and $\pi_q$ preserves products, this is also a sheaf. By definition, it agrees with the sheaf $\pi_q X$ on clopen subsets.
            In particular, taking $U=T$ gives
            \begin{equation*}
                \pi_q\Gamma(T,X) \;\simeq\; \Gamma(T,\pi_qX).
            \end{equation*}
        \end{proof}
    
        \begin{lemma}
        \label{lem:even-residue-En-profinite}
            Let $X \in \Shv(T; \ModEn)$ and suppose that $\Kn_*^{\En} X$ is concentrated in even degrees. Then $\Gamma(T, X)$ is even and
            \begin{equation*}
                \pi_0\, \Gamma(T, X) \;\too\; \Gamma(T, \Kn_0^{\En} X)
            \end{equation*}
            is surjective.
            If moreover $\Kn_*^{\En}X$ is free of rank $r$, 
            then
            \begin{equation*}
                \Gamma(T, X) \;\simeq\; \big((\En)^T_{\cts}\big)^{\oplus r} \qin \widehat{\D}((\En)^T_{\cts}).
            \end{equation*}
            In this case, the natural map induces an isomorphism
            \begin{equation*}
                \pi_0\, \Gamma(T, X)/\mfrak{m} \;\simeq\; \Gamma(T,\Kn_0^{\En}X).
            \end{equation*}
        \end{lemma}
        \begin{proof}
            By~\cref{prop:En-profinite-sheaves}, $X$ corresponds to the $\Kn$-local $(\En)^T_{\cts}$-module $\Gamma(T,X)$.
            Since $\Kn$ is a finite $\En$-module, tensoring with it commutes with global sections. 
            By~\cref{lem:homotopy-sections-profinite}, global sections commute with homotopy groups. Hence
            \begin{equation*}
                \Kn_*^{\En} \Gamma(T, X) \;\simeq\; \Gamma(T,\Kn_*^{\En}X).
            \end{equation*}
            In particular, $\Kn\otimes_{\En} \Gamma(T, X)$ is even. 
            By~\cite[Lemma~2.1.25]{Hopkins-Lurie-2013-ambi}, $\Gamma(T,X)$ is even and the map to its residue homology is surjective in degree zero.
    
            For the second assertion, choose a basis of $\Kn_*^{\En} X$ in degree zero. 
            Lift the basis elements along the surjection
            \begin{equation*}
                \pi_0 \Gamma(T, X) \;\ontoo\; \Gamma(T, \Kn_0^{\En} X).
            \end{equation*}
            They define a map of $(\En)^T_{\cts}$-modules
            \begin{equation*}
                \big((\En)^T_{\cts}\big)^{\oplus r} \;\too\; \Gamma(T,X).
            \end{equation*}
            This map induces the chosen basis isomorphism upon applying $\Kn_*^{\En}$. Its fiber is $\Kn$-local and has zero residue homology, so it vanishes. Thus the map is an isomorphism.
            The quotient identification now follows from freeness and~\cref{lem:En-continuous-powers}.
        \end{proof}

        \begin{lemma}
        \label{lem:dualizable-graded-sheaves-profinite}
            Let $T$ be a profinite set and $L$ a graded field. Let $X \in \Shv(T;\Mod_L(\GrAb))$ be a dualizable sheaf of graded $L$-modules.
            Then there is a finite clopen partition $T=\bigsqcup_iU_i$ such that $X$ is a finite direct sum of shifts of the constant sheaves $L_{U_i}$, extended by zero to $T$.
        \end{lemma}
        \begin{proof}
            Let $\coev\colon\underline{L}\to X\otimes_LX\dual$ be the coevaluation, where $\underline{L}$ is the constant sheaf on $T$. The tensor product of sheaves is obtained by sheafifying the tensor product of their sections. Thus every point $t$ has a neighborhood $U_t$ on which the section $\coev(1)$ can be written as a finite sum of homogeneous tensors
            \begin{equation*}
                \coev(1) \;=\; \sum_{j=1}^{r_t}x_j^t\otimes\lambda_j^t \qin\Gamma(U_t,X\otimes_LX\dual),
            \end{equation*}
            with $x_j^t\in\Gamma(U_t,X)$ and $\lambda_j^t\in\Gamma(U_t,X\dual)$.
            
            Write $d_j^t = |x_j^t|$ for the degree. Evaluation against the $\lambda_j^t$ and the sections $x_j^t$ give maps
            \begin{equation*}
                \restrict{X}{U_t} \;\too\; \bigoplus_{j=1}^{r_t}\Sigma^{d_j^t} \restrict{\underline{L}}{U_t} \;\too\; \restrict{X}{U_t}.
            \end{equation*}
            Their composite is the identity by the zigzag identity. Thus $\restrict{X}{U_t}$ is the image of an idempotent matrix on this finite free sheaf.
    
            The entries of the matrix are locally constant sections of graded pieces of $L$. Shrinking $U_t$ around $t$ makes all of them constant. The image is then the constant sheaf associated with the image of an idempotent on a finite free graded $L$-module. Since $L$ is a graded field, this image has a finite homogeneous basis. Finally, choose these neighborhoods clopen. Compactness gives a finite cover, which admits a finite disjoint clopen refinement.
        \end{proof}
        
        \begin{lemma}
        \label{lem:finite-group-Galois-En-trivial}
            Let $G$ be a finite group and let $R$ be a $\BG$-Galois extension in $\ModEn^T_{\cts}$.
            Then $R$ is isomorphic to the trivial $\BG$-Galois extension
            \begin{equation*}
                R \;\simeq\; \big((\En)^T_{\cts}\big)^G \qin \CAlg(\widehat{\D}((\En)^T_{\cts}))^{\BG}.
            \end{equation*}
        \end{lemma}
        \begin{proof}
            Regard $R$ as a sheaf over $T$ using~\cref{prop:En-profinite-sheaves}. Its global sections $\Gamma(T,R)$ are a commutative $(\En)^T_{\cts}$-algebra.
            The underlying sheaf is dualizable by~\cite[Proposition~6.2.1]{Rognes-2008-Galois},~\cite[Proposition~2.34]{Keidar-2026-coGalois}, so $\Kn_*^{\En} R$ is dualizable as well. 
            For each $t\in T$, the pullback $R_t$ is a $\BG$-Galois extension of $\En$. By~\cref{thm:En-is-1-connected}, it is the trivial extension $\En^G$, so the stalk of $\Kn_*^{\En} R$ is $(\pi_*\Kn)^G$.
    
            By~\cref{lem:dualizable-graded-sheaves-profinite}, there is a finite clopen partition $T = \bigsqcup_i U_i$ on which $\Kn_*^{\En}R$ is free of rank $|G|$, with a basis in degree zero.
            By~\cref{lem:even-residue-En-profinite}, $\Gamma(U_i, R)$ is even and its ordinary quotient algebra
            \begin{equation*}
                B_i \coloneq \pi_0 \, \Gamma(U_i, R)/ \mfrak{m} \;\simeq\; \Gamma(U_i, \Kn_0^{\En} R)
            \end{equation*}
            is free of rank $|G|$ over $(\Fpbar)^{U_i}_{\cts}$.
    
            In the chosen basis, multiplication is specified by $|G|^3$ elements of $(\Fpbar)^{U_i}_{\cts}$, the unit by $|G|$ elements, and each element of $G$ acts by a matrix with $|G|^2$ entries. These are finitely many locally constant functions. Refine the clopen partition until all of them are constant. On each non-empty part, the algebra and its $G$-action are then determined by their value at any point. This value is $(\Fpbar)^G$ with the regular action, because $R_t\simeq\En^G$. Thus $B_i \simeq \big((\Fpbar)^{U_i}_{\cts}\big)^G$ as $(\Fpbar)^{U_i}_{\cts}$-algebras with $G$-action. In particular, $B_i$ is perfect.
    
           By~\cite[Theorem~2.38(4)]{Burklund-Schlank-Yuan-2022-Nullstellensatz}, $\Gamma(U_i, R) \simeq \En(B_i)$. Full faithfulness in~\cite[Theorem~2.38(1)]{Burklund-Schlank-Yuan-2022-Nullstellensatz} lifts the isomorphism of residue algebras, including the structure map and $G$-action. By~\cref{lem:En-continuous-powers} and the preservation of finite products, we get
            \begin{equation*}
                \Gamma(U_i, R) \;\simeq\; \En(B_i) \;\simeq\; \En\big(((\Fpbar)^{U_i}_{\cts})^G\big) \;\simeq\; \big((\En)^{U_i}_{\cts}\big)^G
            \end{equation*}
            with its regular $G$-action.
            
            As the cover is finite and disjoint, we can combine these trivializations to an isomorphism
            \begin{equation*}
                \Gamma(T, R) \;\simeq\; \bigsqcap_i \Gamma(U_i, R) \;\simeq\; \bigsqcap_i \big((\En)^{U_i}_{\cts}\big)^G \;\simeq\; \big((\En)^T_{\cts}\big)^G \qin \CAlg(\widehat{\D}((\En)^T_{\cts}))^{\BG}.
            \end{equation*}
        \end{proof}
    
        \begin{proposition}
        \label{lem:one-finite-Galois-En-profinite}
            For every profinite set $T$ and every $1$-finite anima $A$, the assembly map
            \begin{equation*}
                A^T_{\cts} \;\too\; \Gal_A(\ModEn^T_{\cts})
            \end{equation*}
            is an isomorphism.
        \end{proposition}
        \begin{proof}
            For $A=\BG$, \cref{lem:finite-group-Galois-En-trivial} gives a trivialization of any $\BG$-Galois extension.
            By~\cite[Theorem~2.38(1)]{Burklund-Schlank-Yuan-2022-Nullstellensatz}, the equivariant automorphisms of the trivial extension identify with those of the residue algebra $\big((\Fpbar)^T_{\cts}\big)^G$. This is a discrete automorphism group, since perfect algebras form an ordinary category. 
            At a point of $T$, an equivariant permutation of the regular $G$-set is determined by the image of the identity. Such permutations can vary locally constantly over $T$, so the automorphism group is $G^T_{\cts}$. Hence
            \begin{equation*}
                (\BG)^T_{\cts} \;\simeq\; \B(G^T_{\cts}) \;\isotoo\; \Gal_{\BG}(\ModEn^T_{\cts}).
            \end{equation*}
    
            For a finite set $A$, an $A$-Galois extension is a decomposition of the unit into $A$-indexed factors, or equivalently a partition of $1$ by orthogonal idempotents. 
            By~\cref{lem:En-continuous-powers}, $\pi_0((\En)^T_{\cts})$ is $\mfrak{m}$-complete with quotient $(\Fpbar)^T_{\cts}$. Idempotents lift uniquely through the successive nilpotent quotients~\cite[Tag~00J9]{Stacks-project}, and hence through their inverse limit. In $(\Fpbar)^T_{\cts}$, idempotents are exactly characteristic functions of clopen subsets. This identifies the $A$-Galois extensions with the clopen partitions indexed by $A$.
    
            A general $1$-finite anima is a finite disjoint union of animae $\BG$. Applying the finite-set case to its set of connected components gives a clopen partition of $T$, and the preceding $\BG$-calculation applies on each part.
        \end{proof}
    
        \begin{corollary}
            The $1$-truncated Galois anima of $\ModEn^T_{\cts}$ is
            \begin{equation*}
                \pim[1] \ModEn^T_{\cts} \;\simeq\; T.
            \end{equation*}
        \end{corollary}
        \begin{proof}
            This follows from~\cref{lem:one-finite-Galois-En-profinite} and the Yoneda lemma.
        \end{proof}

    % ==============================================================================
    \subsubsection{Continuous powers and countable limits}
    \label{subsubsec:countable-towers-profinite}
    % ==============================================================================
        We describe a criterion for commuting continuous powers with a countable limit. It will be applied to mapping spectra in the Picard comparison of~\cref{subsubsec:Picard-En-profinite}.
    
        \begin{lemma}
        \label{lem:continuous-functions-exact}
            For every profinite set $T$, the functor $(-)^T_{\cts}\colon\Ab\to\Ab$ is exact. In particular, it preserves images and sends Mittag--Leffler towers to Mittag--Leffler towers.
        \end{lemma}
        \begin{proof}
            Kernels are computed pointwise. To prove preservation of surjections, let $f\colon M\to N$ be surjective and let $a\colon T\to N$ be locally constant. The image of $a$ is compact in the discrete group $N$, hence finite. Its non-empty fibers give a finite clopen partition $T=T_1\sqcup\cdots\sqcup T_r$, and $\restrict{a}{T_i}$ has a constant value $a_i$. Choose $m_i\in M$ with $f(m_i)=a_i$. The function equal to $m_i$ on $T_i$ is a locally constant lift of $a$.
    
            Exactness gives preservation of images. If the images of the maps into a fixed stage of a tower stabilize, their continuous powers therefore stabilize as well.
        \end{proof}
    
        \begin{lemma}
        \label{lem:countable-tower-over-profinite-sets}
            Let $X_0\gets X_1\gets\cdots$ be a tower of spectra whose homotopy groups are countable. If $\pi_q\lim_sX_s$ is finite for every $q\ge0$, then for every profinite set $T$ the assembly map
            \begin{equation*}
                (\tau_{\ge0}\lim_sX_s)^T_{\cts} \;\too\; \tau_{\ge0}\lim_s(X_s)^T_{\cts}
            \end{equation*}
            is an isomorphism.
        \end{lemma}
        \begin{proof}
            For $q\ge0$, the Milnor exact sequence is
            \begin{equation*}
                0 \too \limone_s\pi_{q{+}1}X_s \too \pi_q\lim_sX_s \too \lim_s\pi_qX_s \too 0.
            \end{equation*}
            Thus $\limone_s\pi_{q{+}1}X_s$ is finite. Since the groups $\pi_{q{+}1}X_s$ are countable,~\cite[Theorem~2]{McGibbon-Moller-1992-same-n-type} implies that this $\limone$ vanishes and that the tower $(\pi_{q{+}1}X_s)_s$ is Mittag--Leffler. Hence
            \begin{equation*}
                \pi_q \lim_s X_s \;\isotoo\; \lim_s \pi_q X_s.
            \end{equation*}
            By~\cref{lem:continuous-functions-exact}, $((\pi_{q{+}1} X_s)^T_{\cts})_s$ is also Mittag--Leffler.
        
            The kernels of the projections $\lim_s \pi_q X_s \to \pi_q X_s$ form a decreasing sequence of subgroups of a finite group, with zero intersection. Therefore, for some $s_0$, the projection $\lim_s\pi_qX_s \;\too\; \pi_qX_{s_0}$ is injective.
        
            Write $T=\qlimi \, T_i$ using finite quotients of $T$. An element $\alpha \in \lim_s(\pi_qX_s)^T_{\cts}$ is a compatible family of functions $\alpha_s \colon T \to \pi_q X_s$, each factoring through a finite quotient which may depend on $s$. Choose $T_{i_0}$ through which $\alpha_{s_0}$ factors.
            If $t,t'\in T$ have the same image in $T_{i_0}$, then $\alpha_{s_0}(t)=\alpha_{s_0}(t')$. By injectivity of the projection above, the elements $(\alpha_s(t))_s$ and $(\alpha_s(t'))_s$ of $\lim_s\pi_qX_s$ agree. Thus every $\alpha_s$ factors through the same quotient $T_{i_0}$.
        
            These factorizations are compatible, since $T\to T_{i_0}$ is surjective. They therefore give a function $T_{i_0}\to\lim_s\pi_qX_s$. This construction is inverse to the canonical map
            \begin{equation*}
                (\lim_s\pi_qX_s)^T_{\cts} \;\too\; \lim_s(\pi_qX_s)^T_{\cts},
            \end{equation*}
            proving that it is an isomorphism.
        
            Homotopy groups commute with filtered colimits and finite products, so $\pi_q((X_s)^T_{\cts})\simeq(\pi_qX_s)^T_{\cts}$. Applying the Milnor sequence to $((X_s)^T_{\cts})_s$ now gives
            \begin{equation*}
                0 \too \limone_s(\pi_{q{+}1}X_s)^T_{\cts} \too \pi_q\lim_s(X_s)^T_{\cts} \too \lim_s(\pi_qX_s)^T_{\cts} \too 0,
            \end{equation*}
            and the first group is trivial as $((\pi_{q{+}1}X_s)^T_{\cts})_s$ is Mittag--Leffler.
            Combining these identifications, we obtain
            \begin{equation*}
                \pi_q\lim_s(X_s)^T_{\cts} \;\simeq\; (\pi_q\lim_sX_s)^T_{\cts}.
            \end{equation*}
            By naturality of the Milnor sequence, this is the isomorphism induced by assembly. Therefore the assembly is an isomorphism on connective covers, and the claim follows as $(\tau_{\ge 0} \lim_s X_s)^T_{\cts}$ is connective.
        \end{proof}

    % ==============================================================================
    \subsubsection{Tower of units}
    \label{subsubsec:tower-of-units}
    % ==============================================================================
        We construct a tower under $\En\units$ by applying the units functor to the cobar resolution of $\tau_{\ge 0} \En \to \Fpbar$. We use this to construct a tower under $(\En)^{T,\times}_{\cts}$ for every profinite $T$.

        \begin{definition}
        \label{def:connective-En-profinite}
            Write
            \begin{equation*}
                \en \coloneq \tau_{\ge 0} \En \qand \en(T) \coloneq \tau_{\ge 0} (\En)^T_{\cts},
            \end{equation*}
            regarded as connective commutative ring spectra.
        \end{definition}
    
        By~\cref{lem:En-continuous-powers},
        \begin{equation*}
            \pi_*\en(T) \;\simeq\; \Witt\big((\Fpbar)^T_{\cts}\big)[\![u_1,\ldots,u_{\chrHeight-1}]\!][u^{-1}], \qquad |u^{-1}|=2.
        \end{equation*}
        In particular, each homotopy group is $\mathfrak m$-adically complete. The map $\en\to\Fpbar$ is the residue map on $\pi_0$, and it has the following base-change property.
        
        \begin{lemma}
        \label{lem:connective-residue-En-profinite}
            There is a natural isomorphism of commutative $\en(T)$-algebras
            \begin{equation*}
                \en(T)\otimes_{\en}\Fpbar \;\simeq\; (\Fpbar)^T_{\cts}.
            \end{equation*}
            The right-hand side is compact as an $\en(T)$-module.
        \end{lemma}
        \begin{proof}
            The sequence $p,u_1,\ldots,u_{\chrHeight-1},u^{-1}$ is regular in $\pi_*\en$. Taking successive cofibers of multiplication by these elements therefore gives an $\en$-module with homotopy $\Fpbar$ in degree zero and zero in all other degrees. This module is $\Fpbar$, and is compact since it is obtained by finitely many cofibers from shifts of $\en$. The same sequence is regular in $\pi_*\en(T)$. Therefore
            \begin{equation*}
                \en(T) \otimes_{\en} \Fpbar \;\simeq\; \en(T) / (p,u_1,\dots,u_{\chrHeight-1}, u^{-1}) \;\simeq\; (\Fpbar)^T_{\cts}
            \end{equation*}
            and it is a compact $\en(T)$-module.
        \end{proof}
    
        \begin{definition}
        \label{def:cobar-stages-En}
            Consider the cobar complex of $\en \to \Fpbar$
            \begin{equation*}
            \begin{tikzcd}
                {\en} & \Fpbar & {\Fpbar \otimes_{\en} \Fpbar} & {\Fpbar \otimes_{\en} \Fpbar \otimes_{\en} \Fpbar}
                \arrow[from=1-1, to=1-2]
                \arrow[shift right, from=1-2, to=1-3]
                \arrow[shift left, from=1-2, to=1-3]
                \arrow[between={0.2}{0.8}, from=1-3, to=1-2]
                \arrow[from=1-3, to=1-4]
                \arrow[shift left=2, from=1-3, to=1-4]
                \arrow[shift right=2, from=1-3, to=1-4]
                \arrow[shift left, between={0.2}{0.8}, from=1-4, to=1-3]
                \arrow[shift right, between={0.2}{0.8}, from=1-4, to=1-3]
            \end{tikzcd}\cdots
        \end{equation*}
            For $s\ge0$, denote its partial totalization by
            \begin{equation*}
                \ens \;\coloneq\; \Tot_s\big(\Fpbar^{\otimes_{\en}(\bullet{+}1)}\big).
            \end{equation*}
        \end{definition}
        \begin{lemma}
        \label{lem:cobar-stages-En-homotopy}
            Each $\ens$ is connective and has countable homotopy groups. The canonical map $\en\to\ens$ induces an isomorphism
            \begin{equation*}
                \pi_0\en / \mfrak{m}^{s{+}1} \;\simeq\; \pi_0\ens.
            \end{equation*}
        \end{lemma}
        \begin{proof}
            Let $I=\fib(\en\to\Fpbar)$. As $\Fpbar$ is a compact $\en$-module, so is $I$.
            
            By~\cite[Proposition~2.14]{Mathew-Naumann-Noel-2017-Nilpotence}, there are fiber sequences
            \begin{equation*}
                I^{\otimes_{\en}(s{+}1)} \;\too\; \en \;\too\; \ens,
            \end{equation*}
            compatible with the transition maps in the partial totalization tower.
        
            We first prove countability by induction on $s$. For $s=0$, this follows from $\ens[0]=\Fpbar$.
            For $s\ge1$, compare the fiber sequences for $s$ and $s-1$
            \begin{equation*}
                \begin{tikzcd}
                	{I^{\otimes_{\en} (s{+}1)}} & \en & \ens \\
                	{I^{\otimes_{\en} s}} & \en & {\ens[s-1].}
                	\arrow[from=1-1, to=1-2]
                	\arrow[from=1-1, to=2-1]
                	\arrow[from=1-2, to=1-3]
                	\arrow[equals, nfold, from=1-2, to=2-2]
                	\arrow[from=1-3, to=2-3]
                	\arrow[from=2-1, to=2-2]
                	\arrow[from=2-2, to=2-3]
                \end{tikzcd}
            \end{equation*}
            Taking fibers we find that
            \begin{equation*}
                \fib(\ens\to\ens[s-1]) \;\simeq\; \cofib(I^{\otimes_{\en}(s{+}1)}\to I^{\otimes_{\en}s}) \;\simeq\; I^{\otimes_{\en}s}\otimes_{\en}\Fpbar.
            \end{equation*}
            The last isomorphism follows by tensoring the fiber sequence $I\to\en\to\Fpbar$ with $I^{\otimes_{\en}s}$.
        
            As $I$ is a compact $\en$-module, $I^{\otimes_{\en}s}\otimes_{\en}\Fpbar$ is a compact $\Fpbar$-module, so its homotopy groups are finite-dimensional over the countable field $\Fpbar$.
            The induction hypothesis and the long exact sequence of homotopy groups imply that $\ens$ has countable homotopy groups.
        
            Finally, since $\en\to\Fpbar$ is surjective on $\pi_0$ and $\Fpbar$ is discrete, $I$ is connective with $\pi_0I=\mathfrak m$. By~\cite[Corollary~7.2.1.23]{Lurie-HA}, its tensor powers are connective and
            \begin{equation*}
                \pi_0(I^{\otimes_{\en}(s{+}1)}) \;\simeq\; \mathfrak m^{\otimes_{\pi_0\en}(s{+}1)}.
            \end{equation*}
            The first fiber sequence therefore shows that $\ens$ is connective. The map from this tensor product to $\pi_0\en$ is multiplication, whose image is $\mathfrak m^{s{+}1}$. Its cokernel is $\pi_0\ens$, giving
            \begin{equation*}
                \pi_0\ens \;\simeq\; \pi_0\en/\mathfrak m^{s{+}1}.
            \end{equation*}
        \end{proof}
    
        We next show that the tower $(\ens)^T_{\cts}$ converges to $\en(T)$.
        We use the following criterion, which reduces the question to completeness of ordinary homotopy groups.
    
        \begin{lemma}
        \label{lem:complete-homotopy-cobar}
            Let $R$ be a connective commutative ring spectrum and $J \subseteq \pi_0R$ an ideal. Suppose that $B \coloneq \pi_0R/J$ is compact as an $R$-module and that every $\pi_q R$ is $J$-adically complete.
            Then the canonical map is an isomorphism
            \begin{equation*}
                R \;\isotoo\; \Tot\big((\pi_0R/J)^{\otimes_R(\bullet{+}1)}\big).
            \end{equation*}
        \end{lemma}
        \begin{proof}
            Since $B$ is compact, it is dualizable as an $R$-module.
            By~\cite[Proposition~2.21]{Mathew-Naumann-Noel-2017-Nilpotence}, it therefore suffices to show that $R$ is $B$-complete.
            Equivalently, we must show that $\hom_R(Y,R) \simeq \tau_{\ge 0} \hom_{\D(R)}(Y,R)$ vanishes for every $R$-module $Y$ with $B \otimes_R Y = 0$.
    
            Fix such a $B$-acyclic $Y$.
            If a discrete $\pi_0 R$-module $N$ is annihilated by $J$, it is a $B$-module, and
            \begin{equation*}
                \hom_{\D(R)}(Y,N) \;\simeq\; \hom_{\D(B)}(B \otimes_R Y,N) \;\simeq\; 0.
            \end{equation*}
            If $N$ is annihilated by $J^s$ for some $s$, then the finite filtration $N \supseteq JN \supseteq \cdots \supseteq J^s N = 0$ has subquotients annihilated by $J$. Exactness therefore gives $\hom_{\D(R)}(Y,N)=0$ in this case as well.
    
            For each $q \ge 0$, completeness gives
            \begin{equation*}
                \pi_q R \;\simeq\; \lim_s \pi_q R / J^s \pi_q R.
            \end{equation*}
            The quotient maps are surjective, so the Milnor exact sequence makes this also an isomorphism of $R$-modules in spectra. Since $\hom_{\D(R)}(Y,-)$ preserves limits, and $\pi_q R / J^s \pi_q R$ is annihilated by $J^s$, it follows that $\hom_{\D(R)}(Y,\pi_q R)=0$.
    
            Finally, the finite Postnikov tower builds $\tau_{\le d}R$ from the shifts $\Sigma^q \pi_q R$ for $0 \le q \le d$. It follows that $\hom_{\D(R)}(Y,\tau_{\le d} R) = 0$ for every $d$. Passing to $R \simeq \lim_d \tau_{\le d} R$ proves the claim.
        \end{proof}
    
        \begin{lemma}
        \label{lem:countable-cobar-resolution-En}
            For every profinite set $T$, there is a natural isomorphism
            \begin{equation*}
                \en(T) \;\simeq\; \lim_s (\ens)^T_{\cts}.
            \end{equation*}
        \end{lemma}
        \begin{proof}
            We first identify the terms after base change. For an $\en$-module $M$, there is a natural assembly map
            \begin{equation*}
                M^T_{\cts} \;\simeq\; (\en)^T_{\cts} \otimes_{\en} M \;\too\; \en(T) \otimes_{\en} M.
            \end{equation*}
            The first isomorphism uses that tensoring with $M$ preserves finite products and filtered colimits.
            The assembly map is an isomorphism for $M=\Fpbar$ by~\cref{lem:connective-residue-En-profinite}. Both sides preserve finite colimits and retracts in $M$, so it is an isomorphism for every compact $\Fpbar$-module.
            
            Since $\Fpbar$ is a compact $\en$-module, the terms $\Fpbar^{\otimes_{\en} r}$ are compact $\Fpbar$-modules, and therefore the assembly map on them is an isomorphism
            \begin{equation*}
                (\Fpbar^{\otimes_{\en} r})^T_{\cts} \;\isotoo\; \en(T) \otimes_{\en} \Fpbar^{\otimes_{\en} r}.
            \end{equation*}

            Naturality in $M$ makes these isomorphisms compatible with all the maps of the cobar complex. Its base change is therefore
            \begin{equation*}
                \big(\Fpbar^{\otimes_{\en}(\bullet{+}1)}\big)^T_{\cts} \;\simeq\; \big((\Fpbar)^T_{\cts}\big)^{\otimes_{\en(T)}(\bullet{+}1)}.
            \end{equation*}
            By~\cite[Proof of Proposition~2.14]{Mathew-Naumann-Noel-2017-Nilpotence}, each partial totalization is a finite limit of terms of the cobar complex. Since $(-)^T_{\cts}$ preserves finite limits of spectra, the partial totalizations on the left are $(\ens)^T_{\cts}$.
    
            On the other hand, every homotopy group of $\en(T)$ is $\mathfrak m$-adically complete, and its discrete residue algebra $(\Fpbar)^T_{\cts}$ is compact by~\cref{lem:connective-residue-En-profinite}. Applying~\cref{lem:complete-homotopy-cobar} therefore identifies the totalization on the right with $\en(T)$. Taking the limit of the partial totalizations proves the claim.
        \end{proof}

        We now apply the units functor to this resolution.
        Recall that the units functor
        \begin{equation*}
            (-)\units\colon\CAlg(\Sp)\too\cnSp
        \end{equation*}
        is right adjoint to $\SS[-]$, so it preserves limits in $\cnSp$, including finite products. It also preserves filtered colimits: this can be checked on homotopy groups, where $\pi_0(R\units)=(\pi_0 R)\units$ and $\pi_q(R\units)=\pi_q R$ for $q > 0$, and these formulas commute with filtered colimits.
        Consequently,
        \begin{equation*}
            R^{T, \times}_{\cts} \;\simeq\; (R\units)^T_{\cts}
        \end{equation*}
        when the continuous power of the ring $R$ is computed in $\Sp$.
    
        \begin{corollary}
        \label{cor:countable-units-resolution-En}
            For every profinite set $T$, there is a natural isomorphism
            \begin{equation*}
                (\En)^{T, \times}_{\cts} \;\simeq\; \lim_s(\ens\units)^T_{\cts} \qin\Sp.
            \end{equation*}
            The spectra $\ens\units$ are connective and have countable homotopy groups.
        \end{corollary}
        \begin{proof}
            Applying units to~\cref{lem:countable-cobar-resolution-En} gives the displayed isomorphism with the limit taken in $\cnSp$, since $\en(T)\units\simeq (\En)^{T, \times}_{\cts}$. We check that the same limit in $\Sp$ is connective.
    
            By~\cref{lem:cobar-stages-En-homotopy}, the maps on $\pi_0$ are the quotient maps
            \begin{equation*}
                \pi_0\en/\mathfrak m^{s+2} \;\too\; \pi_0\en/\mathfrak m^{s{+}1}.
            \end{equation*}
            Their kernels are square-zero, so these maps are surjective on units (\cite[Tag~0AMG]{Stacks-project}).
            Exactness in~\cref{lem:continuous-functions-exact} preserves this surjectivity on taking continuous powers. The Milnor sequence therefore gives
            \begin{equation*}
                \pi_{-1}\lim_s(\ens\units)^T_{\cts} \;\simeq\; \limone_s\big((\pi_0\ens)\units\big)^T_{\cts} \;=\; 0.
            \end{equation*}
            All lower homotopy groups vanish since the terms are connective. Finally, the formulas for the homotopy groups of units above and~\cref{lem:cobar-stages-En-homotopy} give countability.
        \end{proof}

    % ==============================================================================
    \subsubsection{Higher Galois extensions}
    \label{subsubsec:Picard-En-profinite}
    % ==============================================================================
        For higher Galois extensions, Kummer theory reduces the problem to proving that the assembly map
        \begin{equation*}
            \hom(M, \ModEn\units)^T_{\cts} \;\too\; \hom(M,\ModEn^{T,\times}_{\cts})
        \end{equation*}
        is an isomorphism for every finite abelian $p$-group $M$.
        By~\cite[Proposition~8.14]{Burklund-Schlank-Yuan-2022-Nullstellensatz}, the spectrum $\hom(M,\ModEn\units)$ has finite homotopy groups.
        To apply~\cref{lem:countable-tower-over-profinite-sets}, we extend the tower of units $\ens\units$ to a resolution of the Picard spectrum.

        \begin{lemma}[{cf.~\cite[Proposition~3.13 and proof of Theorem~3.10]{Mor-2023-Picard}}]
        \label{lem:Picard-components-En-profinite}
            There is a natural isomorphism
            \begin{equation*}
                \pi_0\ModEn^{T,\times}_{\cts} \;\simeq\; (\ZZ/2)^T_{\cts},
            \end{equation*}
            sending an invertible sheaf to the parity of its suspension at each point.
        \end{lemma}
        \begin{proof}
            By~\cref{prop:En-profinite-sheaves}, we can work with invertible sheaves in $\Shv(T;\ModEn)$. Consider the assembly map
            \begin{equation*}
                (\ZZ/2)^T_{\cts} \simeq (\pi_0 \ModEn\units)^T_{\cts} \;\too\; \pi_0\ModEn^{T,\times}_{\cts},
            \end{equation*}
            taking a locally constant $\epsilon \colon T \to \ZZ/2$ to the sheaf $\Sigma^{\epsilon} \En$.
            It is injective by evaluation at points.
        
            To prove surjectivity, let $X$ be an invertible sheaf. Since residue homology is monoidal, $\Kn_*^{\En}X$ is invertible. By~\cref{lem:dualizable-graded-sheaves-profinite}, there is a finite clopen partition $T=\bigsqcup_iU_i$ on which it is free, and invertibility forces its rank to be one. As $\pi_*\Kn=\Fpbar[u^{\pm1}]$ with $|u|=-2$, we can choose its generator in degree $\epsilon_i\in\{0,1\}$.
        
            Thus, on $U_i$, the residue homology of $\Sigma^{-\epsilon_i}X$ is free of rank one with a generator in degree zero. Applying~\cref{lem:even-residue-En-profinite} gives
            \begin{equation*}
                \Gamma(U_i,\Sigma^{-\epsilon_i}X) \;\simeq\; (\En)^{U_i}_{\cts}.
            \end{equation*}
            Under~\cref{prop:En-profinite-sheaves}, this says that $\restrict{X}{U_i}$ is the constant sheaf $\Sigma^{\epsilon_i}\En$. Since the $U_i$ are disjoint, these isomorphisms identify $X$ with the sheaf defined by the function taking value $\epsilon_i$ on $U_i$. This proves surjectivity, and the inverse is the claimed parity map.
        \end{proof}
    
        The connected cover of $\ModEn\units$ is $\Sigma\En\units$ and $\pi_0 \ModEn\units \simeq \ZZ/2$.
        We therefore get a boundary map $\ZZ/2\to\Sigma^2\En\units$.
    
        \begin{definition}
        \label{def:Picard-stages-En}
            For $s\ge0$, define
            \begin{equation*}
                P_s \;\coloneq\; \fib\big(\ZZ/2 \too \Sigma^2\En\units \too \Sigma^2\ens\units\big).
            \end{equation*}
            The first map is the Postnikov boundary just described, and the second is induced by $\en\to \ens$ and $\En\units\simeq \en\units$. These spectra form a tower under $\ModEn\units$.
        \end{definition}
    
        \begin{lemma}
        \label{lem:countable-Picard-resolution-En}
            For every profinite set $T$, there is a natural isomorphism
            \begin{equation*}
                \ModEn^{T,\times}_{\cts} \;\simeq\; \lim_s(P_s)^T_{\cts} \qin\Sp.
            \end{equation*}
        \end{lemma}
        \begin{proof}
            Over $T$, the Postnikov sequence of $\ModEn^{T,\times}_{\cts}$ and~\cref{lem:Picard-components-En-profinite} give the exact sequence
            \begin{equation*}
                \Sigma (\En)^{T, \times}_{\cts} \;\too\; \ModEn^{T,\times}_{\cts} \;\too\; (\ZZ/2)^T_{\cts}.
            \end{equation*}
            Composing the boundary $(\ZZ/2)^T_{\cts} \to \Sigma^2 (\En)^{T,\times}_{\cts}$ with the projections of~\cref{cor:countable-units-resolution-En} gives maps
            \begin{equation*}
                (\ZZ/2)^T_{\cts} \;\too\; \Sigma^2(\ens\units)^T_{\cts}.
            \end{equation*}
            By naturality, each map is obtained by applying $(-)^T_{\cts}$ to
            \begin{equation*}
                \ZZ/2 \;\too\; \Sigma^2 \En\units \;\too\; \Sigma^2 \ens\units.
            \end{equation*}
            Its fiber is therefore $(P_s)^T_{\cts}$.
    
            Taking the limit of these fiber sequences, and using~\cref{cor:countable-units-resolution-En}, gives the claim.
        \end{proof}
    
        \begin{lemma}
        \label{lem:finite-torsion-Picard-En-profinite}
            Let $M$ be a finite abelian $p$-group. For every profinite set $T$, the assembly map
            \begin{equation*}
                \hom(M, \ModEn\units)^T_{\cts} \;\too\; \hom(M, \ModEn^{T,\times}_{\cts})
            \end{equation*}
            is an isomorphism.
        \end{lemma}
        \begin{proof}
            Write $M = \colim_j F_j$ as a sequential colimit of compact spectra.
    
            By~\cref{lem:countable-Picard-resolution-En}, we have
            \begin{equation*}
                \hom(M,\ModEn^{T,\times}_{\cts}) \;\simeq\; \tau_{\ge 0}\lim_{j,s} \hom_{\Sp}(F_j, (P_s)^T_{\cts}) \;\simeq\; \tau_{\ge 0} \lim_{j,s} \hom_{\Sp}(F_j, P_s)^T_{\cts},
            \end{equation*}
            where the last isomorphism follows from the dualizability of $F_j$.
    
            As the diagonal of $\NN \times \NN$ is coinitial,
            \begin{equation*}
                \hom(M, \ModEn^{T,\times}_{\cts}) \;\simeq\; \tau_{\ge 0} \lim_s \hom_{\Sp}(F_s, P_s)^T_{\cts}.
            \end{equation*}
            Each $X_s \coloneqq \hom_{\Sp}(F_s,P_s)$ has countable homotopy groups, since $F_s$ is compact and $P_s$ has countable homotopy groups (by~\cref{cor:countable-units-resolution-En,def:Picard-stages-En}). At $T=\pt$, the connective cover of the limit is
            \begin{equation*}
                \tau_{\ge 0}\lim_s X_s \;\simeq\; \hom(M,\ModEn\units) \;\simeq\; \Sigma^{\chrHeight{+}1}\widehat M
            \end{equation*}
            by~\cite[Proposition~8.14]{Burklund-Schlank-Yuan-2022-Nullstellensatz}, where $\widehat M$ is the Pontryagin dual of $M$. These homotopy groups are finite. Applying~\cref{lem:countable-tower-over-profinite-sets} to the diagonal tower proves the assembly isomorphism.
        \end{proof}

        By Kummer theory,~\cref{lem:finite-torsion-Picard-En-profinite} gives the Galois comparison for higher Eilenberg--MacLane animae.
        Together with the $1$-finite case of~\cref{lem:one-finite-Galois-En-profinite}, this proves the general case by induction on the Postnikov tower.
    
        \begin{theorem}
        \label{prop:Galois-En-over-profinite-sets}
            For every profinite set $T=\qlimi \, T_i$ and every $A\in\Anpi[(\chrHeight\delta_p{+}1)]$, the assembly map
            \begin{equation*}
                A^T_{\cts} \;=\; \colim_iA^{T_i} \;\too\; \Gal_A(\ModEn^T_{\cts})
            \end{equation*}
            is an isomorphism. Equivalently,
            \begin{equation*}
                \pim[\chrHeight\delta_p{+}1](\ModEn^T_{\cts}) \;\simeq\; T.
            \end{equation*}
        \end{theorem}
        \begin{proof}
            The $1$-finite case is~\cref{lem:one-finite-Galois-En-profinite}. Choose a $(\ZZ,\chrHeight\delta_p)$-orientation of $\ModEn$, which exists by~\cref{thm:En-is-1-connected,prop:connectedness=>orientability}. Pullback gives an orientation of $\ModEn^T_{\cts}$ for every $T$.
    
            Let $M$ be a finite abelian $p$-group and $2\le d\le\chrHeight{+}1$. By Kummer theory~(\cref{thm:kummer}) and the Galois-closedness of $\En$~(\cref{thm:En-is-Galois-closed}), the comparison for $A=\B^d M$ identifies with
            \begin{equation*}
                \Map_{\cnSp}(\Sigma^{\chrHeight{+}1-d}\widehat M,\ModEn\units)^T_{\cts} \;\too\; \Map_{\cnSp}(\Sigma^{\chrHeight{+}1-d}\widehat M,\ModEn^{T,\times}_{\cts}).
            \end{equation*}
            This is an isomorphism by~\cref{lem:finite-torsion-Picard-En-profinite}.
    
            We now induct on the Postnikov tower of $A$. Both $A\mapsto A^T_{\cts}$ and $A\mapsto\Gal_A(\ModEn^T_{\cts})$ preserve finite limits. Suppose that assembly is an isomorphism for $\tau_{\le d-1}A$. A point of $(\tau_{\le d-1}A)^T_{\cts}$ is represented on a finite quotient of $T$, and hence is constant on each part of a finite clopen partition.
    
            On such a part, preservation of pullbacks identifies the fiber of the comparison for $\tau_{\le d}A$ with the comparison for the fiber of $\tau_{\le d}A\to\tau_{\le d-1}A$ at that constant point. For $d\ge2$, this is $\B^dM$ for a finite abelian $p$-group $M$, so the preceding calculation applies. Thus assembly is an isomorphism on every fiber and on the base, proving the induction.
        \end{proof}

% ==============================================================================
\subsection{Hyperdescent and the Galois anima of \texorpdfstring{$\SpKn$}{SpK(n)}}
\label{subsec:chromatic-hyperdescent}
% ==============================================================================

    We now pass from the calculation over profinite sets to the Galois anima of $\SpKn$. Mor's categorical hyperdescent theorem provides a hypersheaf of symmetric monoidal categories with global sections $\SpKn$. Its values on free profinite $\extMorStb$-sets are the categories studied in~\cref{sec:Galois-En^T}.

    By Galois corepresentability, taking $A$-Galois extensions gives a hypersheaf of animae for every $A\in\Anpi[(\chrHeight\delta_p{+}1)]$~(\cref{prop:Galois-Morava-hypersheaf}).
    The calculation of~\cref{prop:Galois-En-over-profinite-sets} identifies it on free profinite $\extMorStb$-sets with the constant hypersheaf with value $A$.
    Since every object of the site is covered by a free one, this identifies the two hypersheaves, whose global sections compute the Galois extensions of $\SpKn$.

    \begin{definition}
        Denote by $\B\extMorStb^{\proet}$ the pro\'etale site of the extended Morava stabilizer group~\cite[Definition~2.7]{Mor-2023-Picard}.
        Its underlying $(1,1)$-category consists of profinite $\extMorStb$-sets and continuous equivariant maps.
        A family $\{S_\alpha\to S\}$ is a covering if a finite subfamily is jointly surjective.
    \end{definition}

    \begin{theorem}[{\cite[Theorems~3.1 and~3.3]{Mor-2023-Picard}}]
    \label{thm:Morava-categorical-hyperdescent}
        There is a hypercomplete sheaf $\ModcEn$ of presentably symmetric monoidal $\SpKn$-linear categories on $\B\extMorStb^{\proet}$ with
        \begin{enumerate}
            \item underlying symmetric monoidal category $\Gamma(\extMorStb/e,\ModcEn)\simeq\ModEn$, and
            \item global sections $\Gamma(\extMorStb/\extMorStb,\ModcEn)\simeq\SpKn$.
        \end{enumerate}
    \end{theorem}
    \begin{proof}
        Theorem~3.1 of~\cite{Mor-2023-Picard} uses $\En(\Fq{p^{\chrHeight}})$, while here $\En=\En(\Fpbar)$. Apply~\cite[Theorem~3.3]{Mor-2023-Picard} to the $\extMorStb$-pro-Galois extension $\SSKn\to\En$, which is descendable by~\cite[Proposition~10.10]{Mathew-2016-Galois}.
    \end{proof}

    \begin{proposition}[{\cite[Proof of Proposition~3.9, steps~(1)--(2)]{Mor-2023-Picard}}]
    \label{prop:Morava-free-values}
        For every profinite set $T$, there is a natural isomorphism
        \begin{equation*}
            \Gamma(\extMorStb\times T,\ModcEn) \;\simeq\; \Shv(T;\ModEn).
        \end{equation*}
        Under~\cref{prop:En-profinite-sheaves}, this is the continuous power $\ModEn^T_{\cts}$.
    \end{proposition}

    \begin{notation}
        For an anima $A$, denote by $\underline A$ the hypersheafification of the constant presheaf with value $A$ on $\B\extMorStb^{\proet}$. On free profinite $\extMorStb$-sets,
        \begin{equation*}
            \underline A(\extMorStb\times T) \;\simeq\; A^T_{\cts}.
        \end{equation*}
    \end{notation}

    \begin{lemma}
    \label{lem:constant-Morava-global-sections}
        For a truncated anima $A$, there is a natural isomorphism
        \begin{equation*}
            \Gamma(\B\extMorStb^{\proet},\underline A) \;\simeq\; \Map_{\ProAn}(\B\extMorStb,A).
        \end{equation*}
    \end{lemma}

    \begin{proof}
        The \v{C}ech nerve of the cover $\extMorStb/e\to\extMorStb/\extMorStb$ consists of free profinite $\extMorStb$-sets. Evaluating $\underline A$ gives
        \begin{equation*}
            \Gamma(\B\extMorStb^{\proet},\underline A) \;\simeq\; \Tot(A^{\extMorStb^\bullet}_{\cts}) \;\simeq\; \Tot(\Map_{\ProAn}(\extMorStb^{\bullet}, A)).
        \end{equation*}
        Write $\extMorStb=\lim_U\extMorStb/U$, with $U$ ranging over open normal subgroups. In each cosimplicial degree $q$, finite quotients of $\extMorStb^q$ are refined by $(\extMorStb/U)^q$, so
        \begin{equation*}
            \Map_{\ProAn}(\extMorStb^q, A) \;\simeq\; \colim_U \Map_{\An}((\extMorStb/U)^q, A).
        \end{equation*}
        Since $A$ is truncated, these cosimplicial animae have a uniform truncation bound. Their totalizations are therefore computed by a fixed finite limit, which commutes with filtered colimits~\cite[Proposition~4.3.5 and proof of Corollary~4.3.7]{Lurie-2011-DAG-VIII}. Hence
        \begin{equation*}
            \begin{split}
                \Tot(\Map_{\ProAn}(\extMorStb^\bullet, A))
                & \;\simeq\; \colim_U\Tot\big(\Map_{\An}((\extMorStb/U)^\bullet, A)\big) \\
                & \;\simeq\; \colim_U \Map_{\An}(\B(\extMorStb/U),A) \\
                & \;\simeq\; \Map_{\ProAn}(\B\extMorStb, A).
            \end{split}
        \end{equation*}
    \end{proof}

    Galois corepresentability now gives the hypersheaf of $A$-Galois extensions.

    \begin{proposition}
    \label{prop:Galois-Morava-hypersheaf}
        Let $A\in\Anpi[(\chrHeight\delta_p{+}1)]$. The presheaf $\Gal_A(\ModcEn)$ on $\B\extMorStb^{\proet}$ defined by
        \begin{equation*}
            S \;\mapsto\; \Gal_A(\ModcEn(S))
        \end{equation*}
        is a hypersheaf, with global sections $\Gal_A(\SpKn)$.
    \end{proposition}

    \begin{proof}
        By~\cref{thm:corepresentability}, there is a natural isomorphism
        \begin{equation*}
            \Gal_A(\ModcEn(S)) \;\simeq\; \MapCo[\SpKn](\SpKn^A,\ModcEn(S)).
        \end{equation*}
        The mapping functor on the right preserves limits. Thus, for a hypercover $S_\bullet\to S$, applying it to the descent isomorphism of~\cref{thm:Morava-categorical-hyperdescent} gives
        \begin{equation*}
            \Gal_A(\ModcEn(S)) \;\simeq\; \lim_{[q]\in\Delta}\Gal_A(\ModcEn(S_q)).
        \end{equation*}
        This proves hyperdescent. Evaluation at the terminal object of the site gives the assertion about global sections.
    \end{proof}

    Every profinite $\extMorStb$-set is covered by a free one~\cite[Lemma~2.10]{Mor-2023-Picard}. We can therefore apply the profinite-set calculation of~\cref{prop:Galois-En-over-profinite-sets} to identify the preceding hypersheaf.

    \begin{theorem}
    \label{thm:Galois-anima-SpKn}
        The Galois anima of $\SpKn$ is
        \begin{equation*}
            \pim[\chrHeight\delta_p{+}1]\SpKn \;\simeq\; \B\extMorStb.
        \end{equation*}
        Moreover, $\En$ is the Galois closure of the $\Kn$-local sphere,
        \begin{equation*}
            \SSKn\sep \;\simeq\; \En.
        \end{equation*}
    \end{theorem}
    \begin{proof}
        Let $A\in\Anpi[(\chrHeight\delta_p{+}1)]$. By~\cref{prop:Galois-Morava-hypersheaf}, trivial extensions give a map of hypersheaves
        \begin{equation*}
            \triv \colon \underline A \;\too\; \Gal_A(\ModcEn).
        \end{equation*}
        Under~\cref{prop:Morava-free-values}, its value on $\extMorStb\times T$ is the assembly map of~\cref{prop:Galois-En-over-profinite-sets}, and hence an isomorphism. Since these free objects generate the site, $\triv$ is an isomorphism of hypersheaves. Taking global sections and using~\cref{lem:constant-Morava-global-sections}, we get
        \begin{equation*}
            \Gal_A(\SpKn) \;\simeq\; \Gamma(\B\extMorStb^{\proet},\underline A) \;\simeq\; \Map_{\Pro(\Anpi)}(\B\extMorStb,A).
        \end{equation*}
        This is natural in $A$, so the first claim follows by Yoneda.

        The character of the pro-Galois extension $\En$ is a map
        \begin{equation*}
            \pim[\chrHeight\delta_p{+}1]\SpKn \;\too\; \B\extMorStb.
        \end{equation*}
        Its $1$-truncation is an isomorphism by~\cref{thm:En-is-1-connected}. By the first claim, both sides are already $1$-truncated pro-animae. Thus the character itself is an isomorphism, and $\En$ is the Galois closure.
    \end{proof}

    \begin{remark}
        Although $\B\extMorStb$ is $1$-truncated, this does not mean that $\SpKn$ has no higher Galois extensions. The cyclotomic extensions of~\cref{prop:orientation-ring-is-Galois} provide a large family of examples.
        
        Moreover, for every finite abelian $p$-group $M$ (with trivial $\extMorStb$-action) and $2 \le r \le \chrHeight{+}1$, we get
        \begin{equation*}
            \pi_0\Gal_{\B^r M}(\SpKn) \;\simeq\; \pi_0\Map_{\ProAn}(\B\extMorStb,\B^r M) \;\simeq\; \H^r_{\cts}(\extMorStb;M).
        \end{equation*}
        Nonzero cohomology classes therefore correspond to nontrivial higher Galois extensions.
    \end{remark}

    \begin{remark}
        The category $\SpTn$ is also $\infty$-semiadditive by~\cite{CSY-teleambi} and virtually $\chrHeight\delta_p$-orientable by~\cite{BCSY-Fourier}.
        Announced work of Burklund, Clausen, and Levy shows that $\SpTn$ has the same $1$-truncated Galois theory as $\SpKn$, and that the $1$-finite Galois closure of $\SSTn$ is again $\En$. In our notation, $\SSTn\msep[1] = \En$ and $\pim[1] \SpTn \simeq \B\extMorStb$.
        Since $\ModEn = \Mod_{\En}(\SpTn)$, the underlying algebra of $\En$ is also Galois-closed in $\SpTn$ by~\cref{thm:En-is-Galois-closed}.
        Yet, we do not know whether $\pim[\chrHeight\delta_p{+}1]\SpTn \simeq \B\extMorStb$.
    \end{remark}

% ==============================================================================
% ==============================================================================
\section{Categorical rational Galois theory}
\label{sec:Galois-rational}
% ==============================================================================
% ==============================================================================
In this section, we study Galois extensions of rational categories, i.e.\ modules over $\D(\QQ)\cn$.
In~\cref{subsec:super-vector-spaces} we define the category of super objects and show it gives the Galois closure of $\Vect_K$ and $\D(K)\cn$ for $K$ a separably closed field of characteristic $0$.
In~\cref{subsec:stable-rational}, we study the additional Galois extensions which appear in the stable case by adjoining roots of the double suspension.
Finally, in~\cref{subsec:categorified-chromatic}, we extend a result of Barthel--Carmeli--Schlank--Yanovski and show that $\ModEnull$ is Galois-closed, where $\Enull = \Qbar[u^{\pm 1}]$ with $|u| = -2$ is the height $0$ Lubin--Tate ring.

% ==============================================================================
\subsection{Super objects}
\label{subsec:super-vector-spaces}
% ==============================================================================
    Let $\cC \in \CAlg(\ModC[\D(\QQ)\cn])$ be a rational category. In particular, $\cC \in \PrVOn[0]$.
    As $\End(\ounit_{\cC})$ is a connective $\QQ$-module, it admits a minus one
    \begin{equation*}
        (-1) \colon \ZZ/2 \;\too\; \ounit_{\cC}\units.
    \end{equation*}

    \begin{definition}
    \label{def:super-vector-spaces}
        Define the symmetric monoidal category $\s\cC \in \CAlg(\ModC)$ of super $\cC$-objects as the Thom construction of the map of connective spectra
        \begin{equation*}
            \ZZ/2 \;\xtoo{\Sq^2}\; \Sigma^2 \ZZ/2 \;\xtoo{\Sigma^2(-1)}\; \Sigma^2 \ounit_{\cC}\units \;\too\; \ModC\units,
        \end{equation*}
        where $\Sq^2$ is the degree $2$ Steenrod square.
    \end{definition}

    \begin{remark}
        The Steenrod square $\Sq^2$ is $\EE_1$-null. Therefore, as an $\EE_1$-monoidal category, $\s\cC \simeq \cC[\ZZ/2] \simeq \FunDay(\ZZ/2, \cC)$. Its objects are pairs $(X_0, X_1)$, where $X_i \in \cC$, and the tensor product is given by
        \begin{equation*}
            \begin{pmatrix} X_0 \\ X_1 \end{pmatrix} \otimes \begin{pmatrix} Y_0 \\ Y_1 \end{pmatrix} \simeq \begin{pmatrix} (X_0 \otimes Y_0) \oplus (X_1 \otimes Y_1) \\ (X_0 \otimes Y_1) \oplus (X_1 \otimes Y_0) \end{pmatrix}.
        \end{equation*}
        The braiding is given by the braiding of $\cC$ multiplied by the Koszul sign
        \begin{equation*}
            (-1)^{ij}\beta_{X_i,Y_j} \colon X_i \otimes Y_j \;\isotoo\; Y_j \otimes X_i.
        \end{equation*}
        See~\cite[Proposition~2.4.4]{Keidar-Ragimov-2025-twisted} for full details.

        For $X \in \cC$, write $\Pi X \coloneq (0, X) \simeq X \otimes \Pi \ounit_{\cC} \in \s\cC$.
        The object $\Pi\ounit_{\cC}$ is invertible and generates $\s\cC$ as a $\cC$-linear symmetric monoidal category, with self-braiding $(-1)$.
    \end{remark}    

    \begin{corollary}
    \label{cor:super-is-Galois}
        The symmetric monoidal category $\s\cC$ is a $\B^2\ZZ/2$-Galois extension of $\cC$ in $\ModC$.
    \end{corollary}
    \begin{proof}
        The minus one $(-1)\colon\ZZ/2\to\ounit_{\cC}\units$ is a $(\ZZ/2,0)$-orientation of $\cC$, and thus induces a $(\ZZ/2,1)$-orientation of $\ModC$.
        By Kummer theory~(\cref{thm:kummer}), there is an isomorphism
        \begin{equation*}
            \Th \colon \Map_{\cnSp}(\ZZ/2,\ModC\units) \;\isotoo\; \Gal_{\B^2\ZZ/2}(\cC;\ModC).
        \end{equation*}
        By~\cref{rmrk:Kummer-underlying-Thom}, it sends the Koszul map
        \begin{equation*}
            \ZZ/2 \;\xtoo{\Sq^2} \Sigma^2 \ZZ/2 \;\xtoo{\Sigma^2(-1)} \ModC\units
        \end{equation*}
        to a $\B^2\ZZ/2$-Galois extension with underlying symmetric monoidal category $\s\cC$.
    \end{proof}

    \begin{remark}
        The category $\s\cC$, being a $\B^2\ZZ/2$-Galois extension of $\cC$, admits an action by the group $\B\ZZ/2$. Such an action is equivalent to an $\EE_2$-action of $\ZZ/2$ on $\id_{\s\cC}$ (see e.g.~\cite[Remark~3.0.2]{Keidar-2024-Picard}).
        This is the $\ZZ/2$-action obtained by multiplication by $(-1)$ on the odd coordinate
        \begin{equation*}
            (\id, (-1)) \colon (X_0, X_1) \;\isotoo\; (X_0, X_1).
        \end{equation*}
    \end{remark}

    In~\cite[Theorem~2.7]{Johson-Freyd-2017-sVect}, Johnson-Freyd, reformulating a theorem of Deligne~\cite{Deligne-2002-tensor-categories}, identifies the symmetric monoidal category $\sVect_{\CC}$ as a categorified Galois closure of $\Vect_{\RR}$. 
    His definition of categorified Galois closure is different from ours, and the relation between them is unknown to us. 
    We show that the result holds also with our definition.
    \begin{lemma}
    \label{lem:pi-tor-of-K^x}
        Let $K$ be a separably closed field of characteristic $0$. Then, for all $d \ge 0$,
        \begin{equation*}
            (\Sigma^d K\units)\pitor \;\simeq\; \Sigma^d \QQ/\ZZ.
        \end{equation*}
    \end{lemma}
    \begin{proof}
        As an abelian group, $K\units \cong \mu_{\infty}(K) \oplus V \cong \QQ/\ZZ \oplus V$, where $V$ is a $\QQ$-vector space. Therefore
        \begin{equation*}
            (\Sigma^d K\units)\pitor \;\simeq\; (\Sigma^d \QQ/\ZZ)\pitor \oplus (\Sigma^d V)\pitor.
        \end{equation*}
        For any $\pi$-finite spectrum $A$ the mapping anima $\Map_{\cnSp}(A,\Sigma^d V)$ is trivial. Therefore $(\Sigma^d V)\pitor \simeq 0$. As $\Sigma^d \QQ/\ZZ$ is $\pi$-torsion, we get the result.
    \end{proof}
    
    \begin{theorem}
    \label{thm:Galois-closure-Vect}
        Let $K$ be a separably closed field of characteristic $0$. Then
        \begin{equation*}
            \pim[2] \Vect_K \;\simeq\; \pim[2] \D(K)\cn \;\simeq\; \B^2\ZZ/2,
        \end{equation*}
        and
        \begin{equation*}
            \sVect_K \;\simeq\; \Vect_K\sep, \qquad \s\D(K)\cn \;\simeq\; (\D(K)\cn)\sep.
        \end{equation*}        
    \end{theorem}

    \begin{proof}
        Let $\cC$ be either $\Vect_K$ or $\D(K)\cn$.
        As $K$ is Galois-closed, $\cC$ is $1$-connected. 
        By~\cref{prop:galois-anima-of-categorification}, the Galois anima of $\ModC$ is therefore concentrated in degree $2$.
        The categories $\Vect_K$ and $\D(K)\cn$ have no nontrivial invertible objects. Equivalently, $\pi_0\cC\units = 0$. 
        Therefore, the Picard spectrum of $\cC$ is identified with its connected cover
        \begin{equation*}
            \cC\units \;\simeq\; \Sigma K\units.
        \end{equation*}
        The categorical Brauer group $\pi_0\ModC\units$ agrees with the classical Brauer group by~\cite[Theorem~1.0.1 and Corollary~1.0.6]{Stefanich-2023-fully-dualizable},
        \begin{equation*}
            \pi_0\ModC\units \;\simeq\; \H^2(K; \Gm) \;=\; 0.
        \end{equation*}
        Therefore, the Brauer spectrum $\ModC\units$ identifies with its connected cover
        \begin{equation*}
            \ModC\units \;\simeq\; \Sigma^2 K\units.
        \end{equation*}
        By~\cref{lem:pi-tor-of-K^x},
        \begin{equation*}
            \mu_{\SS}(\ModC) \;\simeq\; \Sigma^2 \QQ/\ZZ.
        \end{equation*}
        The cyclotomic homomorphism 
        \begin{equation*}
            \Sigma^2 \QQ/\ZZ \;\simeq\; \mu_{\SS}(\ModC) \;\too\; \mucts(\ModC\sep) \;\simeq\; \In[2]
        \end{equation*}
        agrees with the $(\ZZ,2)$-orientation map and is therefore the $2$-connective cover map. It sits in a cofiber sequence
        \begin{equation*}
            \Sigma^2 \QQ/\ZZ \;\too\; \In[2] \;\too\; \tau_{\le 1} \In[2] \simeq \tau_{\le 1} \SS/2.
        \end{equation*}
        Therefore, the fiber of the cyclotomic homomorphism, taken in connective spectra, is $\ZZ/2$. By~\cref{thm:fiber-of-cyclotomic-homomorphism},
        \begin{equation*}
            \pim[2](\cC) \;\simeq\; \B^2 \ZZ/2.
        \end{equation*}
        The $k$-invariant $\ZZ/2 \to \Sigma^2\QQ/\ZZ$ is nontrivial, and is therefore the composite $\ZZ/2 \xto{\Sq^2} \Sigma^2\ZZ/2 \xto{\Sigma^2(-1)} \Sigma^2\QQ/\ZZ$. We deduce that the Thom construction of
        \begin{equation*}
            \ZZ/2 \;\too\; \Sigma^2 \QQ/\ZZ \;\too\; \ModC\units
        \end{equation*}
        agrees with $\s\cC$. By~\cref{cor:Galois-closure-as-Thom}, it is the Galois closure of $\cC$ in $\ModC$.
    \end{proof}

% ==============================================================================
\subsection{Stable rational Galois theory}
\label{subsec:stable-rational}
% ==============================================================================
    Let $K$ be a field of characteristic $0$.
    We now turn to Galois extensions of $\D(K)$. Stability provides a large family of new Galois extensions, obtained by adjoining roots of $\Sigma^2K$.
    Recall (e.g.~\cite[Example~19]{Lawson-2020-Adjoining-roots}) that
    \begin{equation*}
        \D(K)\units \;\simeq\; \fib(\ZZ \too \ZZ/2 \xtoo{\Sq^2} \Sigma^2 \ZZ/2 \xtoo{\Sigma^2(-1)} \Sigma^2 K\units).
    \end{equation*}
    
    The multiplication by $2$ map $\ZZ \to \ZZ$ is naturally equipped with a nullhomotopy after projection to $\ZZ/2$, and so gives a nullhomotopy of the composite
    \begin{equation*}
        \ZZ \;\xtoo{2}\; \ZZ \too \ZZ/2 \xtoo{\Sq^2} \Sigma^2 \ZZ/2 \xtoo{\Sigma^2 (-1)} \Sigma^2 K\units.
    \end{equation*}
    It therefore defines a map of connective spectra
    \begin{equation*}
        \Sigma^2 \colon \ZZ \;\too\; \D(K)\units.
    \end{equation*}

    \begin{definition}
        Let $m \ge 1$. Define the symmetric monoidal category $\D(K)[\sqrt[m]{\Sigma^2 K}] \in \CAlg(\ModC[\D(K)])$ as the Thom construction of the map
        \begin{equation}
        \label{eq:map-of-roots-of-suspension}
            \ZZ/m \;\xtoo{\beta}\; \Sigma \ZZ \;\too\; \Sigma \D(K)\units \;\too\; \ModC[\D(K)]\units, \tag{$\star$}
        \end{equation}
        where $\beta \colon \ZZ/m \to \Sigma \ZZ$ is the boundary of the cofiber sequence $\ZZ \xto{m} \ZZ \to \ZZ/m$. Equivalently, $\beta$ is the $\EE_{\infty}$-map induced by $\ZZ/m \into S^1$.
    \end{definition}

    \begin{remark}
    \label{rmrk:universal-property-of-roots}
        By the universal property of the Thom construction~\cite{Antolin-Barthel-2019-Thom} (see also~\cite[Proposition~2.2.10]{Keidar-Ragimov-2025-twisted}), a map $\D(K)[\sqrt[m]{\Sigma^2 K}] \to \cC$ in $\CAlg(\ModC[\D(K)])$ is equivalent to a nullhomotopy of the composition
        \begin{equation*}
            \ZZ / m \;\xtoo{\labelcref{eq:map-of-roots-of-suspension}}\; \ModC[\D(K)]\units \;\too\; \ModC\units.
        \end{equation*}
        Equivalently, this is a nullhomotopy of the composite
        \begin{equation*}
            \ZZ/m \;\xtoo{\beta}\; \Sigma \ZZ \;\xtoo{\Sigma^2}\; \Sigma \cC\units \;\too\; \ModC\units.
        \end{equation*}
        Since $\ZZ/m \xto{\beta} \Sigma \ZZ \xto{m} \Sigma \ZZ$ is a cofiber sequence, this is equivalent to a factorization of $\Sigma \ZZ \to \ModC\units$ through $m \colon \Sigma \ZZ \to \Sigma \ZZ$. That is, it is a strict Picard element
        \begin{equation*}
            X \colon \ZZ \;\too\; \cC\units
        \end{equation*}
        with an identification $X^{\otimes m} \simeq \Sigma^2 \ounit_{\cC}$ of strict Picard elements.
    \end{remark}

    \begin{remark}
    \label{rmrk:roots-of-suspension-tensor}
        As a category, $\D(K)[\sqrt[m]{\Sigma^2 K}] \simeq (\D(K))^m$. The tensor product of two objects $X = (X_0, \dots, X_{m-1})$, $Y = (Y_0, \dots, Y_{m-1})$ is given by
        % \begin{equation*}
        %     \begin{pmatrix}
        %         X_0 \\ X_1 \\ \vdots \\ X_{m-2} \\ X_{m-1}
        %     \end{pmatrix} \otimes \begin{pmatrix}
        %         Y_0 \\ Y_1 \\ \vdots \\ Y_{m-2} \\ Y_{m-1}
        %     \end{pmatrix} \;=\;
        %     \begin{pmatrix}
        %         (X_0 \otimes Y_0) \oplus \Sigma^2 (X_1 \otimes Y_{m-1}) \oplus \Sigma^2 (X_2 \otimes Y_{m-2}) \oplus \cdots \oplus \Sigma^2 (X_{m-1} \otimes Y_1) \\
        %         (X_0 \otimes Y_1) \oplus (X_1 \oplus Y_0) \oplus \Sigma^2 (X_2 \otimes Y_{m-1}) \cdots \Sigma^2 (X_{m-1} \otimes Y_2) \\
        %         \vdots \\
        %         (X_0 \otimes Y_{m-2}) \oplus (X_1 \otimes Y_{m-3}) \oplus \cdots \oplus (X_{m-2} \oplus Y_0) \oplus \Sigma^2 (X_{m-1} \oplus Y_{m-1}) \\
        %         (X_0 \otimes Y_{m-1}) \oplus (X_1 \otimes Y_{m-2}) \oplus \cdots \oplus (X_{m-2} \oplus Y_1) \oplus (X_{m-1} \oplus Y_0)
        %     \end{pmatrix}.
        % \end{equation*}
        % In formula,
        \begin{equation*}
            {(X \otimes Y)}_k \;=\; \bigoplus_{i+j \equiv k \pmod{m}} \Sigma^{2\delta_{i+j \ge m}}(X_i \otimes Y_j).
        \end{equation*}

        The object $\sqrt[m]{\Sigma^2 K} \coloneq (0,K,0,\dots,0)$ is invertible, has trivial self-braiding, and satisfies $(\sqrt[m]{\Sigma^2K})^{\otimes m} \simeq(\Sigma^2K,0,\dots,0)$.

        A map $\D(K)[\sqrt[m]{\Sigma^2 K}] \to \cC$ in $\CAlgC[\D(K)]$ is equivalent by~\cref{rmrk:universal-property-of-roots} to a choice of a strict Picard element $X$ with $X^{\otimes m} \simeq \Sigma^2 \ounit_{\cC}$. This map then sends $\sqrt[m]{\Sigma^2 K}$ to $X$.
    \end{remark}
    
    \begin{remark}
        For $m=2$, there is an isomorphism of symmetric monoidal categories over $\D(K)$
        \begin{equation*}
            \D(K)[\sqrt{\Sigma^2K}] \;\simeq\; \s\D(K).
        \end{equation*}
        It sends $\sqrt{\Sigma^2 K}$ to $\Pi \Sigma K$ and therefore $\Sigma^{-1} \sqrt{\Sigma^2 K}$ to $\Pi K$.
    \end{remark}

    \begin{corollary}
    \label{cor:roots-of-double-suspension-galois}
        Assume $K$ admits a primitive $m$-th root of unity. Then the symmetric monoidal category $\D(K)[\sqrt[m]{\Sigma^2 K}]$ is a $\B^2 \ZZ/m$-Galois extension of $\D(K)$ in $\ModC[\D(K)]$.
        If $K$ is cyclotomically-closed, these Galois extensions are compatible and assemble to a $\B^2\Zhat$-pro-Galois extension $\D(K)[\sqrt[\infty]{\Sigma^2 K}]$ of $\D(K)$ in $\ModC[\D(K)]$.
    \end{corollary}
    \begin{proof}
        A choice of primitive $m$-th root of unity in $K$ endows $\D(K)$ with a $(\ZZ/m,0)$-orientation, and thus $\ModC[\D(K)]$ with a $(\ZZ/m,1)$-orientation.
        By Kummer theory~(\cref{thm:kummer}), there is an isomorphism
        \begin{equation*}
            \Th \colon \Map_{\cnSp}(\ZZ/m,\ModC[\D(K)]\units) \;\isotoo\; \Gal_{\B^2\ZZ/m}(\D(K);\ModC[\D(K)]).
        \end{equation*}
        By~\cref{rmrk:Kummer-underlying-Thom}, it sends the map~\labelcref{eq:map-of-roots-of-suspension} to a $\B^2\ZZ/m$-Galois extension with underlying symmetric monoidal category $\D(K)[\sqrt[m]{\Sigma^2 K}]$.

        For the second claim, a compatible choice of primitive roots of unity in $K$ is a $(\ZZ,0)$-orientation of $\D(K)$, thus giving a $(\ZZ,1)$-orientation of $\ModC[\D(K)]$.
        Consider the composite
        \begin{equation}
        \label{eq:infinite-map-of-roots-of-suspension}
            \QQ/\ZZ \;\too\; \Sigma \ZZ \;\too\; \Sigma \D(K)\units \;\too\; \ModC[\D(K)]\units, \tag{$\dagger$}
        \end{equation}
        where the first map is the boundary map of the exact sequence $\ZZ \to \QQ \to \QQ/\ZZ$.
        Since $\QQ/\ZZ \in \Ind\D(\ZZ)\pifin[{[0,2]}]$, Kummer theory makes this a $\B^2\Zhat$-pro-Galois extension, where $\B^2\Zhat=\ndual[2]{\QQ/\ZZ}$.
        The result follows since the Bockstein map $\beta \colon \ZZ/m \to \Sigma\ZZ$ factors through the boundary map $\QQ/\ZZ \to \Sigma\ZZ$.
    \end{proof}

    \begin{remark}
    \label{rmrk:roots-of-suspension-action}       
        The $\B\ZZ/m$-action on $\D(K)[\sqrt[m]{\Sigma^2 K}]$ is obtained by Kummer theory using the orientation $\ZZ/m\to K\units$ determined by a primitive root of unity $\omega_m$.
        As before, a $\B\ZZ/m$-action on the category is equivalent to an $\EE_2$-action of $\ZZ/m$ on the identity functor.
        On the summand of degree $i$, the character $\chi$ acts by $\omega_m^i$, so the twist by $\chi^{-1}$ gives the inverse action.
        Thus the generator acts on $X=(X_0,\dots,X_{m-1})$ by $(\id, \omega_m^{-1}, \dots, \omega_m^{-(m-1)})$.
    \end{remark}

    These extensions exhaust the Galois extensions of $\D(K)$ for separably closed $K$, as we show below.

    \begin{lemma}
    \label{lem:pi-torsion-of-SigmaZ}
        Let $d \ge 1$. Then 
        \begin{equation*}
            (\Sigma^d \ZZ)\pitor \;\simeq\; \Sigma^{d-1} \QQ/\ZZ.
        \end{equation*}
    \end{lemma}
    \begin{proof}
        Consider the fiber sequence
        \begin{equation*}
            \Sigma^{d-1} \QQ \;\too\; \Sigma^{d-1} \QQ/\ZZ \;\too\; \Sigma^d \ZZ.
        \end{equation*}
        Any $\pi$-finite spectrum $X$ satisfies $\hom_{\Sp}(X,\QQ) \simeq 0$. Therefore
        \begin{equation*}
            \Map(X, \Sigma^{d-1} \QQ/\ZZ) \;\isotoo\; \Map(X, \Sigma^d \ZZ).
        \end{equation*}
        As $\Sigma^{d-1}\QQ/\ZZ$ is $\pi$-torsion, the claim follows.
    \end{proof}

    \begin{theorem}
    \label{thm:Galois-closure-Mod_K}
        Let $K$ be a separably closed field of characteristic $0$.
        The Galois anima of $\D(K)$ is
        \begin{equation*}
            \pim[2]\D(K) \;\simeq\; \B^2\Zhat.
        \end{equation*}
        Its Galois closure is the $\B^2\Zhat$-pro-Galois extension
        \begin{equation*}
            \D(K)\sep \;\simeq\; \D(K)[\sqrt[\infty]{\Sigma^2K}].
        \end{equation*}
    \end{theorem}
    \begin{proof}
        Since $K$ is separably closed, $\D(K)$ is $1$-connected.
        By~\cref{prop:galois-anima-of-categorification}, the Galois anima of $\ModC[\D(K)]$ is concentrated in degree $2$.
        By~\cite[Theorem~1.0.7]{Stefanich-2023-fully-dualizable}, $\pi_0\ModC[\D(K)]\units=0$. Therefore, by the presentation of $\D(K)\units$ as a fiber,
        \begin{equation*}
            \ModC[\D(K)]\units \;\simeq\; \fib(\Sigma\ZZ \too \Sigma\ZZ/2 \xtoo{\Sigma\Sq^2} \Sigma^3\ZZ/2 \xtoo{\Sigma^3(-1)} \Sigma^3K\units).
        \end{equation*}
        Since $(-)\pitor$ is a right adjoint,~\cref{lem:pi-tor-of-K^x,lem:pi-torsion-of-SigmaZ} give
        \begin{equation*}
            \mu_{\SS}(\ModC[\D(K)]) \;\simeq\; \fib(\QQ/\ZZ \too \Sigma\ZZ/2 \xtoo{\Sigma\Sq^2} \Sigma^3\ZZ/2 \xtoo{\Sigma^3(-1)} \Sigma^3\QQ/\ZZ).
        \end{equation*}

        On the other hand, $\tau_{\ge 2} \In[2] \simeq \Sigma^2 \QQ/\ZZ$, and so 
        \begin{equation*}
            \In[2] \;\simeq\; \fib(\tau_{\le 1} \In[2] \too \Sigma^3 \QQ/\ZZ).
        \end{equation*}
        The cyclotomic homomorphism $\mu_{\SS}(\ModC[\D(K)]) \to \In[2]$ respects the $2$-connective cover, and the $(\ZZ,2)$-orientation, so it is an isomorphism on $2$-connective covers.
        Its fiber in connective spectra therefore agrees with the fiber of its $1$-truncation
        \begin{equation*}
            \widehat{\pi} \coloneq \fib(\QQ / \ZZ \simeq \tau_{\le 1} \mu_{\SS}(\ModC[\D(K)]) \;\too\; \tau_{\le 1} \In[2] \simeq \tau_{\le 1} \SS/2).
        \end{equation*}
        The long exact sequence of homotopy groups shows that $\widehat{\pi}$ is $0$-truncated and that it is an extension
        \begin{equation*}
            0 \;\too\; \ZZ/2 \;\too\; \widehat{\pi} \;\too\; \QQ/\ZZ \;\too\; 0.
        \end{equation*}
        Thus, $\widehat{\pi}$ is either $\QQ/\ZZ$ or $\ZZ/2\times\QQ/\ZZ$.
        In the first case, $\pim[2]\D(K) \simeq \B^2 \Zhat$ and there are exactly two non-isomorphic $\B^2\ZZ/2$-Galois extensions of $\D(K)$, while in the second case $\pim[2]\D(K) \simeq \B^2 \Zhat \times \B^2 \ZZ/2$ and there are four non-isomorphic $\B^2 \ZZ/2$-Galois extensions of $\D(K)$.

        We will show that there are exactly two non-isomorphic $\B^2\ZZ/2$-Galois extensions of $\D(K)$, thus showing that $\pim[2]\D(K)\simeq\B^2\Zhat$.
        
        The fiber sequence
        \begin{equation*}
            \hom_{\Sp}(\ZZ/2, \Sigma^2 K\units) \;\too\; \hom_{\Sp}(\ZZ/2, \ModC[\D(K)]\units) \;\too\; \hom_{\Sp}(\ZZ/2, \Sigma \ZZ)
        \end{equation*}
        gives an exact sequence
        \begin{equation}
        \label{eq:LES-for-brauer}
            0 \too [\ZZ/2,\Sigma^2K\units] \too [\ZZ/2,\ModC[\D(K)]\units] \too [\ZZ/2,\Sigma\ZZ] \too [\ZZ/2,\Sigma^3K\units]. \tag{$\spadesuit$}
        \end{equation}
        We recall the following low-degree calculations of~\cite{Eilenberg-MacLane-1954-groups-II}, in the form stated in~\cite[Conventions and background, items~2--4]{Lawson-2020-Adjoining-roots}:
        \begin{enumerate}
            \item $[\ZZ/2, \Sigma \ZZ] \simeq \Ext(\ZZ/2, \ZZ) \simeq \ZZ/2$;
            \item $[\ZZ/2, \Sigma^2 K\units] \simeq \Hom(\ZZ/2, K\units[2]) \simeq \ZZ/2$, where $K\units[2] \simeq \ZZ/2$ is the $2$-torsion subgroup;
            \item $[\ZZ/2, \Sigma^3 K\units]$ sits in an exact sequence
            \begin{equation*}
                0 \too \Ext(\ZZ/2, K\units[2]) \too [\ZZ/2, \Sigma^3 K\units] \too \Hom(\ZZ/2, K\units/2) \too 0,
            \end{equation*}
            so $[\ZZ/2, \Sigma^3 K\units] \simeq \ZZ/2$.
        \end{enumerate}
        Therefore, the exact sequence~\labelcref{eq:LES-for-brauer} is of the form
        \begin{equation*}
            0 \too \ZZ/2 \too [\ZZ/2, \ModC[\D(K)]\units] \too \ZZ/2 \too \ZZ/2.
        \end{equation*}
        We show that the last arrow is nonzero, which implies $[\ZZ/2, \ModC[\D(K)]\units] \simeq \ZZ/2$.
        Let $k\colon\ZZ\to\Sigma^2K\units$ be the $k$-invariant of $\D(K)\units$. Since it is nonzero it generates $[\ZZ, \Sigma^2 K\units] \simeq \Hom(\ZZ, K\units[2]) \simeq \ZZ/2$.

        Let $\beta\colon\ZZ/2\to\Sigma\ZZ$ be the boundary map of $\ZZ\xto{2}\ZZ\to\ZZ/2$ which generates $[\ZZ/2,\Sigma\ZZ]$.
        The last arrow in the exact sequence sends $\beta \in [\ZZ/2, \Sigma \ZZ]$ to
        \begin{equation*}
            \ZZ/2 \;\xtoo{\beta}\; \Sigma\ZZ \;\xtoo{\Sigma k}\; \Sigma^3K\units \qin [\ZZ/2,\Sigma^3K\units].
        \end{equation*}
        To see that this composite is nonzero, apply $[-,\Sigma^2K\units]$ to the cofiber sequence defining $\beta$. This gives an exact sequence
        \begin{equation*}
            [\ZZ,\Sigma^2 K\units] \;\xtoo{2}\; [\ZZ,\Sigma^2K\units] \;\xtoo{\partial}\; [\ZZ/2,\Sigma^3K\units].
        \end{equation*}
        Both groups on the left are $\ZZ/2$, so multiplication by $2$ is zero and $\partial$ is injective. 
        By definition, $\partial(k)=(\Sigma k)\circ\beta$. Since $k \ne 0$, this composite is nonzero.
        Therefore
        \begin{equation*}
            [\ZZ/2,\ModC[\D(K)]\units] \;\simeq\; \ZZ/2.
        \end{equation*}
        By Kummer theory, there are consequently exactly two non-isomorphic $\B^2\ZZ/2$-Galois extensions of $\D(K)$, which are therefore the trivial extension and $\s\D(K)\simeq\D(K)[\sqrt{\Sigma^2K}]$.
        Thus $\widehat{\pi} \simeq \QQ/\ZZ$ and $\pim[2]\D(K) \simeq \B^2 \Zhat$.

        Under this identification, the inclusion $\widehat{\pi} \simeq\QQ/\ZZ \to \mu_{\SS}(\ModC[\D(K)])$ is~\labelcref{eq:infinite-map-of-roots-of-suspension}.
        \cref{cor:Galois-closure-as-Thom} identifies its Thom pro-Galois extension with the Galois closure. By~\cref{rmrk:Kummer-underlying-Thom}, its underlying algebras are the roots-of-suspension categories above, so this is $\D(K)[\sqrt[\infty]{\Sigma^2K}]$.
    \end{proof}

    \begin{remark}
        The preceding theorem gives
        \begin{equation*}
            \pimcts[2](\D(K)[\sqrt[\infty]{\Sigma^2 K}]) \;\simeq\; \pt.
        \end{equation*}
        This does not automatically imply that the underlying symmetric monoidal category is Galois-closed, since its Galois anima need not agree with the continuous one. In this case, we believe one can also show that
        \begin{equation*}
            \pim[2](\D(K)[\sqrt[\infty]{\Sigma^2 K}]) \;\simeq\; \pt
        \end{equation*}
        by a calculation similar to the proof of~\cref{thm:ModE0-is-Galois-closed}.
    \end{remark}
% ==============================================================================
% ==============================================================================
\subsection{Categorical chromatic Galois theory in height 0}
\label{subsec:categorified-chromatic}
% ==============================================================================
% ==============================================================================
    At height $0$, it is common to let $\Enull = \Qbar[u^{\pm 1}]$, $|u| = -2$, without fixing a prime.
    In particular $\Enull$ is Galois-closed in $\D(\QQ) = \SpKn[0]$.
    \begin{warn}
        Unlike the positive-height case, $\Enull$ is not the Galois closure of the unit $\QQ$ of $\D(\QQ)$.
    \end{warn}
    The category $\tModEnull$ is $1$-connected and, by~\cite[Proposition~7.11]{BCSY-Fourier}, also $(\SS,1)$-orientable.
    We extend this result by showing that $\ModEnull$ is Galois-closed in $\tModEnull$, or equivalently that $\tModEnull$ is $2$-connected.

    We use the following variant of Stefanich's theorem.
    \begin{theorem}[{cf.~\cite[Theorem~4.4.1]{Stefanich-2023-fully-dualizable}}]
    \label{thm:brauer-and-homotopy-category}
        Let $\cA$ be a stable presentably symmetric monoidal category. Assume that its homotopy category $\ho(\cA)$ is a semisimple rigid symmetric monoidal Grothendieck abelian category, in the sense of~\cite[Definitions~2.2.1, 2.2.10, 2.3.4]{Stefanich-2023-fully-dualizable}.
        Let $\cC \in \ModC[\cA]\units$. Then $\cC \simeq \LMod_A(\cA)$ for an Azumaya algebra $A \in \Alg(\cA)$.
    \end{theorem}
    \begin{proof}
        In~\cite[Theorem~4.4.1]{Stefanich-2023-fully-dualizable} it is assumed that $\cA$ is the derived category of a semisimple rigid symmetric monoidal Grothendieck abelian category, but the proof only uses that the homotopy category satisfies the stated hypotheses.
        The simple objects of $\ho(\cA)$ lift to compact dualizable objects of $\cA$ and generate it under colimits. Thus $\cA$ is rigid and compactly generated. The proofs of~\cite[Lemmas~4.4.4 and~4.4.5]{Stefanich-2023-fully-dualizable} apply with $\cA$ in place of the derived category: semisimplicity gives the retraction of the identity in Lemma~4.4.4, and the duality argument in Lemma~4.4.5 uses the self-duality of $\ho(\cA)$. They show that $\ho(\cC)$ and $\ho(\cC\dual)$ are spectral categories dual to each other. By~\cite[Lemma~4.2.4]{Stefanich-2023-fully-dualizable}, $\ho(\cC)$ is then semisimple.

        The first part of the proof of~\cite[Lemma~4.4.6]{Stefanich-2023-fully-dualizable} now gives a finite collection of compact objects generating $\cC$ as a $\cA$-module.
        Let $A$ be the opposite endomorphism algebra of their direct sum. Then $\cC \simeq \LMod_A(\cA)$. This algebra is Azumaya since $\cC$ is invertible.
    \end{proof}

    \begin{proposition}
    \label{prop:brauer-of-E0}
        The categorical Brauer group of $\Enull$ is
        \begin{equation*}
            \pi_0 \tModEnull\units \;\simeq\; \ZZ/2,
        \end{equation*}
        and it is generated by the Azumaya algebra $\Enull[x]/(x^2-u) \simeq \Qbar[x^{\pm1}]$, $|x|=-1$.
    \end{proposition}
    \begin{proof}
        The homotopy category of $\ModEnull$ is $\ho(\ModEnull) \simeq \sVect_{\Qbar}$. It is a semisimple rigid symmetric monoidal Grothendieck abelian category. By~\cref{thm:brauer-and-homotopy-category}, every invertible $\ModEnull$-linear category is represented by an Azumaya algebra. Thus the categorical Brauer group agrees with the usual Brauer group $\Br(\ModEnull)$.
        
        Since $\pi_*\Enull$ is a graded field, $\pi_*A$ is projective over it for every $\Enull$-algebra $A$. By~\cite[Proposition~3.12]{Gepner-Lawson-2021-Brauer}, $A$ is an Azumaya algebra over $\Enull$ if and only if $\pi_*A$ is a graded Azumaya algebra over $\pi_*\Enull$. In particular, every Azumaya algebra over $\Enull$ is algebraic in the sense of~\cite[Definition~3.14]{Gepner-Lawson-2021-Brauer}.

        Since $\Enull$ is even periodic and $\pi_0\Enull = \Qbar$ has no nontrivial idempotents,~\cite[Corollary~7.6]{Gepner-Lawson-2021-Brauer} gives a short exact sequence
        \begin{equation*}
            0 \too \Br(\D(\Qbar)) \too \Br(\ModEnull) \too Q_2(\Qbar) \too 0,
        \end{equation*}
        where $Q_2(\Qbar)$ is the abelian group of isomorphism classes of quadratic graded $\Qbar$-algebras in the sense of~\cite[Definition~7.3]{Gepner-Lawson-2021-Brauer}.
        As $\Br(\D(\Qbar)) = 0$, we get $\Br(\ModEnull) \simeq Q_2(\Qbar)$.
        By~\cite[Proposition~7.4]{Gepner-Lawson-2021-Brauer}, there is an exact sequence
        \begin{equation*}
            0 \too \H^1_{\et}(\Qbar; \ZZ/2) \too Q_2(\Qbar) \too \ZZ/2
        \end{equation*}
        and the image of $Q_2(\Qbar)$ in $\ZZ/2$ is nontrivial since $2$ is a unit in $\Qbar$. Using $\H^1_{\et}(\Qbar; \ZZ/2) = 0$, we get $Q_2(\Qbar) \simeq \ZZ/2$.
		
		The nontrivial class is represented by the half-quaternion algebra of~\cite[Example~7.2]{Gepner-Lawson-2021-Brauer}, which is $\Qbar[x^{\pm 1}]$.
    \end{proof}

    \begin{lemma}
    \label{lem:deloops-of-mup-E0}
        For every prime $p$,
        \begin{equation*}
            \hom(\Cp, \Sigma\ModEnull\units) \;\simeq\; \Sigma^2 \Cp \qin \cnSp.
        \end{equation*}
    \end{lemma}
    \begin{proof}
        The height-zero case of~\cite[Theorem~8.17 and footnote~32]{Burklund-Schlank-Yuan-2022-Nullstellensatz} gives
        \begin{equation*}
            \hom(\ZZ,\ModEnull\units) \;\simeq\; \Sigma\Enull\units,
        \end{equation*}
        and so
        \begin{equation*}
            \hom(\Cp, \ModEnull\units) \;\simeq\; \fib(\Sigma\Enull\units \xtoo{p} \Sigma \Enull\units).
        \end{equation*}
        The spectrum $\Enull\units$ has homotopy groups
        \begin{equation*}
            \pi_k \Enull\units \;\simeq\; \begin{cases}
                \Qbar\units, & k = 0 \\
                \Qbar, & k > 0\text{ even} \\
                0, & \text{else}.
            \end{cases}
        \end{equation*}
        The multiplication by $p$ map acts as the $p$-power map on $\pi_0$ and as multiplication by $p$ on all other homotopy groups. By the long exact sequence of homotopy groups we deduce
        \begin{equation*}
            \Omega \hom(\Cp, \Sigma \ModEnull\units) \;\simeq\; \hom(\Cp, \ModEnull\units) \;\simeq\; \Sigma \Cp.
        \end{equation*}

        It remains to check that $[\Cp,\Sigma\ModEnull\units] = 0$. 
        The $3$-connective cover $\tau_{\ge 3} \Sigma\ModEnull\units \simeq \Sigma \tau_{\ge 2} \ModEnull\units$ is rational, thus gets no maps from $\Cp, \ZZ$. Therefore
        \begin{equation*}
            [\Cp, \Sigma \ModEnull\units] \;\simeq\; [\Cp, \Sigma \tau_{\le 1} \ModEnull\units], \qquad [\ZZ, \Sigma \ModEnull\units] \;\simeq\; [\ZZ, \Sigma \tau_{\le 1} \ModEnull\units].
        \end{equation*}

        The spectrum $\tau_{\le 1}\ModEnull\units$ has two homotopy groups, $\pi_0\ModEnull\units \simeq \ZZ/2$ generated by $\Sigma \Enull$ and $\pi_1 \ModEnull\units \simeq \Qbar\units$. The $k$-invariant $k \colon \ZZ/2 \to \Sigma^2 \Qbar\units$ is given by the self-twist of an invertible object, under the identification $[\ZZ/2,\Sigma^2\Qbar\units] \simeq \Hom(\ZZ/2,\Qbar\units[2]) \simeq \ZZ/2$; see~\cite[Conventions and background, item~3 and final paragraph]{Lawson-2020-Adjoining-roots}. The self-twist of $\Sigma\Enull$ is multiplication by $-1$, so $k$ corresponds to the nonzero homomorphism. Applying $\hom_{\Sp}(\ZZ,-)$ to the fiber sequence
        \begin{equation*}
            \tau_{\le 1} \ModEnull\units \;\too\; \ZZ/2 \;\xtoo{k}\; \Sigma^2\Qbar\units
        \end{equation*}
        gives an exact sequence of homotopy groups
        \begin{equation*}
            [\ZZ,\ZZ/2] \xtoo{k\circ-} [\ZZ,\Sigma^2\Qbar\units] \too [\ZZ,\Sigma\ModEnull\units] \too [\ZZ,\Sigma\ZZ/2].
        \end{equation*}
        The first two groups are $[\ZZ, \ZZ/2] \simeq \ZZ/2$, $[\ZZ, \Sigma^2\Qbar\units] \simeq \Hom(\ZZ, \Qbar\units[2]) \simeq \ZZ/2$ and the map between them is nonzero by the description of $k$. 
        The last group is $\Ext(\ZZ,\ZZ/2)=0$. Hence $[\ZZ, \Sigma\ModEnull\units]=0$.

        Applying $\hom_{\Sp}(-,\ModEnull\units)$ to $\ZZ \xto{p} \ZZ \to \Cp$ gives an exact sequence
        \begin{equation*}
            [\ZZ, \ModEnull\units] \too [\Cp, \Sigma \ModEnull\units] \too [\ZZ, \Sigma\ModEnull\units].
        \end{equation*}
        The first group is zero as $\pi_0\hom(\ZZ,\ModEnull\units)=\pi_0\Sigma\Enull\units=0$. The last group is zero by the preceding paragraph. Thus $[\Cp,\Sigma\ModEnull\units]=0$. Together with the calculation of its loop spectrum, this gives $\hom(\Cp,\Sigma\ModEnull\units)\simeq\Sigma^2\Cp$.
    \end{proof}
    
    \begin{theorem}
    \label{thm:ModE0-is-Galois-closed}
        $\ModEnull$ is Galois-closed in $\tModEnull$.
    \end{theorem}
    \begin{proof}
        Since $\Enull$ is Galois-closed, $\ModEnull$ is $1$-connected, and hence so is $\tModEnull$ by~\cref{prop:galois-anima-of-categorification}.
        By~\cref{cor:1-connected-and-mup}, it is enough to prove, for every prime $p$, that
        \begin{equation*}
            \mu_p(\tModEnull) \;\simeq\; \Sigma^2 \Cp.
        \end{equation*}
        Consider the fiber sequence
        \begin{equation*}
            \Sigma \ModEnull\units \;\too\; \tModEnull\units \;\too\; \pi_0 \tModEnull\units.
        \end{equation*}
        Applying $\hom(\Cp,-)$ and using~\cref{prop:brauer-of-E0,lem:deloops-of-mup-E0}, we get a fiber sequence
        \begin{equation*}
            \Sigma^2 \Cp \;\too\; \mu_p(\tModEnull) \;\too\; \hom(\Cp,\ZZ/2).
        \end{equation*}
        For odd $p$, the last term vanishes, so the claim follows.
        For $p=2$, it is the $0$-truncated spectrum $\ZZ/2$. It remains only to show that $\pi_0\mu_2(\tModEnull)=0$.
        The fiber sequence gives an injection
        \begin{equation*}
            \pi_0\mu_2(\tModEnull) \;\into\; \Hom(\ZZ/2,\pi_0\tModEnull\units) \;\simeq\; \ZZ/2.
        \end{equation*}
        Thus it is enough to show that the identity of $\ZZ/2$ does not lift to a map $\ZZ/2\to\tModEnull\units$, or even to $\ZZ/2 \to \tau_{\le 1}\tModEnull\units$.

        The spectrum $\tau_{\le 1}\tModEnull\units$ has two homotopy groups: $\pi_0\tModEnull\units \simeq \ZZ/2$ by~\cref{prop:brauer-of-E0} and $\pi_1\tModEnull\units \simeq \pi_0\ModEnull\units \simeq \ZZ/2$.
        Let $k \colon \ZZ/2 \to \Sigma^2 \ZZ/2$ be its $k$-invariant, which is again determined by the self-twist. 
        For an Azumaya algebra $A$, this is the self-equivalence of $\LMod_{A\otimes_{\Enull}A}(\ModEnull)$ induced by exchanging the two factors. Its class lies in $\pi_0\ModEnull\units=\ZZ/2$.

        Take $A = \Enull[x]/(x^2-u) \simeq \Qbar[x^{\pm 1}]$, representing the generator of the Brauer group. Put $B=A\otimes_{\Enull}A$ and denote by $\tau \colon B \isoto B$ the twist map.
        Write $x_1=x\otimes1$ and $x_2=1\otimes x$. These elements satisfy
        \begin{equation*}
            x_1^2=x_2^2=u, \qquad x_1x_2=-x_2x_1.
        \end{equation*}
        The degree-zero algebra $\pi_0 B = \Qbar \cdot 1 \oplus \Qbar \cdot u^{-1}x_1x_2$ is commutative. The twist $\tau$ acts on it nontrivially, since
        \begin{equation*}
            \tau(u^{-1}x_1x_2) \;=\; u^{-1}x_2x_1 \;=\; -u^{-1}x_1x_2.
        \end{equation*}
        By~\cite[Remark~46]{Lawson-2020-Adjoining-roots}, the induced self-equivalence of $\LMod_B(\ModEnull)$ is represented by the bimodule $B_\tau$, which is $B$ with its usual left action and its right action twisted by $\tau$.
        If this self-equivalence were isomorphic to the identity, then $B_\tau$ would be isomorphic to the usual bimodule $B$.

        Assume there is such a bimodule isomorphism $\varphi \colon B \isoto B_\tau$, and write $\varphi$ also for its induced isomorphism on homotopy groups. For every $b\in\pi_0B$, bimodule linearity gives
        \begin{equation*}
            b\varphi(1) \;=\; \varphi(b \cdot 1) \;=\; \varphi(1 \cdot b) \;=\; \varphi(1)\tau(b).
        \end{equation*}
        In particular, for $b = u^{-1} x_1 x_2$,
        \begin{equation*}
            b \cdot \varphi(1) \;=\; -\varphi(1) \cdot b \qin \pi_0 B.
        \end{equation*}
        As $\pi_0 B$ is a commutative $\Qbar$-algebra, and $b$ is invertible since $b^2 = -1$, we get $\varphi(1) = 0 = \varphi(0)$, in contradiction to $\varphi$ being an isomorphism.

        Thus the self-twist represents the nontrivial class $[\Sigma\Enull]$ in $\pi_0\ModEnull\units$, and $k$ is nonzero.
        A lift of the identity of $\ZZ/2$ to $\tau_{\le 1} \tModEnull \units$ would give a splitting, forcing $k$ to be zero. There is therefore no such lift.
    \end{proof}

    \begin{remark}
        The period $u \colon \Enull \to \Sigma^2 \Enull$ trivializes the Galois extensions of~\cref{subsec:stable-rational}. 
    \end{remark}

\bibliographystyle{alpha}
\phantomsection\addcontentsline{toc}{section}{\refname}
\bibliography{references}

\end{document}